\documentclass[11pt,reqno]{amsart}
\usepackage[T1]{fontenc}
\usepackage{lmodern,mathtools,amssymb,mathrsfs}
\usepackage[margin=1.08in]{geometry}
\usepackage{tikz}
\usetikzlibrary{arrows.meta}
\usepackage[hidelinks]{hyperref}
\newtheorem{theorem}{Theorem}[section]
\newtheorem{lemma}[theorem]{Lemma}
\newtheorem{proposition}[theorem]{Proposition}
\newtheorem{corollary}[theorem]{Corollary}
\theoremstyle{remark}
\newtheorem*{example}{Example}
\theoremstyle{plain}
\newcommand{\proofheading}[1]{\textbf{\textit{#1}}}
\makeatletter
\renewenvironment{proof}[1][\proofname]{\par
	\pushQED{\qed}%
	\normalfont\topsep6\p@\@plus6\p@\relax
	\trivlist
	\item[\hskip\labelsep\proofheading{#1\@addpunct{.}}]\ignorespaces
}{%
	\popQED\endtrivlist\@endpefalse
}
\makeatother
\numberwithin{equation}{section}
\allowdisplaybreaks[2]

\newcommand{\R}{\mathbb R}
\newcommand{\C}{\mathbb C}
\DeclareMathOperator{\tr}{tr}
\DeclareMathOperator{\Div}{div}
\DeclareMathOperator{\Sym}{Sym}
\title[Boundary energy measurements in anisotropic elasticity]{Finite boundary energy measurements\\ in three-dimensional anisotropic elasticity}
\hypersetup{pdftitle={Finite boundary energy measurements in three-dimensional anisotropic elasticity},
	pdfauthor={Huaian Diao and Umidjon Durdiev}}

\newcommand{\JilinAffiliation}{School of Mathematics, Jilin University, Changchun, P. R. of China}
\newcommand{\BukharaAffiliation}{Bukhara State University, Bukhara, Uzbekistan}
\newcommand{\RomanovskiyAffiliation}{V.~I.~Romanovskiy Institute of Mathematics, Uzbekistan Academy of Sciences, Tashkent, Uzbekistan}
\newcommand{\DiaoEmail}{diao@jlu.edu.cn}
\newcommand{\DurdievEmail}{umidjon@jlu.edu.cn}

\author[Huaian Diao]{Huaian Diao\textsuperscript{1}}
\address{\JilinAffiliation}
\email{\DiaoEmail}

\author[Umidjon Durdiev]{Umidjon Durdiev\textsuperscript{1,2,3}}
\address{\JilinAffiliation; \BukharaAffiliation; and \RomanovskiyAffiliation}
\email{\DurdievEmail}

\makeatletter
\g@addto@macro\@setauthors{%
	\par\nobreak\begingroup
	\centering\footnotesize
	\setlength{\parskip}{2pt}%
	\textsuperscript{1}\,\JilinAffiliation\par
	\textsuperscript{2}\,\BukharaAffiliation\par
	\textsuperscript{3}\,\RomanovskiyAffiliation\par
	\vspace{3pt}%
	\href{mailto:\DiaoEmail}{\texttt{\DiaoEmail}},\quad
	\href{mailto:\DurdievEmail}{\texttt{\DurdievEmail}}\par
	\endgroup
}
\let\@setaddresses\@empty
\makeatother

\date{}

\makeatletter
\let\PaperKeywords\@keywords
\let\PaperMSC\@subjclass
\let\@keywords\@empty
\let\@subjclass\@empty
\g@addto@macro\@setabstract{%
	\par\nobreak\medskip
	\begingroup\Small
	\leftskip=3pc \rightskip=3pc
	\noindent\textit{Keywords.}\enspace\PaperKeywords.\par
	\nobreak\smallskip
	\noindent\textit{MSC 2020.}\enspace\PaperMSC.\par
	\endgroup}
\makeatother

\begin{document}
	
	\begin{abstract}
		We study the local recovery of all $21$ stiffness components in
		three-dimensional anisotropic elasticity near a constant positive
		definite background $C_0$. The perturbations are supported in a fixed
		compact interior set containing a ball. Their difference $S$ is
		admissible if
		\[
		\|S\|_{C^{0,\alpha}}\le M\|S\|_{L^\infty},
		\qquad 0<\alpha\le 1,\quad M>0.
		\]
		
		Finitely many boundary energy measurements suffice for local uniqueness
		if and only if zero is the only admissible difference in the kernel
		of the full linearized Dirichlet-to-Neumann map at $C_0$. The same criterion
		characterizes local Lipschitz stability. For each admissible kernel
		direction $Z$ and each finite-dimensional space of boundary
		displacements, we construct distinct media arbitrarily close to $C_0$
		in $C^{0,\alpha}$ whose difference is proportional to $Z$ and whose
		nonlinear boundary forms agree on that space.
		
		The linearized map has a nontrivial kernel on compactly supported
		perturbations precisely when the acoustic determinant is the cube of
		a positive definite quadratic form.
		Such backgrounds form the seven-dimensional family $\Psi$ of linear
		congruences of isotropic elasticity tensors. We characterize these kernels
		by fourth-order differential operators acting on scalar potentials.
		
		Let $m_{\mathrm u}$ and $m_{\mathrm{Lip}}$ denote the minimum numbers
		of measurements for uniqueness and Lipschitz stability, respectively.
		For $C_0\notin\Psi$ we prove
		\[
		m_{\mathrm u}\asymp m_{\mathrm{Lip}}\asymp M^{3/\alpha},
		\qquad
		\log\!\bigl(\Delta\mathcal L_{\mathrm{opt}}\bigr)
		\asymp M^{1/\alpha}
		\qquad(M\to\infty).
		\]
		Here $\Delta$ is the operator-norm distance from $C_0$ to $\Psi$
		truncated at one, and $\mathcal L_{\mathrm{opt}}$ is the optimal
		local Lipschitz constant for normalized boundary displacements and
		the maximum data norm. The bounds are uniform over bounded, uniformly
		positive definite classes outside $\Psi$. The lower bound for the
		Lipschitz constant extends to the full nonlinear map.
	\end{abstract}
	\maketitle
	
	\section{Introduction}\label{sec:intro}
	
	In a static boundary experiment, one prescribes a displacement
	and measures the work of the resulting traction. We consider two
	states of the same three-dimensional elastic body. The prescribed
	displacement is the same in both states, while all 21 independent
	components of the stiffness tensor may differ in the interior.
	
	We first describe the model and formulate the inverse problem of
	determining the stiffness near a known constant background from
	finitely many boundary energies. We then state the main results
	and outline the proofs.
	
	\subsection{The mathematical model}\label{intro:model}
	
	Let $\Omega\subset\R^3$ be a bounded connected domain with smooth
	boundary. The strain space $V=\Sym(3)$ consists of real symmetric
	$3\times3$ matrices with Frobenius product $E:F=\tr(EF)$ and norm
	$|E|=(E:E)^{1/2}$. Write
	$\mathcal L(Y_1,Y_2)$ for the space of bounded linear maps
	with the operator norm and $\mathcal L(Y)=\mathcal L(Y,Y)$.
	The space $\mathcal E$ of self-adjoint operators on $V$ has
	dimension 21. In the standard basis $e_1,e_2,e_3$ of $\R^3$,
	the elastic symmetries and the action of $G\in\mathcal E$ are
	\[
	G_{ijk\ell}=G_{jik\ell}=G_{ij\ell k}=G_{k\ell ij},\qquad
	(GE)_{ij}=G_{ijk\ell}E_{k\ell}\quad(E\in V).
	\]
	Spatial indices run from $1$ to $3$, and we sum over repeated
	contracted indices. We write $\delta_{ij}$ for the Kronecker delta.
	
	The stiffness field and the boundary displacement belong, respectively, to
	\[
	X=L^\infty(\Omega;\mathcal E),\qquad
	\mathcal F=H^{1/2}(\partial\Omega;\R^3).
	\]
	For measurable fields, support means essential support, and equalities
	hold almost everywhere. We use the operator norm on $V$ for stiffness
	values. In particular,
	\[
	\|C\|_X=\operatorname*{ess\,sup}_{x\in\Omega}
	\|C(x)\|_{\mathcal L(V)} .
	\]
	
	On the trace space $\mathcal F$ we fix a Hilbert norm equivalent
	to the usual Sobolev norm. A boundary displacement $h\in\mathcal F$
	is \emph{normalized} if $\|h\|_{\mathcal F}=1$.
	
	Let $I_V$ be the identity on $V$. For $C\in X$ and $\kappa>0$,
	we write $C\succeq\kappa I_V$ if $(C(x)E):E\ge\kappa|E|^2$ for
	all $E\in V$ and almost every $x\in\Omega$. We call $C$ uniformly
	positive definite if this holds for some $\kappa>0$.
	
	Write $A^{\mathsf T}$ for the transpose of a matrix $A$ and
	$\partial_j$ for differentiation with respect to $x_j$.
	We use $(\nabla u)_{ij}=\partial_j u_i$ and the row-wise
	divergence $(\Div E)_i=\sum_{j=1}^3\partial_j E_{ij}$.
	The infinitesimal strain is
	$\varepsilon(u)=\frac12(\nabla u+(\nabla u)^{\mathsf T})$.
	For uniformly positive definite $C$ and a boundary displacement
	$h\in\mathcal F$, let
	$u_{C,h}\in H^1(\Omega;\R^3)$ be the unique weak solution of
	\[
	\begin{cases}
		-\Div(C\varepsilon(u))=0 & \text{in }\Omega,\\
		u=h & \text{on }\partial\Omega.
	\end{cases}
	\]
	
	For a normed space $Y$, write $Y^*$ for its continuous dual and
	$\langle\cdot,\cdot\rangle$ for the duality pairing. Let $\nu$ be
	the outward unit normal to $\partial\Omega$. The Dirichlet-to-Neumann
	map $\Lambda_C:\mathcal F\to\mathcal F^*$ assigns to $h$ the traction
	$(C\varepsilon(u_{C,h}))\nu$ in the weak sense of~\eqref{tn:dn}.
	The associated \emph{boundary form} is
	$(f,g)\mapsto\langle\Lambda_C f,g\rangle$ on $\mathcal F\times\mathcal F$.
	
	Each measurement records the work of the traction against the
	prescribed displacement $h$. This \emph{boundary energy} satisfies
	\[
	W_C(h)=\langle\Lambda_C h,h\rangle
	=\min_{v|_{\partial\Omega}=h}
	\int_\Omega (C\varepsilon(v)):\varepsilon(v)\,\mathrm dx .
	\]
	The minimum is taken over $H^1(\Omega;\R^3)$ and attained at
	$u_{C,h}$, as proved in Section~\ref{tn:well-posed}. Thus $W_C(h)$
	equals twice the stored elastic energy.
	
	\subsection{The inverse problem}\label{intro:local}
	
	We seek to determine the stiffness field $C$ from finitely many
	boundary energies. To study uniqueness and stability, we compare
	two possible fields $C_1,C_2$ near a known constant positive definite
	background $C_0\in\mathcal E$. We write $U\Subset\Omega$ if
	$\overline U$ is a compact subset of $\Omega$. Fix a compact set
	$K\Subset\Omega$ containing a ball. Both fields may vary on $K$
	and agree with $C_0$ outside $K$. Thus
	\[
	C_i=C_0+H_i,\qquad H_i\in X_K
	=\{H\in X:H=0\ \text{a.e. in }\Omega\setminus K\},\qquad i=1,2.
	\]
	Write $S=C_1-C_2$ and $d=\max_{i=1,2}\|C_i-C_0\|_X$.
	
	Fix an indexed family $\mathcal H=(h_j)_{j=1}^m$, $m\ge1$, of
	normalized real boundary displacements. Repetitions are allowed. We use
	the same family for both media. For a stiffness field $C$, the measured data are
	\[
	\mathscr M_{\mathcal H}(C)=
	\big(W_C(h_j)\big)_{j=1}^m
	=\big(\langle\Lambda_C h_j,h_j\rangle\big)_{j=1}^m\in\R^m .
	\]
	
	Fix $0<\alpha\le1$ and $0<M<\infty$. For a continuous field
	$S:\Omega\to\mathcal E$ define the H\"older seminorm
	\[
	[S]_\alpha=\sup_{\substack{x,y\in\Omega\\x\ne y}}
	\frac{\|S(x)-S(y)\|_{\mathcal L(V)}}{|x-y|^\alpha}.
	\]
	We write $C^{0,\alpha}(\Omega;\mathcal E)$ for the space of fields
	with finite norm $\|S\|_{C^{0,\alpha}}=\|S\|_X+[S]_\alpha$.
	At $\alpha=1$ this is the Lipschitz class. A field $S\in X_K$
	is an \emph{admissible difference} if it has a representative
	in this space satisfying
	\begin{equation}\label{tn:relative}
		\|S\|_{C^{0,\alpha}}\le M\|S\|_X .
	\end{equation}
	We call $(C_1,C_2)$ \emph{$(\alpha,M)$-admissible}, or simply
	\emph{admissible}, if both fields are uniformly positive definite
	and $S$ is an admissible difference.
	
	For fixed $\Omega,K,C_0,\alpha,M$ we seek a finite family $\mathcal H$ and a
	radius $\delta>0$ such that every admissible pair with $d<\delta$
	satisfies
	\[
	\mathscr M_{\mathcal H}(C_1)=\mathscr M_{\mathcal H}(C_2)
	\quad\Longrightarrow\quad C_1=C_2\quad\text{a.e. in }\Omega .
	\]
	We call this property \emph{local uniqueness}. The family $\mathcal H$ gives
	\emph{local Lipschitz stability} if there exist $L,\delta>0$ such
	that, for every admissible pair with $d<\delta$,
	\[
	\|C_1-C_2\|_X\le
	L\max_{1\le j\le m}|W_{C_1}(h_j)-W_{C_2}(h_j)| .
	\]
	In both formulations, the same displacements and constants apply to
	every admissible pair in the neighborhood. For an individual pair
	with distinct boundary maps, polarization in~\eqref{tn:polarization}
	yields a single displacement that distinguishes the two media.
	
	Whenever nonzero admissible differences exist, let $m_{\mathrm u}(M)$
	and $m_{\mathrm{Lip}}(M)$ denote the minimum numbers of scalar boundary measurements
	required for local uniqueness and local Lipschitz stability,
	respectively. Write $\mathcal L_{\mathrm{opt}}(C_0,M)$ for the infimum
	of $L$ in the preceding estimate over all finite families of normalized
	real boundary displacements and all positive radii $\delta$.
	We use the convention $\min\varnothing=\inf\varnothing=+\infty$.
	By homogeneity of $W_C$, renormalization in an equivalent boundary norm
	preserves $m_{\mathrm u}(M)$ and $m_{\mathrm{Lip}}(M)$.
	The optimal constant may depend on the norm.
	
	Condition~\eqref{tn:relative} constrains the change in stiffness.
	For example, if $C_i=C_0+H+F_i$ with $H,F_i\in X_K$, the common
	part $H$ may be discontinuous and cancels in $S=F_1-F_2$. If the
	$F_i$ lie in a fixed finite-dimensional subspace of
	$X_K\cap C^{0,\alpha}(\Omega;\mathcal E)$, equivalence of norms
	gives a common $M$ for all pairwise differences. More generally,
	local uniqueness gives injectivity on every collection of media
	in the neighborhood whose pairwise differences satisfy~\eqref{tn:relative}.
	
	For $M\le1$, \eqref{tn:relative} gives $[S]_\alpha=0$, so $S$ is
	constant and hence zero by its support in $K$.
	For $M>1$ fix the unit of length and write
	$\ell_M=(M-1)^{-1/\alpha}$. Then~\eqref{tn:relative} is equivalent to
	\[
	\|S(x)-S(y)\|_{\mathcal L(V)}
	\le \|S\|_X\left(\frac{|x-y|}{\ell_M}\right)^\alpha .
	\]
	If $x'=a x$, $a>0$, and $S'(x')=S(x)$, then
	$[S']_\alpha=a^{-\alpha}[S]_\alpha$. The equivalent bound has
	$M'-1=a^{-\alpha}(M-1)$ and $\ell_{M'}=a\ell_M$.
	The ratio of $\ell_M$ to a specimen length is thus independent
	of the units. The condition limits changes comparable to the
	maximum contrast. It allows smaller oscillations on shorter scales.
	
	Under an absolute H\"older bound on each $H_i$ alone, every finite
	family of prescribed displacements admits distinct media with
	identical data. Indeed, choose an
	$(m+1)$-dimensional subspace of $C_c^\infty(\operatorname{int}K;\mathcal E)$,
	the space of smooth fields compactly supported in $\operatorname{int}K$ and
	extended by zero. For each sufficiently small $t>0$, apply
	Borsuk--Ulam to $Z\mapsto\mathscr M_{\mathcal H}(C_0+tZ)$ on its
	$X$-unit sphere, as in Step~1 of the proof of Proposition~\ref{fw:affine}. The
	resulting pair $C_0\pm tZ_t$ has identical data and tends to $C_0$
	in $C^{0,\alpha}$ by equivalence of norms. The ratio
	$\|S\|_{C^{0,\alpha}}/\|S\|_X$ for $S\ne0$ is invariant under nonzero rescaling of
	the difference.
	
	\subsection{Main results}\label{intro:results}
	
	The kernel of the full linearized boundary map determines the
	range of $M$ for which finitely many boundary energy measurements give local uniqueness.
	
	Write $D\Lambda_{C_0}$ for the Fr\'echet derivative of the boundary
	map in the $X$ norm, with values in $\mathcal L(\mathcal F,\mathcal F^*)$
	equipped with the operator norm $\|\cdot\|_{\mathrm{op}}$
	(Lemma~\ref{tn:two-point}). A \emph{kernel direction} is a nonzero
	$Z\in X$ with $D\Lambda_{C_0}[Z]=0$. An \emph{interior perturbation}
	has compact support in $\Omega$.
	For $0\ne Z\in X_K\cap C^{0,\alpha}(\Omega;\mathcal E)$
	define
	\begin{equation}\label{fw:thresholds}
		\begin{gathered}
			\mathcal R_\alpha(Z)=\frac{\|Z\|_{C^{0,\alpha}}}{\|Z\|_X},\\
			m_{\mathrm{all}}=\inf_Z\mathcal R_\alpha(Z),\qquad
			m_{\mathrm{ker}}=\inf_{Z:\,D\Lambda_{C_0}[Z]=0}\mathcal R_\alpha(Z).
		\end{gathered}
	\end{equation}
	Both infima range over nonzero fields in this space, with
	$\inf\varnothing=+\infty$. We write $m_{\mathrm{ker}}(C_0)$
	when the dependence on the background matters. The compactness
	argument in Section~\ref{fw:geometry-sec} shows that each finite
	infimum is attained. For
	$M<m_{\mathrm{all}}$ every admissible pair consists of identical
	media. At $m_{\mathrm{ker}}$, if finite, a nonzero kernel
	direction first becomes admissible.
	
	For a multi-index $\nu=(\nu_1,\nu_2,\nu_3)$ of nonnegative
	integers, write $|\nu|=\sum_j\nu_j$, $x^\nu=\prod_jx_j^{\nu_j}$
	and $\partial^\nu=\prod_j\partial_j^{\nu_j}$. For a stiffness field
	$F$ with continuous derivatives through order $k$ up to the boundary,
	we use $\|F\|_{C^k(\overline\Omega)}=\max_{|\nu|\le k}\|\partial^\nu F\|_X$.
	A unit field has $X$-norm one. In the next theorem the stability
	constant in Section~\ref{intro:local} is written as $L=1/\gamma_M$.
	
	\begin{theorem}\label{thm:dichotomy}
		Fix $\Omega,K,C_0$, the boundary norm and $0<\alpha\le1$ as above.
		For each finite $M\ge m_{\mathrm{all}}$ the following are equivalent.
		\begin{enumerate}
			\item $M<m_{\mathrm{ker}}$.
			\item There exist a finite family $\mathcal H$ of normalized real boundary displacements
			and constants $\gamma_M,\delta>0$ such that every admissible pair
			with $d<\delta$ satisfies
			\begin{equation}\label{fw:dichotomy}
				\max_{h\in\mathcal H}|W_{C_1}(h)-W_{C_2}(h)|
				\ge\gamma_M\|C_1-C_2\|_X .
			\end{equation}
			\item Some finite family of normalized real boundary displacements gives local uniqueness.
		\end{enumerate}
		If $M\ge m_{\mathrm{ker}}$, then for every finite-dimensional
		subspace $\mathcal G\subset\mathcal F$ and every $\delta>0$
		there are distinct admissible $C^{0,\alpha}$ media with $d<\delta$
		such that
		\[
		\langle\Lambda_{C_1}f,g\rangle=\langle\Lambda_{C_2}f,g\rangle
		\qquad(f,g\in\mathcal G).
		\]
		If $M>m_{\mathrm{ker}}$, then for every integer $k\ge0$ the pair
		can in addition be chosen so that
		\[
		\begin{gathered}
			C_i-C_0\in C_c^\infty(\operatorname{int}K;\mathcal E)\qquad(i=1,2),\\
			\max_{i=1,2}\|C_i-C_0\|_{C^k(\overline\Omega)}<\delta .
		\end{gathered}
		\]
	\end{theorem}
	
	The acoustic determinant of $C_0$ determines whether
	$m_{\mathrm{ker}}$ is finite.
	For $a,p\in\R^3$ let $(a\otimes p)_{ij}=a_i p_j$ and
	$a\odot p=(a\otimes p+p\otimes a)/2$. The acoustic matrix
	$\Gamma_{C_0}(p)$ is the symmetric matrix determined by
	\[
	a^{\mathsf T}\Gamma_{C_0}(p)b
	=(C_0(a\odot p)):(b\odot p)
	\qquad(a,b\in\R^3).
	\]
	We call $\det\Gamma_{C_0}(p)$ the \emph{acoustic determinant}.
	
	Write $I_j$ for the identity matrix of size $j$. Let $C$ be a
	positive definite isotropic elasticity tensor with Lam\'e parameters
	as in~\eqref{tn:background}. A linear congruence of $C$ has the form
	\[
	E\longmapsto |\det R|^{-1}R\big(C(R^{\mathsf T}ER)\big)R^{\mathsf T}
	\]
	for an invertible real $3\times3$ matrix $R$. We denote the
	family of all such congruences, as $C$ and $R$ vary, by $\Psi$.
	We call the members of this seven-dimensional family
	\emph{exceptional backgrounds}. The normalized representation is given in~\eqref{gen:exceptional-family}.
	Theorem~\ref{thm:generic} gives
	\begin{equation}\label{main:exceptional}
		\begin{aligned}
			m_{\mathrm{ker}}<\infty
			&\iff \ker D\Lambda_{C_0}\cap X_K\ne\{0\}
			\iff C_0\in\Psi\\
			&\iff \det\Gamma_{C_0}(p)=(p^{\mathsf T}Q_{\mathrm{ac}}p)^3
			\quad\text{for some }Q_{\mathrm{ac}}=Q_{\mathrm{ac}}^{\mathsf T}>0 .
		\end{aligned}
	\end{equation}
	
	The cube condition is a polynomial identity in $p$. For $C_0\in\Psi$,
	every ball in $\operatorname{int}K$ supports a nonzero smooth kernel
	field by Section~\ref{cl:invisible}. The value of the finite threshold
	also depends on $K$ and $\alpha$.
	
	Write $B_r(x)=\{y\in\R^3:|y-x|<r\}$, omitting the center when
	it is clear. For $K=\overline{B_R(x_c)}$, Proposition~\ref{fw:geometry} gives
	\[
	m_{\mathrm{all}}=1+R^{-\alpha}
	<1+\left(\frac{3}{2R}\right)^\alpha<m_{\mathrm{ker}} .
	\]
	For this ball and $C_0\in\Psi$, the interval
	$[m_{\mathrm{all}},m_{\mathrm{ker}})$ has positive length.
	For each $M$ in this interval, nonzero admissible differences
	exist and finitely many measurements suffice for local uniqueness.
	
	For every $Z\in\ker D\Lambda_{C_0}$, the analyticity established
	in Lemma~\ref{tn:two-point} and cancellation of the even powers of $t$ give
	\[
	\|\Lambda_{C_0+tZ}-\Lambda_{C_0-tZ}\|_{\mathrm{op}}
	=O(|t|^3)\qquad(t\to0).
	\]
	If $Z$ is a nonzero admissible difference, the pair
	$(C_0+tZ,C_0-tZ)$ is admissible for all sufficiently small $|t|$.
	For $t\ne0$, the ratio of the left-hand side to the distance
	$2|t|\,\|Z\|_X$ between the two fields is $O(t^2)$.
	This proves the necessity of the kernel condition for local
	Lipschitz stability.
	To obtain exact equality of the prescribed finite data, we vary the
	midpoint while keeping the difference equal to $2tZ$. At
	$M=m_{\mathrm{ker}}<\infty$, this preserves admissibility for
	every minimizing direction $Z$.
	
	\begin{theorem}\label{thm:threshold}
		Let $Z\in X_K\cap C^{0,\alpha}(\Omega;\mathcal E)$ satisfy
		$\|Z\|_X=1$ and $D\Lambda_{C_0}[Z]=0$.
		Fix a finite-dimensional subspace $\mathcal G\subset\mathcal F$
		and a ball $U\Subset\operatorname{int}K$ containing a point where
		$Z$ is nonzero. Let $p$ be the dimension of $\mathcal G$
		modulo traces of rigid displacements $x\mapsto a+Bx$,
		where $a\in\R^3$, $B\in\R^{3\times3}$ and $B^{\mathsf T}=-B$.
		
		There are a fixed subspace $\mathcal W\subset C_c^\infty(U;\mathcal E)$
		of dimension at most $1+p(p+1)/2$ and constants $c,\delta_0>0$
		with the following property. For every $0<\delta\le\delta_0$
		there is an even real analytic map $t\mapsto H_\delta(t)\in\mathcal W$
		on a neighborhood of $[-c\delta,c\delta]$. For $|t|\le c\delta$
		the stiffness fields $C_\pm(t)=C_0+H_\delta(t)\pm tZ$ are uniformly
		positive definite and satisfy
		\begin{equation}\label{ep:pair}
			\begin{gathered}
				\max_\pm\|C_\pm(t)-C_0\|_X<\delta,\qquad
				\|H_\delta(t)\|_{C^k(\overline\Omega)}\le L_k\delta
				\quad(k=0,1,\ldots),\\
				\langle(\Lambda_{C_+(t)}-\Lambda_{C_-(t)})f,g\rangle=0
				\qquad(f,g\in\mathcal G).
			\end{gathered}
		\end{equation}
		The space and constants may depend on $Z,\mathcal G,U$ and the
		fixed setting. They are independent of $\delta$ and $t$.
	\end{theorem}
	
	At $M=m_{\mathrm{ker}}<\infty$, choose a unit minimizer $Z$ and
	take $\mathcal G$ to be the span of the prescribed displacements. For $t\ne0$
	the difference satisfies $\mathcal R_\alpha(2tZ)=m_{\mathrm{ker}}$.
	At $t=c\delta$ the separation in $X$ is $2c\delta$, while both
	perturbations are $O(\delta)$ in $C^{0,\alpha}$. This order of
	separation is optimal for fixed $\mathcal G$ by the triangle
	inequality. The pair may depend on $\mathcal G$. For $C_0\in\Psi$
	and $M\ge m_{\mathrm{ker}}$, local uniqueness for the \emph{full}
	nonlinear Dirichlet-to-Neumann map remains open.
	
	Theorem~\ref{thm:threshold} gives even curves $H_\delta$ whose
	values at zero may depend on $\delta$. Proposition~\ref{ep:local}
	also gives a single real analytic curve $H$ with $H(0)=0$.
	For $M>m_{\mathrm{ker}}$, Proposition~\ref{ep:strict} provides
	a smooth difference direction.
	
	An \emph{affine boundary displacement} is the trace of $x\mapsto a+Bx$ with
	$a\in\R^3$ and $B\in\R^{3\times3}$. When one medium is fixed at
	$C_0\in\Psi$, a single energy measurement with an affine boundary displacement distinguishes it from every
	uniformly positive definite $C_0+tZ$ with $t\ne0$ and $Z$ a nonzero
	interior kernel direction. For general admissible differences from this fixed reference,
	Section~\ref{ex:transport} gives a finite family of displacements with
	a quadratic lower bound under a sign condition on a spatial
	average. The exponent in~\eqref{ex:one-sided} is optimal for
	$M\ge m_{\mathrm{ker}}$.
	
	Theorem~\ref{thm:dichotomy} allows us to choose the boundary displacements. We now
	fix $\mathcal H$ as in Section~\ref{intro:local} and determine when
	it gives local Lipschitz stability. Its measurement map has derivative
	\[
	D\mathscr M_{\mathcal H}(C_0)[Z]
	=\big(\langle D\Lambda_{C_0}[Z]h_j,h_j\rangle\big)_{j=1}^m .
	\]
	We define the threshold of $\mathcal H$ by
	\[
	m_{\mathcal H}=\inf_{Z:\,D\mathscr M_{\mathcal H}(C_0)[Z]=0}
	\mathcal R_\alpha(Z),
	\]
	where the infimum ranges over the same nonzero fields as
	in~\eqref{fw:thresholds}. Two media can agree on all measured
	energies and differ on a mixed pairing on $\operatorname{span}\mathcal H$.
	For a ball $K$ and $\alpha=1$, Section~\ref{fw:affine-sec} compares
	the thresholds for six affine boundary displacements and for the
	full boundary form on their span.
	
	\begin{theorem}\label{thm:list}
		For every finite family $\mathcal H=(h_j)_{j=1}^m$, $m\ge1$, of
		normalized real boundary displacements,
		$m_{\mathcal H}$ is finite and attained. For finite
		$M\ge m_{\mathrm{all}}$ the following assertions hold.
		\begin{enumerate}
			\item The family $\mathcal H$ gives local Lipschitz stability in the sense of
			\eqref{fw:dichotomy} if and only if $M<m_{\mathcal H}$.
			\item Suppose $M=m_{\mathcal H}$ and a unit minimizer $Z$
			has a point $x_0\in\operatorname{int}K$ at which
			\[
			(a,\xi)\longmapsto (Z(x_0)(a\odot\xi)):(a\odot\xi)
			\]
			takes both signs on $\R^3\times\R^3$. Then there exists $c>0$
			such that, for every sufficiently small $\delta>0$, there are
			distinct admissible media with $d<\delta$, $C_1-C_2=2c\delta Z$
			and $\mathscr M_{\mathcal H}(C_1)=\mathscr M_{\mathcal H}(C_2)$.
			Both perturbations are $O(\delta)$ in $C^{0,\alpha}$.
			
			\item If $M>m_{\mathcal H}$, there are a fixed unit field
			$W\in C_c^\infty(\operatorname{int}K;\mathcal E)$ with
			$\mathcal R_\alpha(W)<M$ and a real analytic curve $H(t)$
			through zero in a fixed subspace of
			$C_c^\infty(\operatorname{int}K;\mathcal E)$ of dimension
			at most $m+1$ such that, for all sufficiently small $t\ne0$,
			the distinct admissible media $C_\pm(t)=C_0+H(t)\pm tW$ satisfy
			\[
			\begin{gathered}
				\mathscr M_{\mathcal H}(C_+(t))=\mathscr M_{\mathcal H}(C_-(t)),\\
				\max_\pm\|C_\pm(t)-C_0\|_{C^k(\overline\Omega)}
				=O_k(|t|)\qquad(k=0,1,\ldots).
			\end{gathered}
			\]
		\end{enumerate}
		Moreover,
		\begin{equation}\label{fw:sup-threshold}
			m_{\mathrm{ker}}=\sup_{\mathcal H\text{ finite}}m_{\mathcal H} .
		\end{equation}
	\end{theorem}
	
	At $M=m_{\mathcal H}$, the admissible differences include a unit
	minimizer in $\ker D\mathscr M_{\mathcal H}(C_0)$. If
	$m_{\mathcal H}=m_{\mathrm{ker}}<\infty$, every unit minimizer
	for $m_{\mathrm{ker}}$ also minimizes the quotient defining
	$m_{\mathcal H}$, since
	\[
	\ker D\Lambda_{C_0}\subseteq\ker D\mathscr M_{\mathcal H}(C_0).
	\]
	The proof of Theorem~\ref{thm:threshold} shows that the form
	in~\textup{(ii)} takes both signs wherever such a minimizer is nonzero.
	Local uniqueness remains open when $M=m_{\mathcal H}<m_{\mathrm{ker}}$
	and, for each unit minimizer and each $x_0\in\operatorname{int}K$,
	the form in~\textup{(ii)} is either nonnegative for all $a,\xi$
	or nonpositive for all $a,\xi$.
	
	\subsection{Optimal bounds on the number of measurements and the Lipschitz constant}\label{intro:count}
	
	For every constant background and every $M\ge m_{\mathrm{all}}$,
	at least 21 scalar measurements are necessary. When
	$K=\overline{B_R(x_c)}$ and $\alpha=1$, Proposition~\ref{fw:affine}
	gives the exact count
	\[
	m_{\mathrm u}(M)=m_{\mathrm{Lip}}(M)=21
	\qquad \left(1+\frac1R\le M<1+\frac{\sqrt2}{R}\right).
	\]
	The same 21 affine boundary displacements suffice throughout this
	interval. At the upper endpoint, there exist distinct admissible media
	arbitrarily close to $C_0$ whose boundary forms agree on all affine
	boundary displacements.
	Proposition~\ref{fw:geometry} and Theorem~\ref{thm:dichotomy} give
	Lipschitz stability there for a suitable finite family containing
	a nonaffine displacement.
	The exact values of $m_{\mathrm u}(M)$ and $m_{\mathrm{Lip}}(M)$
	at this endpoint remain open.
	
	For a positive definite constant background $C$, define the distance
	to $\Psi$ in the operator norm, truncated at one, by
	\[
	\Delta(C)=\min\left\{1,\inf_{C_*\in\Psi}
	\|C-C_*\|_{\mathcal L(V)}\right\}.
	\]
	For positive quantities $f$ and $g$ we write $f\asymp g$ if
	$f/g$ is bounded above and below by positive constants independent
	of the limiting parameter. For $C_0\notin\Psi$, Theorem~\ref{qt:count}
	gives, as $M\to\infty$,
	\[
	\begin{aligned}
		m_{\mathrm u}(M)&\asymp m_{\mathrm{Lip}}(M)\asymp M^{3/\alpha},\\
		\log\!\big(\Delta(C_0)\mathcal L_{\mathrm{opt}}(C_0,M)\big)
		&\asymp M^{1/\alpha}.
	\end{aligned}
	\]
	Both estimates are uniform over bounded classes of backgrounds
	outside $\Psi$ with a common coercivity bound $C_0\succeq\kappa I_V$ for some $\kappa>0$.
	For each such $C_0$ and all sufficiently large $M$, a single family
	of at most $LM^{3/\alpha}$ normalized boundary displacements gives the stability estimate
	with constant $L\Delta(C_0)^{-1}e^{LM^{1/\alpha}}$ whenever
	$d<c\Delta(C_0)e^{-LM^{1/\alpha}}$, with uniform $c,L>0$.
	The lower bound on the stability constant also holds for the
	full nonlinear boundary map.
	
	For each fixed sufficiently large $M$, the optimal constant grows like
	$\Delta(C_0)^{-1}$ as $C_0$ approaches $\Psi$ within the class.
	For $C_*\in\Psi$ and $m_{\mathrm{all}}\le M<m_{\mathrm{ker}}(C_*)$,
	Theorem~\ref{qt:count}\textup{(i)} gives a single family of boundary
	displacements with uniform Lipschitz stability in a neighborhood of $C_*$.
	
	For fixed geometry and $C_0\notin\Psi$, let $r_K$ denote the
	inradius of $K$ as in~\eqref{fw:inradius}. As $\ell_M/r_K\to0$,
	\[
	m_{\mathrm u}(M)\asymp m_{\mathrm{Lip}}(M)
	\asymp (r_K/\ell_M)^3,\qquad
	\log\mathcal L_{\mathrm{opt}}(C_0,M)\asymp r_K/\ell_M .
	\]
	The minimum number of measurements is comparable to the number of
	cubes of side $\ell_M$ needed to cover $K$. A family of
	this size achieves the optimal exponential order of the Lipschitz
	constant in $r_K/\ell_M$.
	
	\subsection{Main ideas and organization of the proofs}\label{intro:proofs}
	
	For boundary displacements $f,g$, the derivative~\eqref{tn:derivative}
	pairs a stiffness perturbation $Z$ with the symmetrized product
	$\mathscr E_C(f,g)$ of the two equilibrium strains.
	The stress-to-strain operator $\mathcal P_C$ in~\eqref{tn:stress}
	describes the variation of the strains with $C$. For a constant
	background the acoustic matrix enters both the computation of the
	linearized kernel and the analysis of higher variations.
	
	Fix a constant background $C$ and linearly independent $k,n\in\R^3$.
	The quadratic matrix pencil $z\mapsto\Gamma_C(n+zk)$ is independent
	of the spatial variable. Write $G=F_Z(k)$ as in~\eqref{tk:transform}.
	Section~\ref{cl:planes} associates to this pencil a companion matrix $\mathsf T$ and
	a strain map $\mathcal S(a,b)=n\odot a+k\odot b$. In the standard
	basis of $\C^6$ let $Q_G$ be the matrix of the bilinear form
	$(v,w)\mapsto(G\mathcal S(v)):\mathcal S(w)$. Define
	\[
	\mathcal A_{\mathsf T}(\mathsf X)
	=\mathsf T^{\mathsf T}\mathsf X-\mathsf X\mathsf T
	\qquad(\mathsf X\in\C^{6\times6}).
	\]
	Using pairs of solutions whose exponent vectors sum to $k$,
	Lemma~\ref{cl:sep} recovers the blocks of $Q_G$ between generalized
	eigenspaces for distinct roots.
	By~\eqref{cl:matrix-test}, these blocks vanish exactly when
	$\mathcal A_{\mathsf T}^6(Q_G)=0$.
	
	We vary the plane spanned by $k,n$ while keeping $G$ fixed.
	Outside $\Psi$, three suitably chosen planes determine all 21
	components of $G$ for $k$ in a nonempty open subset of $\R^3$
	(Section~\ref{cl:full-rank}). Appendix~\ref{app:acoustic} supplies the
	normal forms for repeated factors. For a congruence $C=C_A\in\Psi$
	with $A=P^{1/2}$, $P>0$ and $\det P=1$ as
	in~\eqref{gen:exceptional-family}, any three
	distinct planes through $k\ne0$ leave one undetermined line.
	Its generator $B_A(k)$, defined in~\eqref{ex:symbol}, is the symbol
	of a fourth-order operator. Section~\ref{sec:trace-kernel} writes
	each interior kernel field as $Z=B_A(\partial)\beta_A$ for a scalar
	potential $\beta_A$. Exterior sources impose the additional condition
	$\operatorname{supp}\nabla\beta_A\Subset\Omega$.
	
	Section~\ref{sec:threshold} uses the moments~\eqref{ex:moments} to
	separate the thresholds on a ball. For general $K$ and
	$m_{\mathrm{all}}\le M<m_{\mathrm{ker}}$, every normalized admissible
	difference in $\mathcal Z_M$ defined by~\eqref{fw:directions} is detected
	by a linearized energy measurement. Compactness gives a finite family
	$\mathcal H$ of normalized boundary displacements such that
	\[
	\min_{Z\in\mathcal Z_M}\max_{h\in\mathcal H}
	\big|\langle D\Lambda_{C_0}[Z]h,h\rangle\big|>0.
	\]
	The error estimate $O(d\|S\|_X)$ in~\eqref{fw:energy-remainder}
	is uniform in the ratio $\|S\|_X/d$ for $d>0$.
	This yields local Lipschitz stability. For the converse,
	identity~\eqref{ex:pointwise} implies the sign condition of
	Theorem~\ref{thm:list}\textup{(ii)} for each nonzero continuous
	interior kernel direction.
	
	To obtain exact agreement of finite data for a prescribed
	difference direction $Z$, we vary the midpoint of the two media.
	The derivative of the midpoint equation is a mixed second
	variation whose range may be a proper subspace of the data space.
	For a direction satisfying the sign condition in
	Theorem~\ref{thm:list}\textup{(ii)}, Lemma~\ref{ep:index}
	shows that every nonzero linear functional on the orthogonal
	complement of this range gives a quadratic form with infinite positive
	and negative indices when applied to the projected third variation.
	We use these subspaces to find a zero of the
	quadratic term at which its derivative is onto. This reduces the
	midpoint equation to finitely many smooth perturbations.
	Section~\ref{sec:exact} analyzes the third variation using
	$\mathcal P_C$ and the symbol $R_C$ obtained from $\Gamma_C^{-1}$
	in~\eqref{cl:response}.
	
	Section~\ref{qt:section} uses $\mathcal A_{\mathsf T}^6$ again.
	For $C=C_*+tH$ with $C_*\in\Psi$, the sixth power makes the two
	diagonal blocks of the test $O(t^2)$ by~\eqref{qt:matrix-jet}.
	Lemma~\ref{qt:tangent} detects each nonzero normal variation at
	some frequency to first order. This yields the factor $\Delta(C)^{-1}$
	in~\eqref{qt:one}. On a cube of uniform size,
	Lemma~\ref{qt:cube} controls each Fourier value by a bounded number
	of linearized boundary measurements. Interpolation and Fourier
	cutoff in Lemma~\ref{qt:sampling} then give the upper bound on the number of measurements.
	
	Continuity of the measurements suffices for the dimension argument
	in~\eqref{fw:dimension}. The lower bound on the Lipschitz constant
	uses spatial analyticity of the strains. Near $\Psi$ we impose vanishing moments
	on kernel fields at a nearby exceptional background. Analyticity
	in the stiffness supplies the factor $\Delta(C_0)$ in the exponentially
	small upper bound on the linearized boundary data.
	
	\subsection{Related work and contributions}\label{intro:related}
	
	For smooth isotropic media with shear modulus sufficiently close
	to a constant, early uniqueness results for the full nonlinear
	boundary map are due to Nakamura and Uhlmann~\cite{NU,NUerr} and
	Eskin and Ralston~\cite{ER}. At a constant isotropic background,
	Ikehata~\cite{Ikehata} derived inversion formulas for the linearized
	Lam\'e parameters. Yang and Zhai~\cite[Theorem~1]{YangZhai} proved
	linearized uniqueness for transversely isotropic perturbations with
	a known axis. Constantinescu et~al.~\cite{CSS} used reciprocity to
	obtain equations for cubic and orthotropic perturbations.
	
	Related criteria involving root multiplicities occur in Ikehata's
	work on two-dimensional plates~\cite{IkehataPlate,IkehataStroh}.
	For three-dimensional elasticity, Pouya~\cite[Section~6.2.3, (70)]{Pouya}
	characterized $\Psi$ in terms of the quartic forms of the stiffness
	and its inverse. As explained in Section~\ref{cl:acoustic-def},
	Theorem~\ref{thm:generic} identifies the same family from the
	acoustic determinant alone. It also shows that these are precisely
	the constant backgrounds at which the full linearized boundary
	map has a nonzero interior kernel for unrestricted anisotropic
	perturbations.
	
	On known partitions, Lipschitz estimates are available for
	piecewise constant conductivities~\cite{AV} and Lam\'e
	parameters~\cite{BFV}, including local elastic data with nonflat
	interfaces~\cite[Theorem~2.4]{BerettaEtAl}. Eberle et~al.~\cite{EHMR}
	treated ordered pairs of Lam\'e parameters in a finite-dimensional
	model using the Neumann-to-Dirichlet map. For piecewise homogeneous
	anisotropic media, C\^arstea, Honda and
	Nakamura~\cite[Theorems~2.1 and~2.2]{CHN} proved uniqueness under
	interface hypotheses. On a fixed partition,
	C\^arstea~\cite[Corollary~6.4]{CarsteaAnalytic} obtained H\"older
	stability from finitely many localized boundary pairings on cells
	reachable from the measured boundary through a chain of interfaces
	satisfying the geometric hypotheses of that work.
	
	For finite-dimensional families of piecewise analytic
	conductivities, Harrach~\cite{Harrach} proved uniqueness and
	Lipschitz stability both for sufficiently many electrode
	measurements and for finite-dimensional projections of the
	continuum boundary map. Alberti and Santacesaria~\cite{ASCalderon}
	established stability from finite measurements for a known
	finite-dimensional coefficient space in the Calder\'on problem.
	Their general framework~\cite[Theorem~2]{AlbertiSantacesaria}
	transfers full-data Lipschitz stability to projected data under
	a bound on the derivative of the discarded part. Alberti, Arroyo
	and Santacesaria~\cite{AAS} treated finite-dimensional manifolds.
	
	Alberti et~al.~\cite{APSS} proved that, under their separation and
	sampling assumptions, $2p+1$ independent random scalar measurements
	almost surely distinguish all pairs in a $p$-dimensional real analytic model.
	For suitable $p$-dimensional conductivity models, Alberti, Sanna
	and Santacesaria~\cite[Theorems~3.1 and~3.2]{ASSRandom} obtain
	uniqueness from the voltage generated by one random boundary
	current. They also prove that $2p+1$ random scalar measurements of this
	voltage suffice almost surely, with Lipschitz stability on compact
	sets under additional hypotheses.
	
	In our setting, both stiffness fields vary in the infinite-dimensional
	affine space $C_0+X_K$. Condition~\eqref{tn:relative} bounds the
	H\"older norm of $S=C_1-C_2$ relative to $\|S\|_X$. The fields may
	share an unknown discontinuous component, which cancels in $S$.
	For $M<m_{\mathrm{ker}}$, we combine the linearization principle of
	Stefanov and Uhlmann~\cite{StefanovUhlmann} with compactness of the
	normalized admissible differences to obtain Lipschitz stability from
	finitely many boundary energy measurements.
	
	For exact agreement of finite data, Chesnel, Hyv\"onen and
	Staboulis~\cite[Section~3]{CHS} constructed distinct planar conductivities
	with identical point electrode data using a dual system of products
	of background gradients. Bera, Bonnet-Ben Dhia and Chesnel~\cite{BBC}
	used surjectivity of a scattering differential to continue solutions
	along a level set. In Theorem~\ref{thm:threshold} we prescribe
	the difference direction in the kernel of the full linearized map
	and adjust the midpoint to obtain exact agreement of the nonlinear
	boundary forms on any prescribed finite-dimensional space of
	boundary displacements. This gives the converse in
	Theorem~\ref{thm:dichotomy}, including the endpoint
	$M=m_{\mathrm{ker}}<\infty$.
	
	Mandache~\cite{Mandache} proved exponential instability for the
	Schr\"odinger inverse problem. Rondi~\cite{Rondi} quantified the
	deterioration of Lipschitz stability as the number of conductivity
	subregions increases. Koch, R\"uland and Salo~\cite{KRS} developed
	general instability mechanisms based on smoothing properties of
	forward operators.
	For $C_0\notin\Psi$, Theorem~\ref{qt:count} determines both the
	order of the minimum number of scalar boundary measurements and
	the order of the logarithm of the optimal stability constant
	as the resolution increases. It also quantifies the loss of
	stability as the background approaches $\Psi$.
	
	\section{The boundary map for static elasticity}\label{sec:setting}
	
	We justify the traction and energy formulas of
	Section~\ref{intro:model} and derive the two-point
	estimate~\eqref{tn:remainder} for the error in approximating
	$\Lambda_{C_1}-\Lambda_{C_2}$ by $D\Lambda_{C_0}[C_1-C_2]$.
	For constant backgrounds we then extend the derivative to
	compactly supported distributions using interior regularity.
	
	\subsection{The direct problem and the boundary map}\label{tn:well-posed}
	
	Put $c_0=\min_{|E|=1}(C_0E):E>0$.
	Then $\|C-C_0\|_X\le c_0/2$ implies $C\succeq(c_0/2)I_V$.
	For an isotropic background the Lam\'e parameters $\lambda,\mu$ give
	\begin{equation}\label{tn:background}
		\begin{gathered}
			C_0 E=2\mu E+\lambda(\tr E)I_3,\qquad \mu>0,\quad 3\lambda+2\mu>0,\\
			c_0=\min(2\mu,3\lambda+2\mu).
		\end{gathered}
	\end{equation}
	On deviatoric strains ($\tr E=0$), $C_0$ acts by multiplication by
	$2\mu$. On spherical strains ($E=aI_3$), it acts by multiplication
	by $3\lambda+2\mu$.
	
	We omit the domain and value space when clear and write
	$\|\cdot\|_p$ for the $L^p$ norm. Constants in estimates may
	change from line to line.
	
	We abbreviate the space $H_0^1(\Omega;\R^3)$ of displacements
	with zero trace by $H_0^1$ and its continuous dual
	$H^{-1}(\Omega;\R^3)$ by $H^{-1}$.
	For $G\in X$ define the bilinear form and the associated
	differential operator by
	\begin{equation}\label{tn:operator}
		b_G(u,v)=\int_\Omega (G\varepsilon(u)):\varepsilon(v)\,\mathrm dx,\qquad
		\mathscr L_G u=-\Div(G\varepsilon(u)).
	\end{equation}
	Here $u,v\in H^1(\Omega;\R^3)$. We regard $\mathscr L_G u$ as
	an element of $H^{-1}$ via
	$\langle\mathscr L_G u,v\rangle=b_G(u,v)$ for $v\in H_0^1$.
	Cauchy--Schwarz gives
	$|b_G(u,v)|\le\|G\|_X\|\varepsilon(u)\|_2\|\varepsilon(v)\|_2$.
	
	Fix a bounded linear right inverse
	$\operatorname{Ext}:\mathcal F\to H^1(\Omega;\R^3)$ of the trace
	map~\cite[Theorems~3.37 and~3.40]{McLean}. For $C\succeq\kappa I_V$
	with $\kappa>0$ and $f\in\mathcal F$, the equilibrium displacement
	$u_{C,f}$ solves
	\begin{equation}\label{tn:weak-dirichlet}
		u_{C,f}-\operatorname{Ext} f\in H_0^1,\qquad
		b_C(u_{C,f},v)=0\quad(v\in H_0^1).
	\end{equation}
	For $v\in C_c^\infty(\Omega;\R^3)$, integration by parts gives
	$\int_\Omega\partial_jv_i\,\partial_iv_j\,\mathrm dx
	=\|\Div v\|_2^2$. Expanding the strain norm and using density yields
	\begin{equation}\label{tn:korn}
		2\|\varepsilon(v)\|_2^2=\|\nabla v\|_2^2+\|\Div v\|_2^2
		\qquad(v\in H_0^1).
	\end{equation}
	Thus $b_C(v,v)\ge(\kappa/2)\|\nabla v\|_2^2$ on $H_0^1$.
	By Poincar\'e's inequality and the Lax--Milgram theorem,
	the equation for $w=u_{C,f}-\operatorname{Ext}f$, with right-hand
	side $-b_C(\operatorname{Ext}f,\cdot)$, has a unique
	solution in $H_0^1$~\cite[Corollaries~9.19 and~5.8]{Brezis}.
	Testing it with $w$ gives
	\[
	\kappa\|\varepsilon(w)\|_2
	\le \|C\|_X\|\varepsilon(\operatorname{Ext}f)\|_2.
	\]
	Using \eqref{tn:korn} and Poincar\'e's inequality to control the
	$H^1$ norm of $w$ by its strain norm, we obtain
	\[
	\|u_{C,f}\|_{H^1(\Omega)}
	\le L\left(1+\frac{\|C\|_X}{\kappa}\right)\|f\|_{\mathcal F}
	\]
	where $L$ depends only on $\Omega$, the fixed extension operator
	and the boundary norm.
	
	For $f,g\in\mathcal F$ the Dirichlet-to-Neumann map is given by
	\begin{equation}\label{tn:dn}
		\langle\Lambda_C f,g\rangle=b_C(u_{C,f},\operatorname{Ext}g)
		=b_C(u_{C,f},u_{C,g}).
	\end{equation}
	Since two lifts of $g$ differ by an element of $H_0^1$,
	\eqref{tn:weak-dirichlet} makes the pairing independent of the
	lift. The solution estimate and symmetry of $b_C$ imply that
	$\Lambda_C$ is bounded and symmetric. For $w\in H_0^1$,
	orthogonality gives $b_C(u_{C,f}+w,u_{C,f}+w)=W_C(f)+b_C(w,w)$,
	which proves the minimum principle in Section~\ref{intro:model}.
	
	For any bounded symmetric $A:\mathcal F\to\mathcal F^*$,
	the real polarization identity
	\begin{equation}\label{tn:polarization}
		4\langle Af,g\rangle
		=\langle A(f+g),f+g\rangle-\langle A(f-g),f-g\rangle
	\end{equation}
	recovers each mixed pairing from two values of the quadratic form.
	
	\subsection{Differentiability and linearization}\label{tn:linearization}
	
	The derivative pairs a stiffness perturbation $G$ with two strains
	$E,F$ through the scalar $(GE):F$. We first write this scalar
	as a trace on $V$.
	For $E,F,U\in V$, define the tensor product and its self-adjoint part by
	\[
	(E\otimes F)U=(F:U)E,\qquad
	E\boxtimes F=\frac12(E\otimes F+F\otimes E).
	\]
	We use $I$ for the identity when the space is clear.
	We distinguish the matrix trace $\tr E=\sum_i E_{ii}$ from the
	operator trace
	\[
	q(G)=\tr_V G=\sum_{i,j}G_{ijij}.
	\]
	By the minor symmetries, $G$ acts on all $3\times3$ matrices
	and annihilates the skew-symmetric subspace. Its trace in the basis
	of matrix units therefore equals $\tr_V G$. We apply $q$ pointwise
	to fields. On $\mathcal E$ we use the trace pairing
	$(G,H)\mapsto\tr_V(GH)$. Self-adjointness gives
	\begin{equation}\label{tn:trace-pairing}
		\tr_V\big(G(E\boxtimes F)\big)
		=\frac12\big((GE):F+(GF):E\big)=(GE):F .
	\end{equation}
	
	Pairing equilibria in different media gives both the difference
	of the boundary maps and its first-order approximation. We use
	the norm of the map from boundary displacement to strain,
	finite by Section~\ref{tn:well-posed},
	\begin{equation}\label{tn:strain-norm}
		\Theta_C=\sup_{\|f\|_{\mathcal F}\le1}
		\|\varepsilon(u_{C,f})\|_2<\infty .
	\end{equation}
	
	Write $D=D\Lambda_{C_0}$. For $f,g\in\mathcal F$, the symmetrized
	product of the two equilibrium strains is
	\[
	\mathscr E_C(f,g)=\varepsilon(u_{C,f})\boxtimes\varepsilon(u_{C,g}).
	\]
	
	For $C\succeq\kappa I_V$, use the form in~\eqref{tn:operator}.
	The strain induced by a stress field
	$F\in L^2(\Omega;V)$ is $\mathcal P_C F=\varepsilon(v)$, where
	\begin{equation}\label{tn:stress}
		v\in H^1_0,\qquad b_C(v,w)=\int_\Omega F:\varepsilon(w)\,\mathrm dx
		\quad(w\in H^1_0).
	\end{equation}
	Testing with $v$ gives $\|\mathcal P_C\|\le\kappa^{-1}$ on $L^2$.
	For stresses $F,G$ let $v_F,v_G$ be the solutions in~\eqref{tn:stress}.
	Testing each equation with the other solution gives
	\[
	\int_\Omega F:\mathcal P_C G\,\mathrm dx
	=b_C(v_F,v_G)
	=\int_\Omega (\mathcal P_C F):G\,\mathrm dx .
	\]
	Thus $\mathcal P_C$ is self-adjoint on the real stress space.
	For $\|H\|_X<\kappa$, subtract the two weak equations to obtain
	$\mathcal P_{C+H} F=\mathcal P_C(F-H\mathcal P_{C+H} F)$.
	Inverting by a Neumann series gives
	\begin{equation}\label{tn:stress-variation}
		\mathcal P_{C+H}=(I+\mathcal P_C H)^{-1}\mathcal P_C,\qquad
		D\mathcal P_C[Z]=-\mathcal P_C Z\mathcal P_C ,
	\end{equation}
	where coefficient fields act by multiplication on stresses.
	
	The proof of analyticity uses complex perturbations of the stiffness.
	A subscript $\C$ denotes complexification. We write $\overline v$
	for complex conjugation and use $\mathrm i^2=-1$. Dot products,
	tensor contractions and boundary pairings extend complex bilinearly.
	In particular, for $p,a\in\C^3$ we set $p\cdot a=\sum_j p_j a_j$.
	We write $p^\perp$ for the subspace defined by $p\cdot a=0$
	in the ambient real or complex space.
	We use Hermitian norms on complexified Euclidean spaces. In $L^1$
	and $L^\infty$ we measure elasticity tensors in the operator norm on $V$
	or $V_\C$, retaining the notation $\|\cdot\|_X$ for the complex
	$L^\infty$ norm. In $L^2$ and $H^s$ we use the Hilbert--Schmidt
	norm on tensor values. For any orthonormal basis $(E_j)_{j=1}^6$
	of $V$, it is given by
	\[
	\|G\|_{\mathrm{HS}}^2=\sum_{j=1}^6|GE_j|^2
	\qquad(G\in\mathcal E_\C).
	\]
	
	\begin{lemma}\label{tn:two-point}
		For uniformly positive definite $C_1,C_2\in X$ and $S=C_1-C_2$,
		\begin{equation}\label{tn:alessandrini}
			\langle(\Lambda_{C_1}-\Lambda_{C_2})f,g\rangle
			=b_S(u_{C_1,f},u_{C_2,g})\qquad(f,g\in\mathcal F).
		\end{equation}
		On the open set of uniformly positive definite stiffness fields in $X$,
		the solution operator and the boundary map depend real analytically
		on $C$ in their operator norms. Both extend holomorphically to a
		complex $X$-ball about each such $C$, with uniformly bounded
		derivatives through order three on every smaller concentric ball.
		For $Z\in X$ and $f,g\in\mathcal F$, the Fr\'echet derivative
		of the boundary map satisfies
		\begin{equation}\label{tn:derivative}
			\langle D\Lambda_C[Z]f,g\rangle=b_Z(u_{C,f},u_{C,g})
			=\int_\Omega\tr_V\big(Z\mathscr E_C(f,g)\big)\,\mathrm dx .
		\end{equation}
		
		Set $A_0=6\Theta_{C_0}^2/c_0$, with $\Theta_{C_0}$ as
		in~\eqref{tn:strain-norm}.
		If $d=\max_i\|C_i-C_0\|_X\le c_0/2$, then
		\begin{equation}\label{tn:remainder}
			\|\Lambda_{C_1}-\Lambda_{C_2}-D[S]\|_{\mathrm{op}}\le A_0d\|S\|_X .
		\end{equation}
		For $\|H\|_X\le c_0/2$ and $Z\in X$,
		\begin{equation}\label{tn:derivative-cont}
			\|(D\Lambda_{C_0+H}-D)[Z]\|_{\mathrm{op}}\le A_0\|H\|_X\|Z\|_X .
		\end{equation}
	\end{lemma}
	
	\begin{proof}
		For $i=1,2$, the weak boundary identity~\eqref{tn:dn} gives
		\[
		\langle\Lambda_{C_i}f,g\rangle=b_{C_i}(u_{C_1,f},u_{C_2,g}).
		\]
		For $i=1$ we use $u_{C_2,g}$ as a lift of $g$. For $i=2$ we use
		the symmetry of $\Lambda_{C_2}$ and $b_{C_2}$ with $u_{C_1,f}$
		as a lift of $f$. Subtraction yields~\eqref{tn:alessandrini}.
		
		Fix $C\succeq\kappa I_V$ with $\kappa>0$, let $H\in X$ and set
		$x=\|H\|_X/\kappa$. Starting from $v_0=u_{C,f}$, solve
		\eqref{tn:stress} for $v_{j+1}$ with stress $-H\varepsilon(v_j)$.
		Thus
		\[
		\varepsilon(v_j)=(-\mathcal P_C H)^j\varepsilon(u_{C,f}),\qquad
		\|\varepsilon(v_j)\|_2\le x^j\Theta_C\|f\|_{\mathcal F},
		\]
		where the estimate holds also for
		complex $H$ by the conjugate test. For $x<1$, \eqref{tn:korn} and
		Poincar\'e's inequality give convergence of $\sum_{j\ge1}v_j$
		in operator norm from $\mathcal F$ to $H^1_0$. Summing the weak
		equations gives
		\begin{equation}\label{tn:strain-series}
			u_{C+H,f}=\sum_{j\ge0}v_j,\qquad
			\varepsilon(u_{C+H,f})=(I+\mathcal P_C H)^{-1}\varepsilon(u_{C,f}).
		\end{equation}
		The $j$th term is homogeneous of degree $j$ in $H$ by the recursion.
		This series and~\eqref{tn:dn} with a fixed lift give the two
		holomorphic extensions. For
		$x\le x_*<1$, the $\ell$th derivative of the $j$th term
		($1\le\ell\le3$, $j\ge\ell$) has operator norm bounded by
		a constant times $j^\ell\kappa^{-\ell}x_*^{j-\ell}$, by the
		product rule. These bounds are summable and hold uniformly
		for $H$ in the indicated $L^\infty$ ball.
		
		For real $H$ with $x<1$, the series gives
		\[
		\|\varepsilon(u_{C+H,f})\|_2\le\frac{\Theta_C}{1-x}\|f\|_{\mathcal F},\qquad
		\|\varepsilon(u_{C+H,f}-u_{C,f})\|_2\le\frac{x\Theta_C}{1-x}\|f\|_{\mathcal F}.
		\]
		Apply~\eqref{tn:alessandrini} to $C+tZ$ and $C$, divide by $t$
		and let $t\to0$. The second bound gives convergence uniformly
		for unit $f,g$, proving~\eqref{tn:derivative}. For these $f,g$ the
		two terms obtained by changing one strain at a time satisfy
		\[
		\begin{aligned}
			\left|\langle(D\Lambda_{C+H}-D\Lambda_C)[Z]f,g\rangle\right|
			&\le \Theta_C^2\|Z\|_X
			\left(\frac{x}{(1-x)^2}+\frac{x}{1-x}\right)\\
			&=\Theta_C^2\|Z\|_X\frac{x(2-x)}{(1-x)^2}.
		\end{aligned}
		\]
		For $0\le x\le1/2$ the last fraction is at most $6x$.
		Taking $C=C_0$ and $\kappa=c_0$ proves~\eqref{tn:derivative-cont}.
		Along the segment from $C_2$ to $C_1$
		we have $\|C_2+sS-C_0\|_X\le d$ for $0\le s\le1$. Hence
		\[
		\begin{aligned}
			\Lambda_{C_1}-\Lambda_{C_2}-D[S]
			&=\int_0^1 (D\Lambda_{C_2+sS}-D)[S]\,\mathrm ds,\\
			\|\Lambda_{C_1}-\Lambda_{C_2}-D[S]\|_{\mathrm{op}}
			&\le A_0 d\,\|S\|_X ,
		\end{aligned}
		\]
		which proves~\eqref{tn:remainder}.
	\end{proof}
	
	For $h\in\mathcal F$ and $S\in X$ write
	$D_h[S]=\langle D[S]h,h\rangle
	=\left.\frac{\mathrm d}{\mathrm dt}W_{C_0+tS}(h)\right|_{t=0}$.
	For $h\in\mathcal F$ with $\|h\|_{\mathcal F}=1$ and $d\le c_0/2$, applying~\eqref{tn:remainder}
	to the pair $(h,h)$ gives
	\begin{equation}\label{fw:energy-remainder}
		|W_{C_1}(h)-W_{C_2}(h)-D_h[S]|\le A_0d\|S\|_X .
	\end{equation}
	The constant $A_0$ is positive since the affine displacement
	$x\mapsto Ex$ is a background solution with strain $E$ for every
	$E\in V$.
	
	\subsection{Interior regularity and distributional extensions}\label{tn:transforms}
	
	Interior regularity allows us to pair the strain products
	in~\eqref{tn:derivative} with compactly supported distributions
	in Theorem~\ref{thm:generic}. The factorial estimate below also
	gives the polynomial approximation in Section~\ref{qt:instability}.
	In Section~\ref{ep:diagonal}, analyticity ensures finite order of
	vanishing along the diagonal for the nonzero matrix kernel $M(x,y)$
	in~\eqref{ep:kernels}. For interior analyticity see
	also~\cite{MorreyNirenberg}.
	Fix $0<c_-\le c_+$. The estimates are uniform over
	constant complex elasticity tensors $C$ with the elastic symmetries and
	the bounds
	\[
	\|C\|_{\mathcal L(V_\C)}\le c_+,\qquad
	\operatorname{Re}((CE):\overline E)\ge c_-|E|^2
	\quad(E\in V_\C).
	\]
	The global solution estimate follows as in
	Section~\ref{tn:well-posed} by testing with the complex conjugate
	and taking real parts. The products in the boundary identities
	remain complex bilinear.
	
	Let $v\in H^1(B_t;\C^3)$ solve $\mathscr L_C v=0$ in a ball
	$B_t\Subset\Omega$. For a concentric ball $B_s$ with $0<s<t$,
	choose a real cutoff $\eta\in C_c^\infty(B_t)$
	equal to one on $B_s$ with $|\nabla\eta|\le L/(t-s)$. Testing with
	$\eta^2\overline v$ gives
	\[
	c_-\|\eta\varepsilon(v)\|_2^2
	\le 2c_+\|\eta\varepsilon(v)\|_2\|v\odot\nabla\eta\|_2 .
	\]
	Since $\varepsilon(\eta v)=\eta\varepsilon(v)+v\odot\nabla\eta$,
	applying~\eqref{tn:korn} to the real and imaginary parts gives
	\[
	\|\nabla v\|_{L^2(B_s)}
	\le\sqrt2\,\|\varepsilon(\eta v)\|_2
	\le\sqrt2\left(1+\frac{2c_+}{c_-}\right)\|v\odot\nabla\eta\|_2
	\le\frac{L}{t-s}\|v\|_{L^2(B_t)}.
	\]
	Interior difference quotients solve the same system and have
	locally bounded $L^2$ norms. The estimate bounds them in $H^1$
	on smaller balls, so their weak limits are again solutions.
	Iteration gives interior smoothness. For $|\nu|=j\ge1$, write
	$\partial^\nu$ as a product of $j$ coordinate derivatives.
	Apply the estimate first to $v$ and then to each successive
	derivative up to order $j-1$, decreasing the radius by $(t-s)/j$
	at each step. This gives
	\[
	\|\partial^\nu v\|_{L^2(B_s)}
	\le \left(\frac{Lj}{t-s}\right)^j\|v\|_{L^2(B_t)}.
	\]
	Since $j^j\le e^j j!$, this yields a factorial bound. On a fixed
	finite cover of $K'\Subset\Omega$, the embedding $H^2\hookrightarrow
	L^\infty$ applied to $\partial^\nu\varepsilon(v)$ requires at
	most $|\nu|+3$ derivatives of $v$. Absorbing the factor
	$(|\nu|+3)!/|\nu|!$ into $LA^{|\nu|}$ and using the global estimate,
	we obtain
	\begin{equation}\label{tn:factorial}
		\|\partial^\nu\varepsilon(u_{C,f})\|_{L^\infty(K')}
		\le LA^{|\nu|}|\nu|!\|f\|_{\mathcal F}.
	\end{equation}
	Here $L,A$ depend only on $c_-,c_+,K',\Omega$ and the boundary
	norm. Taking the maximum over $|\nu|\le m$ gives, for each integer $m\ge0$,
	\begin{equation}\label{tn:interior-strains}
		\|\varepsilon(u_{C_0,f})\|_{C^m(K')}
		:=\max_{|\nu|\le m}\sup_{x\in K'}|\partial^\nu\varepsilon(u_{C_0,f})(x)|
		\le L_m\|f\|_{\mathcal F}.
	\end{equation}
	
	For a measurable set $A\subset\R^3$, $|A|$ denotes its Lebesgue measure.
	We extend interior perturbations by zero in whole-space formulas,
	retaining the same notation.
	
	For $Z\in X$ supported in $K'\Subset\Omega$, $k\in\C^3$ and
	$\xi\in\R^3$, define the componentwise Laplace and Fourier
	transforms by
	\begin{equation}\label{tk:transform}
		F_Z(k)=\int_{\R^3}e^{k\cdot x}Z(x)\,\mathrm dx,\qquad
		\widehat Z(\xi)=F_Z(-\mathrm i\xi).
	\end{equation}
	We use the same convention for scalar fields.
	Whole-space Sobolev norms use the Fourier convention
	\eqref{tk:transform} and the weight $(1+|\xi|^2)^{s/2}$.
	
	For $G\in\mathcal E_\C$ and $p,b,t,c\in\C^3$ write
	\[
	G[p,b,t,c]=\big(G(p\odot b)\big):(t\odot c)
	=G_{ijk\ell}p_i b_j t_k c_\ell .
	\]
	This is the contraction that occurs when both displacements
	are exponentials with constant vector amplitudes.
	
	For an open set $U$, let $\mathcal D'(U)$ denote the space of
	distributions on $U$, the continuous dual of $C_c^\infty(U)$.
	For an $\mathcal E$-valued distribution $Z$ on $\Omega$ supported
	in $K'$, pair $Z$ with a smooth function by first multiplying that
	function by a cutoff $\chi\in C_c^\infty(\Omega)$ equal to one
	near $K'$. The support of $Z$ makes the pairing independent of
	the cutoff, which we suppress in the notation. Define
	$F_Z(k)=\langle Z,e^{k\cdot x}\rangle$ componentwise, with
	$\widehat Z(\xi)=F_Z(-\mathrm i\xi)$ as in \eqref{tk:transform}.
	Using the strain product introduced before Lemma~\ref{tn:two-point} and the trace
	pairing~\eqref{tn:trace-pairing}, set
	\begin{equation}\label{tk:distribution-map}
		\langle\mathscr D[Z]f,g\rangle=\langle Z,\mathscr E_{C_0}(f,g)\rangle.
	\end{equation}
	If $Z$ has order $m$ on $\operatorname{supp}\chi$, the product rule and
	\eqref{tn:interior-strains} on this compact set give
	\[
	|\langle\mathscr D[Z]f,g\rangle|
	\le L_{Z,\chi}\|f\|_{\mathcal F}\|g\|_{\mathcal F}.
	\]
	The constant is independent of $f,g$, so
	$\mathscr D[Z]\in\mathcal L(\mathcal F,\mathcal F^*)$.
	On compact subsets of $\C^3$, the Taylor series of
	$\chi e^{k\cdot x}$ in $k$ converges in $C^m$ on the support
	of $\chi$. The finite-order bound permits termwise pairing
	with $Z$, hence $F_Z$ is entire.
	For $Z\in X$ supported compactly in $\Omega$, the trace identity
	\eqref{tn:trace-pairing} and \eqref{tn:derivative} give
	$\mathscr D[Z]=D[Z]$. In what follows we use the complex bilinear
	extension of \eqref{tk:distribution-map} in $f,g$.
	
	\section{Classification of the exceptional backgrounds}\label{sec:generic}
	
	To prove injectivity, we construct pairs of background solutions
	whose exponent vectors have a prescribed sum $k$ and vary their
	strain amplitudes. Since $F_Z$ is entire
	(Section~\ref{tn:transforms}), it suffices to determine all 21
	components of $F_Z(k)$ for $k$ in a nonempty open subset of $\R^3$.
	We use spectral projectors to treat groups of characteristic roots
	as they coalesce.
	
	\subsection{Classification by the acoustic determinant}\label{cl:acoustic-def}
	
	For $p\in\C^3$ put $s(p)=p\cdot p$. The strain amplitude map and
	its transpose for the bilinear pairings are
	\[
	L_p b=p\odot b,\qquad L_p^{\mathsf T}F=Fp
	\quad (b\in\C^3,\ F\in V_\C).
	\]
	Thus $\Gamma_G(p)=L_p^{\mathsf T}G L_p$ has entries
	$G_{ijk\ell}p_jp_\ell$ and is symmetric for $G\in\mathcal E_\C$.
	Write $d_G(p)=\det\Gamma_G(p)$. For $C>0$ and real $p\ne0$,
	$L_p$ is injective and $\Gamma_C(p)>0$, so $d_C(p)>0$.
	
	Wherever $d_C(p)\ne0$, define the strain response symbol
	\begin{equation}\label{cl:response}
		R_C(p)=L_p\Gamma_C(p)^{-1}L_p^{\mathsf T},\qquad
		\partial_C R_C(p)[G]=-R_C(p)G R_C(p).
	\end{equation}
	The derivative follows by differentiating the inverse. This rational
	matrix is homogeneous of degree zero. Its derivative has the same
	form as~\eqref{tn:stress-variation}. Section~\ref{ep:diagonal}
	uses this symbol at real frequencies for localized stresses.
	
	For any $G\in\mathcal E_\C$, the minor symmetries give
	\begin{equation}\label{cl:exchange}
		b^{\mathsf T}\Gamma_G(p)b=G[p,b,p,b]=p^{\mathsf T}\Gamma_G(b)p
		\qquad(p,b\in\C^3).
	\end{equation}
	The acoustic matrix determines the tensor. By linearity, it
	suffices to prove
	\begin{equation}\label{cl:acoustic-uniqueness}
		\Gamma_G\equiv0\quad\Longrightarrow\quad G=0 .
	\end{equation}
	Indeed, if $\Gamma_G\equiv0$, then $G[x,y,x,y]=0$ for all $x,y$.
	Taking the coefficient of $t^2$ in
	$G[x+ty,x+ty,x+ty,x+ty]=0$ and using both the minor and major
	symmetries gives
	\[
	0=2G[x,x,y,y]+4G[x,y,x,y]=2G[x,x,y,y].
	\]
	Writing $p^2=p\otimes p$, we obtain $(Gx^2):y^2=0$ for all $x,y$.
	Since the rank-one matrices $p\otimes p$ span $V_\C$ by polarization,
	\eqref{cl:acoustic-uniqueness} holds for every $G\in\mathcal E_\C$.
	
	For an invertible real $3\times3$ matrix $R$, write
	$R^{-\mathsf T}=(R^{-1})^{\mathsf T}$ and define the congruence
	$\mathcal T_R$ by
	$(\mathcal T_R G)E=R\big(G(R^{\mathsf T}ER)\big)R^{\mathsf T}$.
	The change of variables $x=Ry$ acts on elasticity tensors by
	$C'=|\det R|^{-1}\mathcal T_R C$, as verified in
	Section~\ref{cl:invisible}. In the normalized representation below
	$P$ is positive definite with determinant one, $A=P^{1/2}$ is its
	positive square root, and $C_A$ suppresses the dependence on the
	two Lam\'e parameters $\lambda',\mu'$.
	
	\begin{theorem}\label{thm:generic}
		For every real constant elasticity tensor $C_0$ that is positive
		definite on $V$, the following conditions are equivalent.
		\begin{enumerate}
			\item There exists $0\ne Z\in X$ with
			$\operatorname{supp}Z\Subset\Omega$ and $D\Lambda_{C_0}[Z]=0$.
			\item $d_{C_0}(p)=(p^{\mathsf T}Q_{\mathrm{ac}}p)^3$ for some
			real symmetric positive definite matrix $Q_{\mathrm{ac}}$.
			\item $C_0$ is a linear congruence of a positive definite isotropic
			elasticity tensor. Equivalently, $C_0=C_A$, where $C_A$ has the
			representation
			\begin{equation}\label{gen:exceptional-family}
				\begin{gathered}
					C_AE=2\mu'PEP+\lambda'(P:E)P,\\
					P=P^{\mathsf T}>0,\quad \det P=1,\quad
					\mu'>0,\quad 3\lambda'+2\mu'>0 .
				\end{gathered}
			\end{equation}
		\end{enumerate}
		The family $\Psi$ in~\eqref{gen:exceptional-family} has dimension
		seven. For $C_0\in\Psi$, every open ball compactly contained in
		$\Omega$ supports infinitely many linearly independent smooth
		kernel elements. For $C_0\notin\Psi$, the extension $\mathscr D$
		defined in~\eqref{tk:distribution-map} is injective on all
		compactly supported $\mathcal E$-valued distributions in $\Omega$.
	\end{theorem}
	
	For $T\in\mathcal E_\C$ write $f_T(p)=(T p^2):p^2$ for the
	quartic that determines the fully symmetric part of $T$ by
	polarization (cf.~\cite{Backus}). A positive definite elasticity
	tensor $C$ and its compliance $C^{-1}$, the inverse on $V$, give
	two such quartics.
	Pouya~\cite[Section~6.2.3, (70)]{Pouya} identified $\Psi$ with
	the class for which both quartics $f_C$ and $f_{C^{-1}}$ are
	squares of positive quadratic forms.
	The first normal form in \eqref{cl:first} and its determinant on the
	sphere occur in the construction of the Green tensor
	in~\cite[(23)--(28)]{PouyaGreen}. For transverse isotropy see also
	the triple-root relations in~\cite[Appendix~A]{XieEtAl}.
	Theorem~\ref{thm:generic} characterizes $\Psi$ by the polynomial
	$d_C$ alone for the full class of positive definite elasticity tensors.
	Appendix~\ref{app:acoustic} concludes with a comparison of static
	factorization and wave speeds.
	
	\begin{proof}[Proof of $\mathrm{(ii)}\Leftrightarrow\mathrm{(iii)}$ in Theorem~\ref{thm:generic}]
		Set $C=C_0$ and $\Gamma=\Gamma_C$. The congruence acts on position
		and displacement together~\cite{PouyaZaoui}, with the corresponding
		change of strain given by \eqref{cl:strain-change}. Contracting
		$C'$ with two copies of $p$ and taking determinants gives
		\begin{equation}\label{cl:acoustic-change}
			\begin{aligned}
				\Gamma_{C'}(p)&=|\det R|^{-1}R\Gamma_C(R^{\mathsf T}p)R^{\mathsf T},\\
				d_{C'}(p)&=|\det R|^{-1}d_C(R^{\mathsf T}p).
			\end{aligned}
		\end{equation}
		Thus the cube condition is invariant under congruence. For the
		Lam\'e system put $a=\lambda+2\mu$ and $\theta=1-\mu/a$. Then
		$\Gamma(p)=\mu s(p)I_3+(a-\mu)pp^{\mathsf T}$ and
		$d_C=\mu^2 a s^3$. Direct inversion in~\eqref{cl:response} gives,
		for $s(p)\ne0$,
		\begin{equation}\label{cl:lame-response}
			R_C(p)F=\frac{1}{\mu}\left(
			\frac{p\odot(Fp)}{s(p)}-\theta\,\frac{p\cdot Fp}{s(p)^2}\,p^2
			\right).
		\end{equation}
		Conversely, if $d_C$ is a cube,
		Lemma~\ref{cl:normal} of Appendix~\ref{app:acoustic} reduces it to
		$s^2h$, where $h$ is a positive quadratic form proportional to
		$s$, and shows that the normalized stiffness is isotropic.
	\end{proof}
	
	This equivalence also gives relative closedness of $\Psi$ in the
	positive definite cone. If $C_j\in\Psi$ tends to $C>0$, write
	$d_{C_j}(p)^{1/3}=p^{\mathsf T}Q_jp$ for real $p$.
	Evaluation at $e_i$ and $e_i+e_\ell$ gives entrywise convergence
	of $Q_j$ by polarization. The limit $Q$ satisfies
	\[
	p^{\mathsf T}Qp=\lim_{j\to\infty}d_{C_j}(p)^{1/3}
	=d_C(p)^{1/3}>0\quad(p\in\R^3\setminus\{0\}).
	\]
	Hence $C\in\Psi$. In particular the distance in
	Section~\ref{intro:count} is positive at every positive definite
	background outside $\Psi$.
	
	In Sections~\ref{cl:planes}--\ref{cl:full-rank} we show
	by contraposition that (i) implies (ii). Outside $\Psi$ there are
	two possibilities. Either $d_C$ is square-free over $\C$, so each
	irreducible factor has multiplicity one, or Lemma~\ref{cl:normal}
	gives $d_C=s^2h$ in suitable coordinates, where $h$ is a positive
	quadratic form linearly independent of $s$.
	Lemma~\ref{cl:sep} determines the blocks of a bilinear form
	associated with distinct roots of a matrix pencil. For the diagonal
	blocks we project a rigid motion onto the spectral subspaces at
	simple roots (Lemma~\ref{cl:simple-roots}) and compare two planes
	at double roots (Lemma~\ref{cl:plane-choice}).
	Section~\ref{cl:full-rank} then gives 21 independent linear
	functionals for each $k$ in a nonempty open subset of $\R^3$.
	These functionals establish injectivity and yield the upper bound
	on the number of measurements in Section~\ref{qt:section}.
	Finally, Section~\ref{cl:invisible} proves (iii)$\Rightarrow$(i)
	by constructing nonzero elements of the linearized kernel in any interior ball
	and shows that $\dim\Psi=7$.
	
	\subsection{Solutions with a prescribed sum of exponent vectors}\label{cl:planes}
	
	In Sections~\ref{cl:planes}--\ref{cl:full-rank}, $C$ denotes the
	background in the chosen coordinates and $\Gamma=\Gamma_C$.
	Fix independent $k,n\in\R^3$ and $\tau\in\C\setminus\{0\}$.
	We seek two exponent vectors in the complex span of $k,n$ with sum
	$\tau k$. Since
	$\mathscr L_C(be^{p\cdot x})=-e^{p\cdot x}\Gamma(p)b$
	for a constant amplitude $b$, the direction $p_z=n+zk$ admits
	a nonzero amplitude precisely when $z$ is a root of the
	determinant of the following quadratic matrix pencil. With
	$\Gamma'(n)[k]$ denoting the directional derivative at $n$
	along $k$, set
	\begin{equation}\label{cl:pencil}
		\begin{aligned}
			\mathsf P(z)&=\Gamma(n+zk)=\Gamma(n)+zD_{nk}+z^2\Gamma(k),\\
			D_{nk}&=\Gamma'(n)[k].
		\end{aligned}
	\end{equation}
	For distinct roots $z,w$, taking $\rho=\tau/(z-w)$ gives
	$\rho p_z-\rho p_w=\tau k$. Exponential solutions with constant
	amplitudes test products of strains associated with
	$\ker\mathsf P(z)$ and $\ker\mathsf P(w)$. If either kernel
	has dimension smaller than the corresponding root multiplicity,
	the generalized eigenspaces supply additional solutions.
	
	Since $\Gamma(k)$ is positive definite, we can define the
	companion matrix and a symmetric bilinear form on
	$\C^3\oplus\C^3$ by
	\begin{equation}\label{cl:companion}
		\mathsf T=\begin{pmatrix}0&I_3\\-\Gamma(k)^{-1}\Gamma(n)&-\Gamma(k)^{-1}D_{nk}\end{pmatrix},\qquad
		\mathsf H=\begin{pmatrix}D_{nk}&\Gamma(k)\\\Gamma(k)&0\end{pmatrix}.
	\end{equation}
	For $z\ne0$ the Schur complement of $zI_3$ in $zI_6-\mathsf T$
	is $z^{-1}\Gamma(k)^{-1}\mathsf P(z)$. The determinant identity extends
	to $z=0$ by polynomiality. Together with block multiplication
	in \eqref{cl:companion}, this gives
	\[
	\det(zI_6-\mathsf T)=\frac{\det\mathsf P(z)}{\det \Gamma(k)},\qquad
	\mathsf H\mathsf T=\operatorname{diag}(-\Gamma(n),\Gamma(k)).
	\]
	Since $\Gamma(k)$ is invertible,
	the bilinear form $\mathsf H(v,w)=v^{\mathsf T}\mathsf H w$ is nondegenerate.
	The symmetry of $\mathsf H\mathsf T$ makes $\mathsf T$ self-adjoint for
	this form. For each root $z$ let
	$\mathcal V_z=\ker(\mathsf T-zI_6)^6$ be its generalized eigenspace.
	Its dimension equals the algebraic multiplicity of $z$, while
	the eigenspace is
	$\{(b,zb):b\in\ker\mathsf P(z)\}$. If $z\ne w$, then
	$(\mathsf T-zI_6)^6$ maps $\mathcal V_w$ onto itself, so
	\[
	\begin{aligned}
		\mathsf H(\mathcal V_z,\mathcal V_w)
		&=\mathsf H\big(\mathcal V_z,(\mathsf T-zI_6)^6\mathcal V_w\big)\\
		&=\mathsf H\big((\mathsf T-zI_6)^6\mathcal V_z,\mathcal V_w\big)=0 .
	\end{aligned}
	\]
	In particular, each restriction $\mathsf H|_{\mathcal V_z}$ is nondegenerate since
	$\C^6=\bigoplus_z \mathcal V_z$. For generalized eigenvectors in plane
	elasticity see~\cite{YinStroh}.
	
	For $v=(a,b)\in\C^6$ set $\mathcal S(v)=L_n a+L_k b$. Thus
	$\mathcal S(a,za)=L_{p_z}a$. The form
	\[
	Q_G(v,w)=(G\mathcal S(v)):\mathcal S(w)
	=\tr_V\big(G(\mathcal S(v)\boxtimes\mathcal S(w))\big)
	\quad(G\in\mathcal E_\C)
	\]
	is symmetric and linear in $G$. We suppress the dependence of
	$\mathsf T,\mathsf H,\mathcal S,Q_G$ on $k,n$. A block of $Q_G$
	is its restriction to $\mathcal V_z\times\mathcal V_w$.
	
	For a positively oriented contour $\mathcal C$ in the resolvent set
	of $\mathsf T$ enclosing a group of roots, the spectral projector
	\begin{equation}\label{cl:projector}
		\Pi_{\mathcal C}=\frac{1}{2\pi\mathrm i}\int_{\mathcal C}
		(wI_6-\mathsf T)^{-1}\,\mathrm dw
	\end{equation}
	projects onto the sum of the enclosed generalized eigenspaces.
	Indeed, on $\mathcal V_z$ the nilpotent part
	$N_z=(\mathsf T-zI_6)|_{\mathcal V_z}$ satisfies $N_z^6=0$, so
	\[
	(wI_6-\mathsf T)^{-1}\big|_{\mathcal V_z}
	=\sum_{j=0}^{5}\frac{N_z^j}{(w-z)^{j+1}} .
	\]
	The residue at $z$ is the coefficient of $(w-z)^{-1}$, namely
	the identity on $\mathcal V_z$. Thus the integral acts as the
	identity on the enclosed spaces and as zero on the others.
	For a fixed contour in the resolvent set, the resolvent and the
	projector depend analytically on the matrix.
	
	We identify a bilinear form on $\C^6$ with its matrix $\mathsf X$
	in the chosen basis. Define the operator
	\[
	\mathcal A_{\mathsf T}(\mathsf X)=
	\mathsf T^{\mathsf T}\mathsf X-\mathsf X\mathsf T .
	\]
	Then
	\begin{equation}\label{cl:matrix-test}
		\mathcal A_{\mathsf T}^{6}(\mathsf X)=0
		\quad\Longleftrightarrow\quad
		\mathsf X(\mathcal V_z,\mathcal V_w)=0\quad(z\ne w).
	\end{equation}
	For real $z$, $n+zk\ne0$ and $\Gamma(n+zk)>0$. Hence the real
	sextic $\det\mathsf P(z)$ in~\eqref{cl:pencil} is positive on $\R$.
	Its roots occur in conjugate pairs, with three roots in each half-plane
	counted with multiplicity. Thus $\dim\mathcal V_z\le3$ and $N_z^3=0$.
	In a basis adapted to the root spaces, denote the
	$(z,w)$ block of the form by $\mathsf X_{zw}$. On that block,
	\[
	\begin{aligned}
		(\mathcal A_{\mathsf T}\mathsf X)_{zw}
		&=(z-w)\mathsf X_{zw}+\mathcal B_{zw}(\mathsf X_{zw}),\\
		\mathcal B_{zw}(Y)&=N_z^{\mathsf T}Y-YN_w,\\
		\mathcal B_{zw}^{5}(Y)
		&=\sum_{j=0}^{5}(-1)^j\binom{5}{j}
		(N_z^{\mathsf T})^{5-j}Y N_w^j=0 .
	\end{aligned}
	\]
	Every summand contains a vanishing power on at least one side.
	The block operator is therefore invertible if $z\ne w$ and
	nilpotent if $z=w$. The fifth power separates the distinct-root
	blocks from the diagonal blocks. The sixth power also has this
	property and factors as $(\mathcal A_{\mathsf T}^3)^2$, the form
	used in the first-variation argument of Section~\ref{qt:tangent-sec}.
	
	For fixed $k$, a plane is represented by any $n$ independent of
	$k$ in that plane. Replacing $n$ by $n'=cn+bk$, where
	$b,c\in\R$ and $c\ne0$, gives
	\[
	\Gamma(n')=c^2\Gamma(n)+bcD_{nk}+b^2\Gamma(k),\qquad
	D_{n'k}=cD_{nk}+2b\Gamma(k).
	\]
	Use primes for the objects constructed with $n'$.
	Substitution in~\eqref{cl:companion} yields
	\[
	\mathsf U=\begin{pmatrix}I_3&0\\-bI_3&cI_3\end{pmatrix},\qquad
	\mathsf T'\mathsf U=\mathsf U(c\mathsf T-bI_6),\qquad
	\mathcal S'\mathsf U=c\mathcal S .
	\]
	Hence $\mathsf U\mathcal V_z=\mathcal V'_{cz-b}$ and
	$Q'_G(\mathsf U v,\mathsf U w)=c^2 Q_G(v,w)$. The conditions
	in~\eqref{cl:matrix-test} depend only on the plane.
	A block between the upper and lower half-planes will be called
	a \emph{mixed block}. When $c<0$ these groups are interchanged,
	which preserves vanishing of the mixed block by symmetry of $Q_G$.
	Since $\mathsf U$ is independent of the stiffness, we may also
	differentiate these identities in the background.
	
	The infinitesimal rotation $\mathfrak r=(k,-n)$ satisfies
	$\mathcal S(\mathfrak r)=0$, since $k\otimes n-n\otimes k$ is
	skew-symmetric. Hence $Q_G(\mathfrak r,\cdot)=0$ for every $G$.
	For $v=(a,b)$ and $y\in\C^3$, we will use the following identities
	to compute the projections of $\mathfrak r$ and recover the
	diagonal blocks.
	\begin{equation}\label{cl:rigid}
		\mathsf H(v,\mathfrak r)=(C \mathcal S(v)):k^2,\qquad
		\mathsf H((a,b),(0,y))=(\Gamma(k) a)\cdot y .
	\end{equation}
	Indeed, $a^{\mathsf T}D_{nk}k=C[n,a,k,k]+C[k,a,n,k]$, and
	the second term cancels $a^{\mathsf T}\Gamma(k) n$ in $\mathsf H(v,\mathfrak r)$.
	
	Generalized eigenvectors introduce polynomial factors in $x$.
	Prescribing the sum $\tau k$ of the exponent vectors before extracting
	the coefficients of the two solutions gives a formula in terms of
	$F_Z(\tau k)$ alone. The construction separates two groups of roots
	and allows roots within each group to merge or split.
	
	\begin{lemma}\label{cl:sep}
		Let $Z$ be a distribution as in Section~\ref{tn:transforms} and
		$\tau\in\C\setminus\{0\}$. Suppose $v,w\in\C^6$ satisfy
		$p_1(\mathsf T)v=p_2(\mathsf T)w=0$ for relatively prime monic
		polynomials $p_1,p_2$ of positive degrees $d_1,d_2$. Then
		$Q_{F_Z(\tau k)}(v,w)$ is a sum of at most $d_1d_2$ complex
		linearized boundary pairings. In particular, if $\mathscr D[Z]=0$,
		\begin{equation}\label{cl:orth}
			Q_{F_Z(\tau k)}(\mathcal V_z,\mathcal V_w)=0\qquad(z\ne w).
		\end{equation}
	\end{lemma}
	
	\begin{proof}
		For distinct simple roots $z,z'$, the choice $\rho=\tau/(z-z')$
		gives exponent vectors $\rho(n+zk)$ and $-\rho(n+z'k)$ with sum
		$\tau k$. We now replace $z,z'$ by two commuting matrices.
		If $v=0$ or $w=0$, bilinearity gives $Q_{F_Z(\tau k)}(v,w)=0$.
		We henceforth take both vectors to be nonzero.
		The cyclic subspaces generated by the two vectors are
		\[
		\mathcal U_v=\operatorname{span}\{\mathsf T^jv:0\le j<d_1\},\qquad
		\mathcal U_w=\operatorname{span}\{\mathsf T^jw:0\le j<d_2\}.
		\]
		The relations $p_1(\mathsf T)v=p_2(\mathsf T)w=0$ make these
		spaces invariant. Choose orthonormal bases $(e_i)_{i=1}^r$ and
		$(f_j)_{j=1}^s$, respectively, and denote the restriction matrices
		by $T_1,T_2$. Then
		\[
		v=\sum_{i=1}^r \xi_i e_i,\qquad w=\sum_{j=1}^s\eta_j f_j,\qquad
		r\le d_1,\quad s\le d_2 .
		\]
		Since $p_1(T_1)=p_2(T_2)=0$ and $p_1,p_2$ are relatively prime,
		the spectra of $T_1,T_2$ are disjoint.
		
		Index $N=rs$ coordinates by $(i,j)$. The Kronecker products
		\[
		\mathsf L=T_1\otimes I_s,\qquad
		\mathsf R=I_r\otimes T_2^{\mathsf T}
		\]
		commute. Triangularizing the two factors shows that the eigenvalues
		of $\mathsf L-\mathsf R$ are the differences $z-z'$ with
		$z\in\operatorname{spec} T_1$ and $z'\in\operatorname{spec} T_2$. Set
		\[
		\rho=\tau(\mathsf L-\mathsf R)^{-1},\qquad
		J_M(x)=\rho\big((n\cdot x)I_N+(k\cdot x)M\big)
		\quad(M=\mathsf L,\mathsf R).
		\]
		Thus $J_{\mathsf L}-J_{\mathsf R}=\tau(k\cdot x)I_N$.
		
		Write $\pi,\sigma$ for the first and second coordinate projections
		from $\C^3\oplus\C^3$. Form a row $a$ and a column $b$ of
		three-vectors with entries $a_{ij}=\eta_j\pi e_i$ and
		$b_{ij}=\xi_i\pi f_j$. The first block row of $\mathsf T$ gives
		\[
		(a\mathsf L)_{ij}=\eta_j\sigma e_i,\qquad
		(\mathsf R b)_{ij}=\xi_i\sigma f_j .
		\]
		This explains the ordinary transpose in $\mathsf R$. The second
		block row gives $\Gamma(n)\pi+D_{nk}\pi\mathsf T+\Gamma(k)\pi\mathsf T^2=0$.
		Applying this identity to each basis vector gives, with the
		physical matrices acting entrywise on the three-vectors,
		\[
		\begin{aligned}
			\Gamma(n)a+D_{nk}(a\mathsf L)+\Gamma(k)(a\mathsf L^2)&=0,\\
			\Gamma(n)b+D_{nk}(\mathsf R b)+\Gamma(k)(\mathsf R^2 b)&=0 .
		\end{aligned}
		\]
		
		Define a row and a column of displacement fields by
		\begin{equation}\label{cl:formal}
			U=a\rho^{-1}e^{J_{\mathsf L}},\qquad
			W=-e^{-J_{\mathsf R}}\rho^{-1}b .
		\end{equation}
		Since $\mathsf L,\mathsf R$ and $\rho$ commute, we have
		$\partial_\ell e^{\pm J_M}=\pm\rho(n_\ell I_N+k_\ell M)e^{\pm J_M}$.
		In particular,
		\[
		\mathscr L_C U
		=-\big(\Gamma(n)a+D_{nk}(a\mathsf L)+\Gamma(k)(a\mathsf L^2)\big)
		\rho e^{J_{\mathsf L}}=0 .
		\]
		For $W$, both differentiation signs cancel and the second
		polynomial identity gives $\mathscr L_C W=0$.
		By uniqueness in~\eqref{tn:weak-dirichlet} for the real and imaginary
		parts, each component field is the equilibrium for its own trace.
		One differentiation gives
		\[
		\varepsilon(U)=A e^{J_{\mathsf L}},\qquad
		\varepsilon(W)=e^{-J_{\mathsf R}}B,\qquad
		A_{ij}=\eta_j\mathcal S(e_i),\quad B_{ij}=\xi_i\mathcal S(f_j).
		\]
		Contracting the auxiliary indices and using
		$e^{J_{\mathsf L}}e^{-J_{\mathsf R}}=e^{\tau k\cdot x}I_N$ yields
		\[
		\begin{aligned}
			\sum_{\ell=1}^N\varepsilon(U_\ell)\boxtimes\varepsilon(W_\ell)
			&=e^{\tau k\cdot x}\sum_{i,j}\xi_i\eta_j
			\mathcal S(e_i)\boxtimes\mathcal S(f_j)\\
			&=e^{\tau k\cdot x}\mathcal S(v)\boxtimes\mathcal S(w).
		\end{aligned}
		\]
		For boundary traces $h_\ell=U_\ell|_{\partial\Omega}$ and
		$g_\ell=W_\ell|_{\partial\Omega}$, pairing this smooth identity with
		$Z$ gives
		\begin{equation}\label{cl:convolution}
			Q_{F_Z(\tau k)}(v,w)=\sum_{\ell=1}^N
			\langle\mathscr D[Z]h_\ell,g_\ell\rangle .
		\end{equation}
		Taking powers of the two distinct linear factors for generalized
		eigenvectors proves \eqref{cl:orth}.
	\end{proof}
	
	\subsection{Eliminating the diagonal blocks}\label{cl:double}
	
	Fix $k\in\R^3\setminus\{0\}$ and $G\in\mathcal E_\C$. We impose
	\eqref{cl:orth} with $G$ in place of $F_Z(\tau k)$ as $n$ varies.
	We first determine what can remain of a diagonal block on one
	plane.
	
	Write $\mathfrak r=\sum_z\mathfrak r_z$ in the decomposition
	$\C^6=\bigoplus_z \mathcal V_z$. For $v\in \mathcal V_z$, orthogonality of distinct
	blocks for $Q_G$ and $\mathsf H$ gives
	\begin{equation}\label{cl:projection}
		Q_G(v,\mathfrak r_z)=Q_G(v,\mathfrak r)=0,\qquad
		\mathsf H(v,\mathfrak r_z)=\mathsf H(v,\mathfrak r).
	\end{equation}
	If $\mathsf H(\cdot,\mathfrak r)$ is nonzero on $\mathcal V_z$, then
	$\mathfrak r_z\ne0$. At a simple root this eliminates the whole
	diagonal block, since $\mathcal V_z=\C\mathfrak r_z$. At a double root it
	leaves a symmetric form on a one-dimensional quotient.
	
	Call an irreducible factor of $d_C$ over $\C$ simple if it has
	multiplicity one. The next lemma gives planes on which the projections
	of $\mathfrak r$ are nonzero simultaneously at all simple roots.
	
	\begin{lemma}\label{cl:simple-roots}
		There is a nonzero polynomial $P_*(k,n)$ such that for every
		independent real pair $k,n$ with $P_*(k,n)\ne0$, the line $n+zk$
		meets the zero set of each simple factor of $d_C$ transversely
		and away from the other factors. At every such root $z$ the
		projection $\mathfrak r_z$ is nonzero. Equivalently, every
		eigenvector $v=(b,zb)$ at $z$ satisfies
		\begin{equation}\label{cl:nonzero}
			\mathsf H(v,\mathfrak r)=(C((n+zk)\odot b)):k^2\ne0 .
		\end{equation}
	\end{lemma}
	
	\begin{proof}
		Let $F$ be the product of the simple irreducible factors of $d_C$,
		with the empty product equal to one. For $F=1$ take $P_*=1$.
		For $\deg F\ge1$, writing $\operatorname{adj}$ for the adjugate, put
		\[
		\begin{aligned}
			b(p,k)&=(Ck^2)p,\\
			g(p,k)&=(\nabla d_C(p)\cdot k)\, b(p,k)^{\mathsf T}\operatorname{adj}\Gamma(p)\,b(p,k).
		\end{aligned}
		\]
		We use the following elimination twice. If $A(y,t),B(y,t)$ are
		coprime polynomials, they remain coprime in $\C(y)[t]$ by Gauss's
		lemma. The Euclidean algorithm and clearing denominators give
		$UA+VB=P(y)\not\equiv0$ with $U,V$ polynomial.
		
		Fix an irreducible factor $f$ of $F$. As $f$ is homogeneous and
		$f(e_3)\ne0$, it has positive degree in $p_3$ with constant leading
		coefficient. Modulo $f$ we have
		$\partial_{p_3}d_C=(d_C/f)\partial_{p_3}f\not\equiv0$
		since $f$ occurs only once. Apply the elimination to $f,\partial_{p_3}d_C$
		with $y=(p_1,p_2)$ and $t=p_3$. Choose $y\ne0$ with $P(y)\ne0$
		and any root of $f(y,t)$. There $\nabla d_C\ne0$, so Jacobi's formula
		gives $\operatorname{rank}\Gamma(p)=2$. If $w$ spans its kernel,
		$\operatorname{adj}\Gamma(p)=cww^{\mathsf T}$ with $c\ne0$.
		The second factor of $g$ is therefore
		$c\big((C(p\odot w)):k^2\big)^2$. This is a nonzero polynomial in
		$k$, since $C$ is invertible, $p\odot w\ne0$, and the matrices $k\otimes k$ span
		$V_\C$. The first factor is also a nonzero polynomial in $k$.
		Thus $F$ and $g$ are coprime in $\C[p,k]$.
		
		After adjoining $z$, the invertible substitution $p=n+zk$
		preserves coprimality in $\C[n,k,z]$. Apply the same elimination
		to $F(n+zk)$ and $g(n+zk,k)$ with $t=z$ and $y=(k,n)$.
		This gives a nonzero polynomial $P_*(k,n)$ such that the two
		polynomials in $z$ have disjoint root sets whenever $P_*(k,n)\ne0$.
		Its nonvanishing set is dense among real pairs. For real $k\ne0$,
		the leading coefficient $F(k)$ of $F(n+zk)$ is nonzero by
		ellipticity. Write $d_C=FR$. At any root $p=n+zk$ of $F$ with
		$P_*(k,n)\ne0$, the first factor of $g$ gives
		\[
		0\ne\nabla d_C(p)\cdot k=R(p)\,\nabla F(p)\cdot k .
		\]
		Thus $p$ lies on exactly one component of $\{d_C=0\}$, and the line
		is transverse to that component at $p$.
		The second factor gives \eqref{cl:nonzero} by \eqref{cl:rigid}.
		The equivalence follows from \eqref{cl:projection} and
		nondegeneracy of $\mathsf H$ on $\mathcal V_z$.
	\end{proof}
	
	If $d_C$ is square-free, Lemma~\ref{cl:simple-roots} gives a real
	product neighborhood $\mathcal U\times W$ of independent pairs
	$(k,n)$ with $P_*\ne0$.
	Fix $k\in\mathcal U$ and choose three $n_j\in W$ giving distinct
	planes through $k$. Suppose $G$ satisfies~\eqref{cl:orth} on each.
	All roots are simple, so \eqref{cl:projection} and \eqref{cl:nonzero}
	give $Q_G=0$ on each plane.
	
	The same conclusion on three planes will suffice at double roots.
	Indeed, on the plane spanned by $n_j,k$ we have
	\begin{equation}\label{cl:recover-acoustic}
		a^{\mathsf T}\Gamma_G(xn_j+yk)b
		=Q_G((xa,ya),(xb,yb))=0 .
	\end{equation}
	If $\ell_j$ is a linear equation for the $j$th plane, each entry
	of $\Gamma_G$ vanishes on $\{\ell_j=0\}$ and is therefore divisible
	by $\ell_j$ (take $\ell_j$ as a coordinate). The three linear forms
	are pairwise nonproportional, so their product divides every entry.
	A quadratic divisible by this cubic is zero. Thus
	\eqref{cl:acoustic-uniqueness} gives $G=0$. For fixed $k$,
	the tests on any two planes have a nontrivial common kernel.
	If $u,v$ are their normals, then $G=u^2\boxtimes v^2\ne0$
	gives $Q_G=0$ on both, since all strains
	on the first plane are orthogonal to $u^2$ and those on the second
	to $v^2$.
	
	Suppose $d_C=s^2 h$ in the normalized coordinates of
	Lemma~\ref{cl:normal}, with $s$ and $h$ linearly independent. For
	independent real $k,n$, both $s(n+zk)$ and $h(n+zk)$ have two
	distinct nonreal roots, by positivity on the real plane.
	Assume their root sets are disjoint and $P_*(k,n)\ne0$.
	The roots from $h$ are simple, so their blocks vanish as above.
	Label the roots of $s(n+zk)$ by $z_\pm$ so that
	$\pm\operatorname{Im}z_\pm>0$, and put
	$\mathcal V_\pm=\mathcal V_{z_\pm}$.
	Both spaces have dimension two. For each double root $z=z_\pm$,
	the eigenvalue $z$ of $\mathsf T$ is \emph{semisimple} if
	$\dim\ker\mathsf P(z)=2$ and \emph{defective} if
	$\dim\ker\mathsf P(z)=1$.
	
	Suppose $\mathsf H(\cdot,\mathfrak r)$ is nonzero on each $\mathcal V_\pm$.
	In each space choose a generator $v_\pm=(a_\pm,b_\pm)$ of
	the kernel of this functional. Thus $v_\pm\ne0$ and
	$\mathsf H(v_\pm,\mathfrak r)=0$.
	Write $\mathfrak r_\pm=\mathfrak r_{z_\pm}$. By \eqref{cl:projection},
	$\mathfrak r_\pm\ne0$ and $Q_G(\cdot,\mathfrak r_\pm)=0$ on
	$\mathcal V_\pm$. The diagonal block therefore defines a symmetric
	form on the one-dimensional quotient $\mathcal V_\pm/\C\mathfrak r_\pm$.
	The functional $\mathsf H(v_\pm,\cdot)$ vanishes on $\mathfrak r_\pm$
	and is nonzero on $\mathcal V_\pm$ by nondegeneracy of the restriction
	of $\mathsf H$. It therefore spans the dual of the quotient,
	including the case $\mathsf H(v_\pm,v_\pm)=0$. Every symmetric
	form on this quotient is a scalar multiple of the square of that functional.
	
	For a linear functional $\ell$, write
	$(\ell\otimes\ell)(v,w)=\ell(v)\ell(w)$. Since
	$\mathsf H(v_\pm,\cdot)$ vanishes on all other root spaces, we
	obtain scalars $c_\pm$ such that
	\begin{equation}\label{cl:rankone}
		\begin{aligned}
			Q_G&=\sum_{\pm} c_\pm \mathsf H(v_\pm,\cdot)\otimes \mathsf H(v_\pm,\cdot),\\
			\Gamma(k)^{-1}\Gamma_G(k)\Gamma(k)^{-1}
			&=\sum_{\pm} c_\pm a_\pm a_\pm^{\mathsf T}.
		\end{aligned}
	\end{equation}
	For the second identity, evaluate the first on $(0,y),(0,y')$.
	The left side is $y^{\mathsf T}\Gamma_G(k)y'$, while
	$\mathsf H(v_\pm,(0,y))=(\Gamma(k) a_\pm)\cdot y$ by \eqref{cl:rigid}.
	As $y,y'$ are arbitrary, this gives
	\[
	\Gamma_G(k)=\sum_\pm c_\pm(\Gamma(k) a_\pm)(\Gamma(k) a_\pm)^{\mathsf T}.
	\]
	Multiplying on both sides by the symmetric matrix $\Gamma(k)^{-1}$
	gives the second identity in \eqref{cl:rankone}.
	
	The matrix $\Gamma(k)^{-1}\Gamma_G(k)\Gamma(k)^{-1}$ depends only
	on $k$ and $G$. For two choices $n_1,n_2$ satisfying the preceding
	assumptions, denote the corresponding first components and
	coefficients by $a_\pm(n_j)$ and $c_{\pm,j}$, respectively. Then
	\[
	\begin{aligned}
		\sum_{\pm}c_{\pm,1}a_\pm(n_1)^2
		&=\Gamma(k)^{-1}\Gamma_G(k)\Gamma(k)^{-1}\\
		&=\sum_{\pm}c_{\pm,2}a_\pm(n_2)^2 .
	\end{aligned}
	\]
	If the four matrices $a_\pm(n_j)^2$ are independent, all four
	coefficients vanish. Equation~\eqref{cl:rankone} then gives
	$Q_G=0$ on both planes. Pairing one of them with a third plane
	will allow us to use~\eqref{cl:recover-acoustic}.
	
	\subsection{Choice of two planes for a repeated factor}\label{cl:two-planes}
	
	We first construct strains that will also be used at the triple
	roots in Sections~\ref{sec:trace-kernel} and~\ref{qt:tangent-sec}.
	Let $n,k$ be real orthonormal vectors. Suppose that on a subspace
	$\mathcal M$ containing $n,k$ the pencil, with $p_w=n+wk$, acts by
	\[
	\Gamma_C(p_w)v=m(1+w^2)v+(a-m)p_w(p_w\cdot v)
	\quad(v\in\mathcal M),\qquad a,m>0.
	\]
	For $z=\pm\mathrm i$, $p=p_z$ and $b\in\mathcal M$ define
	\begin{equation}\label{cl:chain}
		\rho_b=-\frac{a-m}{2mz}(p\cdot b),\qquad
		U_z(b)=(b,zb)-\rho_b\mathfrak r,\qquad V_z=(p,zp).
	\end{equation}
	Subtracting the rigid rotation leaves the strain unchanged and gives
	\begin{equation}\label{cl:chain-strain}
		\mathcal S U_z(b)=p\odot b,\quad
		(\mathsf T-zI)U_z(b)=\rho_b V_z,\quad
		(\mathsf T-zI)V_z=0 .
	\end{equation}
	Indeed, $\mathsf P(z)p=0$ and $\mathsf P'(z)p=z(a+m)p$.
	For $u=b-\rho_b k$ we have $U_z(b)=(u,zu+\rho_b p)$.
	The middle identity in~\eqref{cl:chain-strain} thus reduces by
	\eqref{cl:companion} to
	\[
	\mathsf P(z)u+\rho_b\mathsf P'(z)p
	=\big((a-m)(p\cdot b)+2mz\rho_b\big)p=0 .
	\]
	For $0\ne p\in\C^3$ choose $j$ with $p_j\ne0$. If $L_pb=0$,
	then $p_jb_j=0$ and $p_jb_i+p_i b_j=0$ for every $i$, so $b=0$.
	Hence~\eqref{cl:chain-strain} makes $b\mapsto U_z(b)$
	injective with image in $\mathcal V_z$. Equality of the dimensions
	of $\mathcal M$ and $\mathcal V_z$ makes this map onto.
	
	\begin{lemma}\label{cl:plane-choice}
		Suppose $C$ is in one of the normal forms of Lemma~\ref{cl:normal},
		with $d_C=s^2h$ and $s,h$ linearly independent. There are nonempty
		open sets $\mathcal U,W_1,W_2\subset\R^3$ such that every triple
		$(k,n_1,n_2)\in\mathcal U\times W_1\times W_2$ has the following
		properties.
		\begin{enumerate}
			\item For $j=1,2$, the vectors $k,n_j$ are independent.
			The quadratics $s(n_j+zk)$ and $h(n_j+zk)$ have disjoint root
			sets, and \eqref{cl:nonzero} holds at both simple roots.
			\item On each plane, $\mathsf H(\cdot,\mathfrak r)$ is nonzero on
			both generalized eigenspaces $\mathcal V_\pm$. The corresponding eigenvalues of $\mathsf T$
			are defective in \eqref{cl:first} and semisimple in \eqref{cl:second}.
			\item The four matrices $a_\pm(n_j)^2$, $j=1,2$, defined as in
			Section~\ref{cl:double}, are linearly independent in $V_\C$.
		\end{enumerate}
	\end{lemma}
	
	\begin{proof}
		We first arrange the double-root conditions with $k=e_3$.
		In each normal form we shall choose a basis $w_1,w_2$ of $k^\perp$
		and nonzero scalars $d_1,d_2$ such that the first components satisfy
		\[
		a_z(n_j)=d_j k+z w_j,\qquad j=1,2,\quad z=\pm\mathrm i.
		\]
		For each $j$, taking the sum and difference of the two rank-one matrices gives
		\[
		\begin{aligned}
			\frac12\big(a_{\mathrm i}(n_j)^2+a_{-\mathrm i}(n_j)^2\big)
			&=d_j^2 k^2-w_j^2,\\
			\frac{1}{4\mathrm i d_j}
			\big(a_{\mathrm i}(n_j)^2-a_{-\mathrm i}(n_j)^2\big)&=k\odot w_j .
		\end{aligned}
		\]
		In a linear relation between these four matrices, restriction to
		$k^\perp\times k^\perp$ leaves only the two independent rank-one matrices
		$w_1^2,w_2^2$. The remaining two matrices are independent since
		$(k\odot w_j)k=w_j/2$. This proves \textup{(iii)}.
		
		\smallskip
		\noindent\proofheading{Case 1.}
		In~\eqref{cl:first} the diagonal of $\mathsf N$ is nonscalar.
		Label a nonrepeated entry $m_3$. Take $n=e_i$, $i=1,2$, and let $j$
		be the other transverse index. With $m=m_j$, the cross product
		in~\eqref{cl:first} gives the preceding Lam\'e block on
		$\operatorname{span}\{n,k\}$ and the eigenvalue $m_3+m_i w^2$
		on $e_j$. Thus $h(p_z)=am(m_3-m_i)\ne0$ for $z=\pm\mathrm i$.
		The block has rank one there since $a>m$, so the double eigenvalue of $\mathsf T$ is
		defective. By~\eqref{cl:rigid}, \eqref{cl:chain-strain} and
		polarization of~\eqref{cl:first}, for $b=b_n n+b_k k$,
		\[
		\mathsf H(U_z(b),\mathfrak r)=C[p_z,b,k,k]=(a-2m)b_n+azb_k .
		\]
		The functional is nonzero since $az\ne0$. For
		$b=azn+(2m-a)k$ it vanishes, and~\eqref{cl:chain} gives
		\[
		p_z\cdot b=2mz,\qquad \rho_b=m-a,\qquad
		a_z=b-\rho_b k=mk+azn .
		\]
		At each simple root $w$ on these planes, the polarization is
		$e_j$, so $\mathsf H((e_j,we_j),\mathfrak r)=0$. We obtain
		condition~\textup{(i)} by perturbing the planes in the final step.
		
		\smallskip
		\noindent\proofheading{Case 2.}
		In~\eqref{cl:second} take $m_1\ne m_2$. Since $m_1+m_2>0$,
		$m_1^2\ne m_2^2$. Choose $n=(u,v,0)$ on the unit circle with
		$uv\ne0$ and $m_1^2u^2+m_2^2v^2\ne m_3^2$. These inequalities
		hold at all but finitely many points of the circle.
		At $p=n+zk$, $z=\pm\mathrm i$, this gives
		$h(p)\ne0$ and $\Gamma(p)=(\mathsf M p)^2$ of rank one.
		Thus the double eigenvalue of $\mathsf T$ is semisimple. On its eigenspace
		$(b,zb)$ with $b\cdot\mathsf M p=0$, \eqref{cl:rigid} gives
		$\mathsf H((b,zb),\mathfrak r)=\mu b\cdot(2zk-p)$. The cross product
		\[
		a_z=(\mathsf M p)\times(2zk-p)
		=\big(z(m_2+m_3)v,-z(m_1+m_3)u,(m_2-m_1)uv\big)
		\]
		has nonzero third component. Thus the two constraints are
		independent and $a_z$ spans their common kernel in the first
		coordinate of the eigenvector. For $n_1=(u,v,0)$ and
		$n_2=(u,-v,0)$, the transverse vectors in the basis $e_1,e_2$ satisfy
		\[
		\det[w_1\ w_2]=-2(m_2+m_3)(m_1+m_3)uv\ne0
		\]
		by the sign conditions in~\eqref{cl:second}.
		
		We now perturb $(k,n_1,n_2)$. Disjointness of the root sets
		persists. At the double roots the acoustic rank remains two in
		Case~1 by a nonzero minor and one in Case~2 by~\eqref{cl:second}.
		Use~\eqref{cl:projector} to continue a basis $v_1,v_2$ of each
		root space. Writing $\ell(v)=\mathsf H(v,\mathfrak r)$, a continuous
		generator of the required line is
		\[
		\ell(v_2)v_1-\ell(v_1)v_2 .
		\]
		At least one coefficient is nonzero at the initial triple, so this
		vector stays nonzero nearby. The nonzero minor of order four for the
		rank-one matrices $a_\pm(n_j)^2$ therefore persists. Finally
		$P_*(k,n_1)P_*(k,n_2)$ from Lemma~\ref{cl:simple-roots} is a nonzero
		polynomial. Its nonvanishing set is dense among real triples.
		Intersecting with the preceding open set and taking a product
		neighborhood proves all three assertions.
	\end{proof}
	
	Fix $k\in\mathcal U$ from Lemma~\ref{cl:plane-choice}. Choose
	two directions in $W_1$ and one in $W_2$ giving three distinct
	planes through $k$. If the same $G$ satisfies~\eqref{cl:orth}
	on all three, pair each of the first two planes with the last.
	By~\eqref{cl:rankone} all three forms $Q_G$ vanish, and
	\eqref{cl:recover-acoustic} gives $G=0$.
	
	\subsection{Full rank outside the exceptional family}\label{cl:full-rank}
	
	\begin{proof}[Proof of $\mathrm{(i)}\Rightarrow\mathrm{(ii)}$ in Theorem~\ref{thm:generic}]
		We prove the contrapositive by establishing injectivity for
		$C_0\notin\Psi$. We use the same 21 functionals below and in
		Lemma~\ref{qt:cube}.
		
		Fix $k_*\in\mathcal U$ from Section~\ref{cl:double} in the square-free
		case or Section~\ref{cl:two-planes} in the repeated-factor case.
		In the latter case we first work in normalized coordinates.
		For each of the three directions chosen at $k_*$, consider the
		linear functionals on $\mathcal E_\C$ of the form
		\[
		G\longmapsto Q_G(v,w),\qquad
		v\in\mathcal V_z,\quad w\in\mathcal V_{z'},\quad z\ne z'.
		\]
		The preceding arguments show that their common kernel is zero.
		As $\dim\mathcal E_\C=21$, we can select 21 independent functionals. In a fixed basis of $\mathcal E_\C$,
		their coordinate rows form an invertible matrix.
		
		Keep the selected vectors $n$ fixed. For each functional, choose two
		disjoint disks, each isolating one of its two roots in the spectrum.
		As $k$ varies, apply the projectors~\eqref{cl:projector} to the two
		chosen vectors. Each projected vector is annihilated by the
		characteristic polynomial of $\mathsf T$ restricted to the
		corresponding spectral subspace. The two polynomials remain
		relatively prime, so Lemma~\ref{cl:sep} expresses the continued
		functional in terms of boundary pairings. The spectral projectors
		continue entire groups of generalized eigenspaces through a splitting
		of roots as the background varies. For the fixed background, continuity
		preserves independence on a sufficiently small closed ball about
		$k_*$ in $\mathcal U$. The inverse matrix is uniformly bounded
		there by compactness.
		Simultaneous rescaling $(k,n)\mapsto(\theta k,\theta n)$
		with $\theta>0$ leaves $\mathsf T$ unchanged and multiplies $\mathcal S$ by
		$\theta$, hence each functional by $\theta^2$.
		
		If we normalized the elasticity tensor, we must transport the selected
		functionals back to the original coordinates. Write $C$ for the original
		tensor and $C'=|\det R|^{-1}\mathcal T_R C$ for the normalized tensor.
		Use primes for the transformed quantities, write $\mathsf P_{C'}$
		for the pencil in the new coordinates, and put
		\[
		k=R^{\mathsf T}k',\qquad
		n=R^{\mathsf T}n',\qquad
		\mathsf U_R=\operatorname{diag}(R^{-\mathsf T},R^{-\mathsf T}).
		\]
		By \eqref{cl:acoustic-change} and \eqref{cl:companion},
		\[
		\begin{aligned}
			\mathsf P_{C'}(z)&=|\det R|^{-1}R\mathsf P(z)R^{\mathsf T},\\
			\mathsf T'\mathsf U_R&=\mathsf U_R\mathsf T,\\
			\mathcal S'(\mathsf U_R v)&=R^{-\mathsf T}\mathcal S(v)R^{-1},\\
			Q'_{\mathcal T_R G}(\mathsf U_R v,\mathsf U_R w)&=Q_G(v,w).
		\end{aligned}
		\]
		The scalar factor in the transformed pencil cancels in $\mathsf T'$.
		Thus $\mathsf U_R^{-1}$ carries the selected spectral subspaces of
		$\mathsf T'$ to those of $\mathsf T$. The strain transformation cancels the
		four factors of $R$ in $\mathcal T_R G$. These fixed isomorphisms
		preserve independence, continuity and uniform boundedness of the
		inverse. Take $\mathcal U_*$ to be the interior of the ball chosen
		above, transported by $R^{\mathsf T}$ if we used normalized
		coordinates.
		
		Denote the resulting functionals by $\ell_s(k)$.
		For a distribution $Z$ compactly supported in $\Omega$ with
		$\mathscr D[Z]=0$, Lemma~\ref{cl:sep} with $\tau=1$ now gives
		\[
		\ell_s(k)[F_Z(k)]=0\qquad(1\le s\le21,\ k\in\mathcal U_*).
		\]
		Hence $F_Z$ vanishes on $\mathcal U_*$. It is entire by
		Section~\ref{tn:transforms}. Choose a product of open real intervals
		in $\mathcal U_*$. Applying the one-variable identity theorem
		successively in the three coordinates gives $F_Z\equiv0$ on $\C^3$.
		In particular $\widehat Z(\xi)=F_Z(-\mathrm i\xi)=0$ for every
		$\xi\in\R^3$. Fourier injectivity gives $Z=0$, as required.
	\end{proof}
	
	With $\tau=-\mathrm iR$, the same functionals recover the Fourier
	value $\widehat Z(Rk)=F_Z(-\mathrm iRk)$. Section~\ref{qt:section}
	estimates the norms of the required boundary traces and of the
	inverse coefficient matrix as the background approaches $\Psi$.
	
	\subsection{Elements of the linearized kernel supported in an interior ball}\label{cl:invisible}
	
	To prove (iii)$\Rightarrow$(i) in Theorem~\ref{thm:generic}, we
	first construct nonzero elements of the linearized kernel for the isotropic system.
	We seek a field $Z$ such that, for every equilibrium $v$,
	$\Div(Z\varepsilon(v))$ is the background operator applied to a
	compactly supported vector field. Integration by parts against
	a second equilibrium then gives zero. The same argument proves
	sufficiency in Theorem~\ref{thm:trace-kernel}.
	
	For $k\in\C^3$ set $r=k\cdot k$ and define
	\begin{equation}\label{tk:symbol}
		\begin{gathered}
			J(k)=rI_3-2k\otimes k,\\
			B_{ijm\ell}(k)=J_{im}(k)J_{j\ell}(k)+J_{i\ell}(k)J_{jm}(k)
			-r^2\delta_{ij}\delta_{m\ell}.
		\end{gathered}
	\end{equation}
	The symbol acts by
	\[
	B(k)E=2J(k)EJ(k)-r^2(\tr E)I_3,
	\]
	so $B(k)\in\mathcal E_\C$.
	Substituting $\partial_j$ for $k_j$ defines a fourth-order operator
	$B(\partial)$ from scalar potentials to stiffness fields.
	Write $J=J(k)$. For nonzero real $k$, $J/r$ is the reflection
	in $k^\perp$. In particular $J^2=r^2I_3$ and $\tr J=r$,
	identities which extend by
	polynomiality to complex $k$. For nonzero real $k=p+t$ with
	$p,t\in\C^3$ and $p\cdot p=t\cdot t=0$, we have
	$J(k)p=-rt$ and $J(k)t=-rp$. Thus for $a,b\in\C^3$,
	\[
	2\big(J(k)(p\odot a)J(k)\big):(t\odot b)
	=r^2(p\cdot a)(t\cdot b).
	\]
	The trace term in $B(k)$ cancels this pairing. To extend the
	cancellation to arbitrary equilibria, we use a local differential
	factorization. We first record two contractions of the symbol,
	\begin{equation}\label{tk:symbol-trace}
		\begin{aligned}
			q(B(k))&=(\tr J)^2+\tr(J^2)-3r^2=r^2,\\
			B(k)I_3&=2J^2-3r^2I_3=-r^2I_3.
		\end{aligned}
	\end{equation}
	
	In differential expressions $\Delta=\sum_{j=1}^3\partial_j^2$
	denotes the Laplacian. For the isotropic elasticity tensor $C$ in
	\eqref{tn:background}, set $\gamma=(\lambda+\mu)/\mu>0$ and
	$\mathscr P=\Delta I_3+\gamma\nabla\Div$. Then
	$\mathscr L_C=-\mu\mathscr P$.
	We construct a bilinear differential operator $\mathscr R$ of
	total order four, with at least one derivative on each argument,
	such that for every scalar distribution $\beta$ and smooth
	solution $v$ of $\mathscr P v=0$ on the same open set,
	\begin{equation}\label{tk:bg-equations}
		\Div\big((B(\partial)\beta)\varepsilon(v)\big)
		=\mathscr P\mathscr R(\beta,v).
	\end{equation}
	The derivatives on $\beta$ ensure that
	$\operatorname{supp}\mathscr R(\beta,v)\subset
	\operatorname{supp}\nabla\beta$. This matters when $\Omega$ has
	cavities, i.e., bounded components of
	$\R^3\setminus\overline\Omega$.
	
	Use formal vectors $\zeta,t$ for derivatives on $\beta,v$, respectively,
	and $c$ for the amplitude of $v$. For multi-indices $\nu,\eta$,
	the monomial $\zeta^\nu t^\eta c_j$ represents
	$(\partial^\nu\beta)(\partial^\eta v_j)$, and an outer derivative
	has symbol $\sigma=\zeta+t$. Write $r=\zeta\cdot\zeta$,
	$Q=t\cdot t$, $\rho=\sigma\cdot\sigma$ and $w=\zeta\cdot t$.
	The contractions with the amplitude are $c_\zeta=\zeta\cdot c$
	and $c_t=t\cdot c$.
	The symbols of $\mathscr P v$ and of the left side of
	\eqref{tk:bg-equations} are, respectively,
	\[
	\begin{aligned}
		D_v&=Qc+\gamma t c_t=\mu^{-1}\Gamma_C(t)c,\\
		X_v&=(B(\zeta)(t\odot c))\sigma=L_\sigma^{\mathsf T}B(\zeta)L_t c .
	\end{aligned}
	\]
	It suffices to express the error in the factorization as a
	polynomial combination of the components of $D_v$, with
	coefficients depending on $\zeta,t$. In physical variables each
	term then contains $\mathscr P v$ or one of its derivatives.
	We can also discard terms containing $Qc_t$, since
	$(1+\gamma)Qc_t=t\cdot D_v$.
	
	With $J=J(\zeta)$ the formula for $B$ gives
	\[
	\begin{aligned}
		X_v&=(\sigma\cdot Jt)Jc+(\sigma\cdot Jc)Jt-r^2c_t\sigma,\\
		\sigma\cdot Jt&=-w\rho+(r+w)Q,\\
		\sigma\cdot Jc&=-c_\zeta\rho+Qc_\zeta+rc_t .
	\end{aligned}
	\]
	We first extract the Laplacian factor $\rho$ modulo the
	equilibrium equations. The scalar $m$ below will account for the
	longitudinal part of the operator. Set
	\[
	\begin{aligned}
		Y_v&=-wJc-c_\zeta Jt-\gamma c_t Jt-rc_t\zeta,\\
		m&=2wc_\zeta+2\gamma wc_t-rc_t .
	\end{aligned}
	\]
	Using $Jc=rc-2c_\zeta\zeta$, $Jt=rt-2w\zeta$ and
	$\rho=r+2w+Q$, we collect the coefficients of $Jc,Jt,\zeta$
	in $X_v-\rho Y_v$ and expand the scalar product $\sigma\cdot Y_v$.
	This gives
	\[
	\begin{aligned}
		X_v-\rho Y_v
		&=Q(r+w)Jc+(Qc_\zeta+\gamma\rho c_t)Jt+rQc_t\zeta,\\
		\sigma\cdot Y_v
		&=(r+2w)(m-\gamma wc_t)-rQ(c_\zeta+\gamma c_t).
	\end{aligned}
	\]
	Now subtract $\rho m$ in the second line. Regrouping both lines
	with $JD_v=QJc+\gamma c_tJt$ and
	$\zeta\cdot D_v=Qc_\zeta+\gamma wc_t$ yields
	\[
	\begin{aligned}
		X_v-\rho Y_v
		&=(r+w)J D_v+(\zeta\cdot D_v)Jt
		+Qc_t(\gamma Jt+r\zeta),\\
		\sigma\cdot Y_v-\rho m
		&=\big(r-\gamma(r+2w)\big)Qc_t-(r+2w)(\zeta\cdot D_v).
	\end{aligned}
	\]
	To see how to combine these identities, recall the inverse
	used in~\eqref{cl:lame-response}. For $\rho\ne0$,
	\[
	\mu\Gamma_C(\sigma)^{-1}(\rho Y_v)
	=Y_v-\frac{\gamma}{1+\gamma}\sigma\,\frac{\sigma\cdot Y_v}{\rho}.
	\]
	Replacing the quotient by $m$ as suggested by the second identity
	gives the polynomial symbol
	\begin{equation}\label{tk:product}
		\mathscr R(\zeta,t)c=Y_v-\frac{\gamma}{1+\gamma}\sigma m .
	\end{equation}
	Direct multiplication, valid also at $\rho=0$, gives
	\[
	\begin{aligned}
		&X_v-(\rho I_3+\gamma\sigma\otimes\sigma)\mathscr R(\zeta,t)c\\
		&\qquad=(X_v-\rho Y_v)-\gamma\sigma(\sigma\cdot Y_v-\rho m).
	\end{aligned}
	\]
	By the two preceding identities and $(1+\gamma)Qc_t=t\cdot D_v$,
	the right side is a polynomial combination of the components of
	$D_v$. The product rule gives \eqref{tk:bg-equations} whenever
	$\mathscr P v=0$. This also holds for distributional $\beta$,
	since $v$ is smooth.
	
	Every monomial of \eqref{tk:product} has total degree four and
	degree between one and three in $\zeta$. We record the part with
	just one derivative on $\beta$, which will detect the gradient
	of the potential inside cavities in Section~\ref{tk:representation}.
	All terms of $Y_v$ are at least quadratic in $\zeta$, so this part
	comes from $2\gamma wc_t$ in $m$. Its symbol is
	$-2\gamma^2twc_t/(1+\gamma)$. In physical variables this term is
	\begin{equation}\label{tk:gradient-term}
		-\frac{2\gamma^2}{1+\gamma}
		\big(\nabla^2\Div v\big)\nabla\beta .
	\end{equation}
	
	Let $\beta$ be a scalar distribution on $\R^3$ with
	$\operatorname{supp}\nabla\beta\Subset\Omega$ and put
	$Z=B(\partial)\beta$. Let $u,v$ be two isotropic equilibria in
	$\Omega$. Both are smooth in the interior. The distributions
	$Z$ and $\mathscr R(\beta,v)$ are supported in
	$\operatorname{supp}\nabla\beta$, since each term differentiates
	$\beta$. We may therefore multiply $u$ by a cutoff equal to one
	near that compact set when integrating by parts. Symmetry of the
	stress, \eqref{tk:bg-equations} and formal self-adjointness give
	\begin{equation}\label{tk:kernel-image}
		\begin{aligned}
			\langle Z,\varepsilon(u)\boxtimes\varepsilon(v)\rangle
			&=-\langle\Div(Z\varepsilon(v)),u\rangle\\
			&=-\langle\mathscr R(\beta,v),\mathscr P u\rangle=0 .
		\end{aligned}
	\end{equation}
	The argument uses only the equations in a neighborhood of the
	support of $\nabla\beta$. By \eqref{tk:distribution-map}, this proves
	$\mathscr D[Z]=0$ for the isotropic background.
	
	\begin{proof}[Completion of the proof of Theorem~\ref{thm:generic}]
		For $x=Ry$ with $R$ an invertible real matrix, set $P_R=RR^{\mathsf T}$ and
		$u(x)=R^{-\mathsf T}v(R^{-1}x)$. Then
		\begin{equation}\label{cl:strain-change}
			\varepsilon_x(u)=R^{-\mathsf T}\varepsilon_y(v)R^{-1}.
		\end{equation}
		For a stiffness field $G$ on $R^{-1}\Omega$ put
		$G'(x)=|\det R|^{-1}\mathcal T_R(G(R^{-1}x))$. For two displacements
		$v_1,v_2$ and their transforms $u_1,u_2$, the Jacobian cancels the
		determinant factor and we obtain
		\[
		\int_\Omega (G'\varepsilon_x(u_1)):\varepsilon_x(u_2)\,\mathrm dx
		=
		\int_{R^{-1}\Omega}(G\varepsilon_y(v_1)):\varepsilon_y(v_2)\,\mathrm dy .
		\]
		The change of displacement is invertible and preserves zero
		boundary values. Thus the weak equations identify the equilibrium
		spaces bijectively. The same integral identity with $G$ equal to
		a perturbation transports the derivative in \eqref{tn:derivative}.
		
		Starting with an isotropic elasticity tensor $C_{\mathrm{iso}}$, we obtain
		\[
		C' E=|\det R|^{-1}(\mathcal T_R C_{\mathrm{iso}})E
		=\frac{2\mu P_R E P_R+\lambda(P_R:E)P_R}{\sqrt{\det P_R}} .
		\]
		Write $P_R=tP$ with $t=(\det P_R)^{1/3}$ and $\det P=1$.
		Then $C'=C_A$ in~\eqref{gen:exceptional-family} with $A=P^{1/2}$
		and moduli $\lambda'=\sqrt t\,\lambda$, $\mu'=\sqrt t\,\mu$.
		Conversely, taking $R=A$ with the primed moduli gives every
		$C_0\in\Psi$.
		
		Let $U\Subset\Omega$ be a ball and choose a ball
		$B'\Subset R^{-1}U$. For $0\ne\beta\in C_c^\infty(B';\R)$ put
		$Z=B(\partial)\beta$, using the symbol \eqref{tk:symbol}.
		By \eqref{tk:kernel-image} the pairing of $Z$ with the strains
		of any two isotropic equilibria on $R^{-1}\Omega$ vanishes.
		Also $q(Z)=\Delta^2\beta\ne0$ by \eqref{tk:symbol-trace}, since
		a compactly supported biharmonic function vanishes. Consequently
		\[
		Z'(x)=|\det R|^{-1}\mathcal T_R\big(Z(R^{-1}x)\big)
		\]
		is a nonzero kernel element at $C'$ supported in $U$. Taking
		pairwise disjoint balls $B'$ in $R^{-1}U$ gives infinitely many
		linearly independent smooth perturbations.
		
		To compute $\dim\Psi$, we recover the normalized parameters
		smoothly from the tensor. For $v\in\R^3$ we have
		\[
		\sqrt{f_{C_A}(v)}=v^{\mathsf T}Qv,\qquad
		Q=\sqrt{\lambda'+2\mu'}P,\qquad
		P=(\det Q)^{-1/3}Q .
		\]
		For $i\ne j$, polarization gives
		\[
		Q_{ii}=\sqrt{f_{C_A}(e_i)},\qquad
		Q_{ij}=\frac{\sqrt{f_{C_A}(e_i+e_j)}-Q_{ii}-Q_{jj}}{2}.
		\]
		All radicands are positive, so these formulas are smooth in a
		neighborhood of $C_A$. The same holds for $P$ and its positive
		square root $A$. For the recovered isotropic tensor
		$C_{\rm iso}=\mathcal T_A^{-1}C_A$ and any fixed unit trace-free
		$E\in V$,
		\[
		\mu'=\frac12(C_{\rm iso}E):E,\qquad
		\lambda'=\frac{(C_{\rm iso}I_3):I_3-6\mu'}{9}.
		\]
		These formulas give a smooth left inverse to the parametrization,
		so its differential is injective and its inverse on the image is
		continuous. The condition $\det P=1$ removes one dimension from the
		symmetric positive definite matrices, since $D\det(P)[P]=3$ there.
		Thus $\Psi$ is an embedded submanifold of dimension $5+2=7$.
		Together with the injectivity proved in
		Section~\ref{cl:full-rank}, this completes the classification.
	\end{proof}
	
	If $C_0\in\Psi$, we may choose $U$ in $\operatorname{int}K$.
	The resulting smooth kernel element has finite
	$\mathcal R_\alpha$ for every $0<\alpha\le1$. If $C_0\notin\Psi$,
	injectivity gives $m_{\mathrm{ker}}=\infty$ by \eqref{fw:thresholds}.
	This proves \eqref{main:exceptional}.
	
	\section{The linearized kernel on the exceptional family}\label{sec:trace-kernel}
	
	We show that the scalar potentials of Section~\ref{cl:invisible}
	generate the entire interior kernel and determine which support
	condition they must satisfy. Here $K\Subset\Omega$ may be any
	compact set. We begin with an isotropic background
	\eqref{tn:background} and pass to $\Psi$ in Section~\ref{ex:transport}.
	
	Entire solutions determine the line $\C B(k)$ containing $F_Z(k)$
	at each real $k\ne0$. Identity~\eqref{tk:kernel-image} on $\R^3$
	holds for every compactly supported potential, including potentials
	that vary inside a cavity. Solutions generated by sources outside
	$\overline\Omega$ impose the additional condition
	$\operatorname{supp}\nabla\beta\Subset\Omega$.
	
	\subsection{The one-dimensional common kernel at each nonzero real frequency}
	
	For a nonzero, nonnegative $\beta\in C_c^\infty(\Omega)$, the
	kernel field $Z=B(\partial)\beta$ in~\eqref{tk:kernel-image}
	satisfies $F_Z(k)=B(k)F_\beta(k)$ by integration by parts.
	This transform is nonzero for real $k\ne0$, since $F_\beta(k)>0$
	and $q(B(k))=|k|^4$ by~\eqref{tk:symbol-trace}. The two triple
	roots of the isotropic pencil determine why only this direction
	is possible.
	
	\begin{lemma}\label{lem:trace-free}
		Let $C_0$ be isotropic as in \eqref{tn:background}. If $Z\in X$
		has compact support in $\Omega$ and satisfies $D[Z]=0$, then
		\begin{equation}\label{tk:necessary-line}
			F_Z(k)\in\C B(k)\qquad
			(k\in\R^3\setminus\{0\}).
		\end{equation}
		Moreover $ZI_3=-q(Z)I_3$ almost everywhere. If $q(Z)=0$ then $Z=0$.
	\end{lemma}
	
	\begin{proof}
		\proofheading{Step 1.}
		Fix $k\ne0$, put $u=k/|k|$ and take three pairwise nonparallel
		unit vectors $n\in u^\perp$. Use $(k,|k|n)$ in
		Lemma~\ref{cl:sep} with $\tau=1$. Dividing the pair by $|k|$
		leaves $\mathsf T$ unchanged and divides $\mathcal S$ by $|k|$.
		For this normalized pair let $p_z=n+zu$. The pencil has determinant
		$\mu^2(\lambda+2\mu)(1+z^2)^3$. At $z=\pm\mathrm i$ the acoustic
		kernel has dimension two and $\dim\mathcal V_z=3$. Applying
		\eqref{cl:chain}--\eqref{cl:chain-strain} with $m=\mu$,
		$a=\lambda+2\mu$ and $\mathcal M=\C^3$ gives
		\begin{equation}\label{tk:strain-image}
			\mathcal S(\mathcal V_z)=p_z\odot\C^3,\qquad
			(\mathsf T-zI)^2|_{\mathcal V_z}=0 .
		\end{equation}
		Thus for $G=F_Z(k)$ the condition $D[Z]=\mathscr D[Z]=0$
		implies $L_{p_{\mathrm i}}^{\mathsf T}G L_{p_{-\mathrm i}}=0$ on
		each plane. Conversely, for any $G\in\mathcal E_\C$ there are
		only two distinct roots on this plane. By~\eqref{tk:strain-image}
		the displayed matrix equation annihilates the entire block
		$\mathcal V_{\mathrm i}\times\mathcal V_{-\mathrm i}$.
		Symmetry of $Q_G$ gives the reverse block, proving equivalence
		with~\eqref{cl:matrix-test}.
		
		\medskip
		\noindent\proofheading{Step 2.}
		Set $F(x)=L_x^{\mathsf T}G L_u$, so that $F(u)=\Gamma_G(u)$.
		For each of the three chosen $n$, the mixed block equation reads
		\[
		0=(L_n+\mathrm i L_u)^{\mathsf T}G(L_n-\mathrm i L_u)
		=\Gamma_G(n)+\Gamma_G(u)+\mathrm i\big(F(n)^{\mathsf T}-F(n)\big).
		\]
		For $G\in\mathcal E_\C$, adding and subtracting the ordinary
		transpose separates the symmetric and skew-symmetric parts. Hence
		\begin{equation}\label{tk:values}
			\Gamma_G(x)=-(x\cdot x)\Gamma_G(u),\qquad F(x)=F(x)^{\mathsf T}
			\quad(x\in u^\perp).
		\end{equation}
		Indeed, every entry of $\Gamma_G(x)+(x\cdot x)\Gamma_G(u)$ is
		a homogeneous quadratic in two coordinates on $u^\perp$.
		It vanishes on three distinct lines and is therefore divisible by
		three distinct linear factors. The same argument applies to the
		linear entries of $F(x)-F(x)^{\mathsf T}$.
		
		Since $F(u)$ is symmetric, linearity extends the symmetry of
		$F(x)$ to every $x$. The minor symmetry in the first two entries of
		$G[x,y,u,b]$ and the symmetry of $F(x)$ give
		\[
		y\cdot F(x)b=G[x,y,u,b]=x\cdot F(y)b,\qquad
		y\cdot F(x)b=b\cdot F(x)y .
		\]
		These two transpositions give full symmetry in $x,y,b$.
		In particular $F(x)u=F(u)x=\Gamma_G(u)x$. Since $L_u x=L_x u$,
		we also have $F(x)x=L_x^{\mathsf T}G L_xu=\Gamma_G(x)u$.
		For $x,y\perp u$,
		polarization of the second identity and~\eqref{tk:values} yield
		\[
		2F(x)y=\big(\Gamma_G(x+y)-\Gamma_G(x)-\Gamma_G(y)\big)u
		=-2(x\cdot y)\Gamma_G(u) u .
		\]
		For orthonormal $x,y\perp u$, symmetry gives
		$-y\cdot \Gamma_G(u) u=y\cdot F(x)x=x\cdot F(x)y=0$.
		Also $y\cdot \Gamma_G(u) x=u\cdot F(x)y=-(x\cdot y)u\cdot \Gamma_G(u) u$
		for all $x,y\perp u$. Therefore
		\[
		\Gamma_G(u)=(u\cdot\Gamma_G(u)u)(2u^2-I_3) .
		\]
		This determines $G$. Indeed, if $\Gamma_G(u)=0$, then $F(x)=0$ for
		$x\perp u$. For any such $x$ and any real $t$ we have
		\[
		\Gamma_G(x+tu)=\Gamma_G(x)+t\big(F(x)+F(x)^{\mathsf T}\big)+t^2\Gamma_G(u)=0 .
		\]
		Thus $\Gamma_G\equiv0$ and~\eqref{cl:acoustic-uniqueness} gives $G=0$.
		The potential preceding the lemma shows that the mixed block
		of $Q_{B(k)}$ vanishes on every plane through $k$. By~\eqref{tk:symbol},
		$\Gamma_{B(k)}(u)=|k|^4(2u^2-I_3)$. Subtracting a multiple of $B(k)$
		to make the acoustic matrix at $u$ zero therefore gives
		\[
		G=\frac{u\cdot\Gamma_G(u)u}{|k|^4}\,B(k).
		\]
		For $G=F_Z(k)$ this proves~\eqref{tk:necessary-line}.
		
		\medskip
		\noindent\proofheading{Step 3.}
		By~\eqref{tk:symbol-trace} the operator trace of $B(k)$ is
		$|k|^4$, so $u\cdot\Gamma_G(u)u=q(G)=F_{q(Z)}(k)$ for $G=F_Z(k)$.
		Fix $0\ne\xi\in\R^3$. Homogeneity of $B$ gives, for real $w\ne0$,
		\[
		F_Z(w\xi)=|\xi|^{-4}B(\xi) F_{q(Z)}(w\xi).
		\]
		Both sides are entire in $w$ by compact support. Evaluating
		their common continuation at $w=-\mathrm i$ gives
		\begin{equation}\label{tk:multiplier}
			\widehat Z(\xi)=|\xi|^{-4}B(\xi)\widehat{q(Z)}(\xi)
			\qquad(\xi\ne0).
		\end{equation}
		Applying~\eqref{tk:multiplier} to $I_3$ and using~\eqref{tk:symbol-trace}
		yields $\widehat Z(\xi)I_3=-\widehat{q(Z)}(\xi)I_3$.
		Continuity at the origin and Fourier injectivity give the pointwise
		identity. If $q(Z)=0$, the same argument applied directly
		to~\eqref{tk:multiplier} gives $Z=0$.
	\end{proof}
	
	At an isotropic background, Steps~1 and~2 identify $\C B(k)$ as the
	common kernel of the distinct-root blocks on $\mathcal E_\C$ for
	any three distinct planes through $k\ne0$, with the normalized
	transverse directions of Step~1. Each plane gives at most nine
	scalar equations. Thus two planes give rank at most 18, while three
	give rank 20.
	
	\subsection{Reconstruction and the support of the potential}\label{tk:representation}
	
	Since $q(B(k))=(k\cdot k)^2$, every potential for $Z$ solves
	$\Delta^2\beta=q(Z)$. The multiplier identity~\eqref{tk:multiplier}
	allows us to recover $Z$ from the solution of this scalar equation.
	
	For a compact set $L\subset\R^3$, let $U_\infty(L)$ be the unbounded
	component of $\R^3\setminus L$ and define
	$\operatorname{hull}(L)=\R^3\setminus U_\infty(L)$. This set is
	the union of $L$ and all bounded components of its complement.
	We write $W_c^{4,\infty}(\R^3)$ for compactly supported
	functions with essentially bounded weak derivatives through order
	four, and $|\nabla^4\beta|$ for the Euclidean norm of the array of
	fourth derivatives.
	
	\begin{theorem}
		\label{thm:trace-kernel}
		Let $C_0$ satisfy \eqref{tn:background}. For any compact
		$K\Subset\Omega$ and $Z\in X_K$, the identity $D[Z]=0$ holds
		if and only if there exists a real potential
		$\beta\in W_c^{4,\infty}(\R^3)$ such that
		\begin{equation}\label{tk:kernel}
			Z=B(\partial)\beta\quad\text{on }\R^3,\qquad
			\operatorname{supp}\nabla\beta\Subset\Omega .
		\end{equation}
		In this case the potential $\beta$ is unique, and the following
		properties hold.
		\begin{enumerate}
			\item
			The potential satisfies
			\[
			\operatorname{supp}\beta
			\subset\operatorname{hull}(\operatorname{supp}Z)
			\subset\operatorname{hull}(K).
			\]
			If $Z$ is smooth, so is $\beta$.
			
			\item
			Almost everywhere on $\R^3$ we have
			\begin{equation}\label{tk:structure}
				q(Z)=\Delta^2\beta,\qquad ZI_3=-q(Z)I_3 .
			\end{equation}
			There are universal constants $c_1,c_2>0$ such that for
			almost every $x\in\R^3$,
			\begin{equation}\label{tk:endpoint}
				c_1|\nabla^4\beta(x)|\le\|Z(x)\|_{\mathcal L(V)}
				\le c_2|\nabla^4\beta(x)|.
			\end{equation}
			
			\item
			For each real $s$,
			\begin{equation}\label{tk:norm-identity}
				\|Z\|_{H^s(\R^3;\mathcal E)}
				=\sqrt{21}\,\|q(Z)\|_{H^s(\R^3)}
			\end{equation}
			whenever either norm is finite. We take both norms after zero
			extension and use the Hilbert--Schmidt norm on tensor values.
		\end{enumerate}
	\end{theorem}
	
	If $\R^3\setminus\operatorname{supp}Z$ is connected, the support
	bound gives $\operatorname{supp}\beta\subset\operatorname{supp}Z$.
	If $\operatorname{hull}(K)\Subset\Omega$, the same bound implies
	$\operatorname{supp}\nabla\beta\Subset\Omega$.
	In general the potential may take different constant values on
	different components of the exterior. Compact support fixes the
	constant on the unbounded component to be zero.
	
	\begin{proof}[Proof of Theorem~\ref{thm:trace-kernel}]
		Sufficiency follows from~\eqref{tk:kernel-image} and~\eqref{tn:derivative},
		since the gradient condition permits integration by parts inside
		$\Omega$. For necessity, suppose $D[Z]=0$.
		
		\medskip
		\noindent\proofheading{Step 1.}
		Multiplying~\eqref{tk:multiplier} by $|\xi|^4$ gives an identity
		valid also at $\xi=0$, where both sides vanish. Since
		$B(\mathrm i\xi)=B(\xi)$, Fourier inversion in distributions gives
		\begin{equation}\label{tk:distribution}
			\Delta^2Z=B(\partial)q(Z)\quad\text{in }\R^3.
		\end{equation}
		Let $\delta_0$ denote the Dirac mass at the origin. The identities
		$\Delta|x|=2/|x|$ and $\Delta(1/|x|)=-4\pi\delta_0$ show that
		$\Phi_{\mathrm{bi}}(x)=-|x|/(8\pi)$ satisfies
		$\Delta^2\Phi_{\mathrm{bi}}=\delta_0$. Define $\beta$ by convolution,
		$\beta=\Phi_{\mathrm{bi}}*q(Z)$. The compact support of $Z$
		permits us to move derivatives between the convolution factors.
		Using \eqref{tk:distribution}, we find
		\begin{equation}\label{tk:convolution}
			\begin{aligned}
				\Delta^2\beta&=q(Z),\\
				B(\partial)\beta
				&=\Phi_{\mathrm{bi}}*B(\partial)q(Z)
				=\Phi_{\mathrm{bi}}*\Delta^2Z\\
				&=(\Delta^2\Phi_{\mathrm{bi}})*Z=Z .
			\end{aligned}
		\end{equation}
		
		\medskip
		\noindent\proofheading{Step 2.}
		The scalar equation controls a contraction of $\nabla^4\beta$.
		To obtain the full array in $L^\infty$ we use the remaining
		components of $Z$ in \eqref{tk:convolution}. All identities
		in this step hold in distributions. With $J=J(k)$ and $r=k\cdot k$,
		\eqref{tk:symbol} gives
		\[
		\sum_j B_{ijmj}=J_{im}\tr J+(J^2)_{im}-r^2\delta_{im}=rJ_{im}.
		\]
		Substituting derivatives for $k$ yields
		\begin{equation}\label{tk:potential-contraction}
			\sum_j Z_{ijmj}
			=\delta_{im}\Delta^2\beta-2\partial_i\partial_m\Delta\beta.
		\end{equation}
		Write $\partial_{im}=\partial_i\partial_m$ and similarly for
		higher derivatives. By \eqref{tk:potential-contraction} we have
		\[
		\partial_{im}\Delta\beta
		=\frac12\Big(\delta_{im}q(Z)-\sum_j Z_{ijmj}\Big).
		\]
		To recover the uncontracted derivatives, expand the two products
		of $J$ in \eqref{tk:symbol}. Each contributes
		$4\partial_{ijm\ell}\beta$, giving
		\begin{equation}\label{tk:potential-expansion}
			\begin{aligned}
				Z_{ijm\ell}
				&=(\delta_{im}\delta_{j\ell}+\delta_{i\ell}\delta_{jm}
				-\delta_{ij}\delta_{m\ell})\Delta^2\beta\\
				&\quad-2(\delta_{im}\partial_{j\ell}+\delta_{j\ell}\partial_{im}
				+\delta_{i\ell}\partial_{jm}+\delta_{jm}\partial_{i\ell})\Delta\beta
				+8\partial_{ijm\ell}\beta .
			\end{aligned}
		\end{equation}
		By~\eqref{tk:convolution} and~\eqref{tk:potential-contraction},
		all terms on the right except the last are fixed linear
		combinations of the entries of $Z$. Solving for the last term
		places every fourth derivative in $L^\infty$. This formula and
		\eqref{tk:potential-expansion} give bounded linear maps in both
		directions between fixed finite-dimensional spaces, proving
		\eqref{tk:endpoint} with universal constants.
		
		\medskip
		\noindent\proofheading{Step 3.}
		Put $L_Z=\operatorname{supp}Z$. The convolution defining $\beta$
		is smooth off $L_Z$, and \eqref{tk:endpoint} gives
		$\nabla^4\beta=0$ there. On each connected component of
		$\R^3\setminus L_Z$, the potential therefore agrees with a
		polynomial of degree at most three. Indeed its local Taylor
		polynomials of degree three are exact and agree on overlaps.
		
		Let $P_3$ denote the polynomial on $U_\infty(L_Z)$, extended as
		a polynomial to $\R^3$. Then $\beta-P_3$ vanishes outside a
		sufficiently large ball and $\Delta^2P_3=0$. Moving $\Delta^2$
		from the compactly supported difference to the fundamental
		solution gives
		\begin{equation}\label{tk:potential-support}
			\begin{aligned}
				\beta&=\Phi_{\mathrm{bi}}*q(Z)
				=\Phi_{\mathrm{bi}}*\Delta^2(\beta-P_3)\\
				&=(\Delta^2\Phi_{\mathrm{bi}})*(\beta-P_3)=\beta-P_3 .
			\end{aligned}
		\end{equation}
		Hence $P_3=0$, so
		\[
		\operatorname{supp}\beta\subset\operatorname{hull}(L_Z)
		\subset\operatorname{hull}(K).
		\]
		The second inclusion follows from $U_\infty(K)\subset U_\infty(L_Z)$.
		If $\R^3\setminus L_Z$ is connected, then $\operatorname{hull}(L_Z)=L_Z$.
		
		To control the lower derivatives, convolve $\beta$ with a standard
		nonnegative mollifier of radius $\epsilon$. For $0<\epsilon<1$
		the mollifications $\beta_\epsilon$ are supported in a common
		cube $(-R,R)^3$. For $|\nu|\le3$ put $m=4-|\nu|$. Integrating
		$m$ times from the face $x_1=-R$ gives
		\[
		\|\partial^\nu\beta_\epsilon\|_\infty
		\le (2R)^m\|\partial_1^m\partial^\nu\beta_\epsilon\|_\infty
		\le (2R)^m\|\partial_1^m\partial^\nu\beta\|_\infty .
		\]
		The last norm is finite by Step~2. For each test function $\psi$,
		passing to the distributional limit gives
		\[
		|\langle\partial^\nu\beta,\psi\rangle|
		\le (2R)^m\|\partial_1^m\partial^\nu\beta\|_\infty\|\psi\|_1 .
		\]
		Density in $L^1$ and $(L^1)^*=L^\infty$ give the claimed bound
		for every lower derivative. Thus $\beta\in W_c^{4,\infty}(\R^3)$.
		
		If $\widetilde\beta$ is any compactly supported potential for
		$Z$, taking the trace gives $\Delta^2\widetilde\beta=q(Z)$.
		Moving $\Delta^2$ to the fundamental solution as in
		\eqref{tk:potential-support} gives
		$\widetilde\beta=\Phi_{\mathrm{bi}}*q(Z)=\beta$.
		For smooth $Z$ the convolution is smooth, since all derivatives
		can be placed on $q(Z)$.
		
		\medskip
		\noindent\proofheading{Step 4.}
		To show that the polynomial in each cavity is constant, choose
		a ball $B_{\rm out}$ containing $\overline\Omega$ and $\operatorname{supp}\beta$
		in its interior. The compact support of $\beta$ in $B_{\rm out}$
		allows us to apply the local factorization~\eqref{tk:bg-equations}
		on this ball.
		
		For $f\in C_c^\infty(B_{\rm out}\setminus\overline\Omega;\R^3)$ solve
		$\mathscr P u=f$ in $B_{\rm out}$ with zero boundary values, where
		$\mathscr P=\Delta I_3+\gamma\nabla\Div$. The operator
		$-\mathscr P$ is coercive, and $u$ is an equilibrium in $\Omega$.
		Let $v$ be a polynomial equilibrium on $\R^3$ and write $h_u,h_v$
		for their traces on $\partial\Omega$. Each term of
		$\mathscr R(\beta,v)$ contains at most three derivatives of $\beta$,
		so $\mathscr R(\beta,v)\in H_0^1(B_{\rm out};\R^3)$. Symmetry of the
		weak form on this space and \eqref{tk:bg-equations} give
		\begin{equation}\label{tk:source-pairing}
			\begin{aligned}
				\int_{B_{\rm out}}\mathscr R(\beta,v)\cdot f\,\mathrm dx
				&=\langle\mathscr P u,\mathscr R(\beta,v)\rangle\\
				&=\langle\mathscr P\mathscr R(\beta,v),u\rangle\\
				&=\langle\Div(Z\varepsilon(v)),u\rangle\\
				&=-\langle D[Z]h_v,h_u\rangle .
			\end{aligned}
		\end{equation}
		Indeed, the restrictions of $u,v$ to $\Omega$ solve the homogeneous
		system there, so uniqueness identifies them with the equilibria for
		$h_u,h_v$. Since $Z$ vanishes outside $\Omega$, the last pairing
		reduces to the integral over $\Omega$ and equals the negative
		of~\eqref{tn:derivative}.
		For $D[Z]=0$, varying $f$ gives $\mathscr R(\beta,v)=0$ throughout
		the open exterior, since $\beta$ is locally polynomial there and
		vanishes outside $B_{\rm out}$.
		
		Fix $y\in\R^3\setminus\overline\Omega$ and put $z=x-y$.
		To isolate $\nabla\beta(y)$ in~\eqref{tk:product}, we use a
		homogeneous cubic equilibrium in Papkovich--Neuber form. Set
		\[
		\begin{aligned}
			h(z)&=\frac12z_3(z_1^2+z_2^2)-\frac13z_3^3,\\
			v(x)&=(1+\gamma)e_3h(z)-\frac{\gamma}{2}\nabla(z_3h(z)).
		\end{aligned}
		\]
		Since $\Delta h=0$ and $\Delta(z_3h)=2\partial_3h$, we have
		\[
		\begin{aligned}
			\Div v&=\partial_3h=\frac12(z_1^2+z_2^2)-z_3^2,\\
			\Delta v&=-\gamma\nabla\partial_3h .
		\end{aligned}
		\]
		Thus $\mathscr P v=0$ and $\nabla^2\Div v=M_*:=\operatorname{diag}(1,1,-2)$.
		Both $\nabla v(y)$ and $\nabla^2v(y)$ vanish by homogeneity.
		Thus only the term~\eqref{tk:gradient-term} with one derivative
		of $\beta$ survives at $y$, giving
		\begin{equation}\label{tk:gradient-test}
			0=\mathscr R(\beta,v)(y)
			=-\frac{2\gamma^2}{1+\gamma}M_*\nabla\beta(y).
		\end{equation}
		Since $\gamma>0$ and $\det M_*=-2$, \eqref{tk:gradient-test} gives
		$\nabla\beta(y)=0$ in every component of the open exterior.
		
		For each boundary point choose a ball about it disjoint from
		$L_Z$. The ball meets the open exterior because $\partial\Omega$
		is smooth. On the ball $\beta$ is a polynomial whose gradient
		vanishes on a nonempty open set, hence on the entire ball.
		Thus $\operatorname{supp}\nabla\beta$ is a compact subset of
		$\Omega$. This proves necessity in \eqref{tk:kernel}.
		
		Equation~\eqref{tk:convolution} and Lemma~\ref{lem:trace-free}
		give \eqref{tk:structure}. For $0\ne\xi\in\R^3$ the reflection
		$\mathsf R_\xi=J(\xi)/|\xi|^2$ gives
		\[
		|\xi|^{-4}B(\xi)E=2\mathsf R_\xi E\mathsf R_\xi-(\tr E)I_3 .
		\]
		This operator acts by $-1$ on $\R I_3$. On the five-dimensional
		space of trace-free strains it is twice the orthogonal map
		$E\mapsto\mathsf R_\xi E\mathsf R_\xi$. Thus
		\begin{equation}\label{tk:hs}
			\big\||\xi|^{-4}B(\xi)\big\|_{\mathrm{HS}}^2=1+5\cdot4=21 .
		\end{equation}
		Taking the squared Hilbert--Schmidt norm in \eqref{tk:multiplier}
		therefore gives
		$\|\widehat Z(\xi)\|_{\mathrm{HS}}^2=21|\widehat{q(Z)}(\xi)|^2$.
		Integration against $(1+|\xi|^2)^s\,\mathrm d\xi$ proves
		\eqref{tk:norm-identity} whenever either norm is finite.
	\end{proof}
	
	\begin{example}
		Let $\Omega=\{x\in\R^3:1<|x|<4\}$ and take
		$\chi\in C_c^\infty(\R^3)$ equal to one on $\{|x|\le2\}$ and zero
		on $\{|x|\ge3\}$. Both $B(\partial)\chi$ and $B(\partial)(x_1\chi)$
		are supported in $\{2\le|x|\le3\}$. The first potential is constant
		in the cavity, so $\operatorname{supp}\nabla\chi\Subset\Omega$.
		By~\eqref{tk:kernel}, $D\Lambda_{C_0}[B(\partial)\chi]=0$.
		For the second field, take the cubic centered at $y=0$
		from Step~4 and $f=e_1\eta$, where $\eta\in C_c^\infty(B_1(0))$
		has integral one. In the cavity $\beta=x_1$, so
		\eqref{tk:gradient-term} gives
		$\mathscr R(\beta,v)=-2\gamma^2 e_1/(1+\gamma)$ throughout the
		support of $f$. Thus \eqref{tk:source-pairing} gives the nonzero
		pairing $2\gamma^2/(1+\gamma)$.
	\end{example}
	
	\subsection{Transport by congruence and the pointwise identity}\label{ex:transport}
	
	Let $C_A\in\Psi$ be as in \eqref{gen:exceptional-family}, with
	$A=P^{1/2}$. Under $x=Ay$ we transport the symbol $B$ and the
	trace $q$ by the congruence $\mathcal T_A$ of
	Section~\ref{sec:generic}. Define
	\begin{equation}\label{ex:symbol}
		B_A(k)=\mathcal T_A B(A^{\mathsf T}k),\qquad
		q_A=q\circ\mathcal T_A^{-1}.
	\end{equation}
	As for $B(\partial)$, replacing each $k_j$ by $\partial_j$ in
	$B_A(k)$ defines $B_A(\partial)$. Write
	$P:\nabla^2=\sum_{i,j}P_{ij}\partial_i\partial_j$.
	By~\eqref{tk:symbol-trace}, $q_A(B_A(k))=(k\cdot Pk)^2$.
	The isotropic strain $I_3$ transforms to $P^{-1}$, the strain
	used in the sign argument of Section~\ref{ep:data}.
	
	\begin{corollary}
		\label{ex:kernel}
		For $Z\in X_K$, the identity $D\Lambda_{C_A}[Z]=0$ holds
		if and only if there is a real potential
		$\beta_A\in W_c^{4,\infty}(\R^3;\R)$ such that
		\begin{equation}\label{ex:potential}
			Z=B_A(\partial)\beta_A\quad\text{on }\R^3,\qquad
			\operatorname{supp}\nabla\beta_A\Subset\Omega .
		\end{equation}
		The compactly supported potential is unique and is supported in
		$\operatorname{hull}(\operatorname{supp}Z)$. On the kernel one has
		\begin{equation}\label{ex:weighted}
			\begin{aligned}
				q_A(Z)&=(P:\nabla^2)^2\beta_A,\\
				\|\mathcal T_A^{-1}Z\|_{H^s}&=\sqrt{21}\,\|q_A(Z)\|_{H^s}
			\end{aligned}
		\end{equation}
		for each real $s$ whenever either norm is finite, with the whole-space
		norms of Theorem~\ref{thm:trace-kernel}.
		Every kernel element also satisfies the pointwise identity
		\begin{equation}\label{ex:pointwise}
			Z(P^{-1})=-q_A(Z)P\qquad\text{almost everywhere}.
		\end{equation}
	\end{corollary}
	
	\begin{proof}
		To transport the boundary form, set $\Omega'=A^{-1}\Omega$ and
		$\widetilde Z(y)=\mathcal T_A^{-1}(Z(Ay))$. Then
		$\operatorname{supp}\widetilde Z\subset A^{-1}K\Subset\Omega'$.
		We indicate the domain of each boundary map by a superscript. The map
		$(U_A f)(x)=A^{-\mathsf T}f(A^{-1}x)$ is an isomorphism from
		$H^{1/2}(\partial\Omega';\R^3)$ onto $H^{1/2}(\partial\Omega;\R^3)$.
		For a uniformly positive definite stiffness field $\widetilde C$ on $\Omega'$ put
		$C(x)=\mathcal T_A\widetilde C(A^{-1}x)$. The strain transformation \eqref{cl:strain-change}, the
		change of variables with $\det A=1$, and the weak boundary
		identity \eqref{tn:dn} give
		\begin{equation}\label{ex:pairing}
			\langle\Lambda_C^\Omega U_A f,U_A g\rangle
			=\langle\Lambda_{\widetilde C}^{\Omega'} f,g\rangle .
		\end{equation}
		Let $C_{\mathrm{iso}}$ have the moduli $\lambda',\mu'$ from
		\eqref{gen:exceptional-family}. Substitute
		$\widetilde C=C_{\mathrm{iso}}+t\widetilde Z$ in \eqref{ex:pairing}
		and differentiate at $t=0$. Since $U_A$ is onto,
		\[
		D\Lambda_{C_A}^{\Omega}[Z]=0
		\quad\Longleftrightarrow\quad
		D\Lambda_{C_{\mathrm{iso}}}^{\Omega'}[\widetilde Z]=0 .
		\]
		
		For a kernel element, Lemma~\ref{lem:trace-free} on $\Omega'$
		gives $\widetilde Z(y)I_3=-q(\widetilde Z(y))I_3$ almost everywhere.
		Since $A^{\mathsf T}P^{-1}A=I_3$ and $AA^{\mathsf T}=P$, we obtain
		\[
		\begin{aligned}
			Z(Ay)(P^{-1})&=A\big(\widetilde Z(y) I_3\big)A^{\mathsf T}\\
			&=-q(\widetilde Z(y))P=-q_A(Z(Ay))P .
		\end{aligned}
		\]
		
		Theorem~\ref{thm:trace-kernel} on $\Omega'$ identifies the
		isotropic kernel condition with
		$\widetilde Z=B(\partial_y)\beta$, where
		$\beta\in W_c^{4,\infty}(\R^3)$ and
		$\operatorname{supp}\nabla\beta\Subset\Omega'$. Define
		$\beta_A(x)=\beta(A^{-1}x)$. Under $x=Ay$ derivatives transform
		by $\nabla_y=A^{\mathsf T}\nabla_x$. Hence \eqref{ex:symbol} gives
		\[
		\begin{aligned}
			B_A(\partial_x)\beta_A(x)
			&=\mathcal T_A\big((B(\partial_y)\beta)(A^{-1}x)\big),\\
			\nabla_x\beta_A(x)&=A^{-\mathsf T}(\nabla_y\beta)(A^{-1}x).
		\end{aligned}
		\]
		In particular $\operatorname{supp}\nabla\beta_A
		=A(\operatorname{supp}\nabla\beta)$. The substitution is
		invertible on $W_c^{4,\infty}$, so it proves \eqref{ex:potential}
		in both directions and preserves uniqueness. Since $A$ maps
		unbounded complementary components onto one another and
		$A(\operatorname{supp}\widetilde Z)=\operatorname{supp}Z$, we have
		\[
		\operatorname{supp}\beta_A
		\subset A\big(\operatorname{hull}(\operatorname{supp}\widetilde Z)\big)
		=\operatorname{hull}(\operatorname{supp}Z).
		\]
		
		Applying $q_A$ gives $q_A(Z)=(P:\nabla^2)^2\beta_A$ by
		\eqref{ex:symbol}. Taking Fourier transforms in the original
		coordinates and putting $\zeta=A^{\mathsf T}\xi$ gives
		\[
		\widehat{\mathcal T_A^{-1}Z}(\xi)
		=B(\zeta)\widehat{\beta_A}(\xi)
		=|\zeta|^{-4}B(\zeta)\widehat{q_A(Z)}(\xi)\qquad(\xi\ne0).
		\]
		The same multiplier norm \eqref{tk:hs} applies at $\zeta$, while
		the weight remains $(1+|\xi|^2)^s$. Integration yields
		\eqref{ex:weighted} whenever either norm is finite. In particular,
		$q_A(Z)=0$ forces $Z=0$ on the kernel.
	\end{proof}
	
	We record the moment conditions used in Section~\ref{sec:threshold}
	to estimate $m_{\mathrm{ker}}$. For every $Z\in X_K\cap\ker D$
	and every polynomial $p$ of degree at most three,
	\begin{equation}\label{ex:moments}
		\int_{\R^3}p(x)Z(x)\,\mathrm dx=0.
	\end{equation}
	For $C_0=C_A\in\Psi$, write $Z=B_A(\partial)\beta_A$.
	Since $\beta_A$ has compact support, integration by parts transfers
	all four derivatives to $p$, where they vanish.
	Consequently $\widehat Z(\xi)=O(|\xi|^4)$ near zero. Outside $\Psi$
	these conclusions follow from injectivity in Theorem~\ref{thm:generic}.
	
	The pointwise identity~\eqref{ex:pointwise} explains why both
	media may vary in Theorem~\ref{thm:threshold}. Fix $C_0=C_A\in\Psi$.
	Let $h$ be the trace of $x\mapsto P^{-1}x$, put
	$g_0=h/\|h\|_{\mathcal F}$ and write
	$u_0=u_{C_0,g_0}=P^{-1}x/\|h\|_{\mathcal F}$. For $S\in X_K$ define
	\[
	v_S=\left.\frac{\mathrm d}{\mathrm dt}u_{C_0+tS,g_0}\right|_{t=0},
	\qquad \|v\|_0=b_{C_0}(v,v)^{1/2}\quad(v\in H_0^1).
	\]
	This is a norm by Korn's inequality. For $C=C_0+S$ uniformly
	positive definite put $w=u_{C,g_0}-u_0$. Differentiating and
	subtracting the weak equations, respectively, gives
	\[
	b_{C_0}(v_S,\varphi)=-b_S(u_0,\varphi)=b_C(w,\varphi)
	\qquad(\varphi\in H_0^1).
	\]
	Since $b_C(u_0+w,w)=0$, expansion of the energy yields
	\[
	W_C(g_0)-W_{C_0}(g_0)=D_{g_0}[S]-b_C(w,w),\qquad
	D_{g_0}[S]=\frac{\int_K (S(P^{-1})):P^{-1}\,\mathrm dx}{\|h\|_{\mathcal F}^2}.
	\]
	
	For $0\ne Z\in X_K\cap\ker D$, equations~\eqref{ex:pointwise}
	and~\eqref{ex:weighted} give
	\[
	\mathscr L_{C_0}v_Z
	=\Div(Z\varepsilon(u_0))
	=-\frac{P\nabla q_A(Z)}{\|h\|_{\mathcal F}}\ne0 .
	\]
	Indeed, if this distribution vanished, $q_A(Z)$ would be constant
	on the connected domain $\Omega$ and hence zero by its compact
	interior support. Taking $s=0$ in~\eqref{ex:weighted} would give
	$Z=0$. For $S=tZ$ with $t\ne0$ we have $v_S=tv_Z\ne0$, hence
	$w\ne0$ whenever $C_0+tZ$ is uniformly positive definite.
	Since $D_{g_0}[Z]=0$, the energy identity gives
	\[
	W_{C_0+tZ}(g_0)<W_{C_0}(g_0),\qquad
	\left.\frac{\mathrm d^2}{\mathrm dt^2}W_{C_0+tZ}(g_0)\right|_{t=0}
	=-2\|v_Z\|_0^2<0 .
	\]
	The derivative follows by inserting $w=tv_Z+O_{H_0^1}(t^2)$
	from Lemma~\ref{tn:two-point} into the energy identity.
	For the pair $C_0\pm tZ$ the two quadratic terms cancel.
	
	We now allow arbitrary admissible differences from this fixed
	reference. Assume $K$ contains a ball as in Section~\ref{intro:local}.
	For each finite $M\ge m_{\mathrm{all}}$ there exist a finite family
	$\mathcal H$ of normalized real boundary displacements containing $g_0$ and constants
	$c,\delta>0$ such that every admissible $S$ with $\|S\|_X<\delta$
	satisfies
	\begin{equation}\label{ex:one-sided}
		D_{g_0}[S]\le0\quad\Longrightarrow\quad
		\max_{g\in\mathcal H}|W_{C_0+S}(g)-W_{C_0}(g)|\ge c\|S\|_X^2 .
	\end{equation}
	The sign condition concerns only the spatial average displayed
	above. The family $\mathcal H$ and the constants are chosen before $S$.
	
	To prove~\eqref{ex:one-sided}, take $\|S\|_X\le c_0/2$.
	Then $b_C(v,v)\le(3/2)\|v\|_0^2$ on $H_0^1$. Testing with
	$\varphi=v_S$ and applying Cauchy--Schwarz gives
	\[
	\|v_S\|_0^4=|b_C(w,v_S)|^2
	\le \frac32 b_C(w,w)\|v_S\|_0^2,\qquad
	b_C(w,w)\ge\frac23\|v_S\|_0^2 .
	\]
	The last bound also holds for $v_S=0$.
	The set $\mathcal Z_M$ of unit admissible differences
	in~\eqref{fw:directions} is compact in $X$ by
	Section~\ref{fw:geometry-sec}.
	At each such $Z$, either $v_Z\ne0$
	or $D_g[Z]\ne0$ for some normalized real boundary displacement $g$. Indeed, if every
	$D_g[Z]$ vanishes, polarization gives $D[Z]=0$, so $v_Z\ne0$.
	These maps are continuous by Lemma~\ref{tn:two-point}. A finite
	subcover of the corresponding nonvanishing sets, with $g_0$
	adjoined to the selected boundary displacements, therefore gives a finite family
	$\mathcal H$ and a positive minimum
	\[
	\eta=\min_{Z\in\mathcal Z_M}
	\max\big\{\|v_Z\|_0,\ \max_{g\in\mathcal H}|D_g[Z]|\big\}>0 .
	\]
	Choose $\delta=\min\{c_0/2,\eta/(2A_0)\}$ and write $S=tZ$ with
	$0<t=\|S\|_X<\delta$. If $\|v_Z\|_0\ge\eta$, the sign condition
	and the energy identity give $|W_{C_0+S}(g_0)-W_{C_0}(g_0)|\ge 2\eta^2t^2/3$.
	Otherwise, by~\eqref{tn:remainder}, some $g\in\mathcal H$ satisfies
	$|W_{C_0+S}(g)-W_{C_0}(g)|\ge\eta t-A_0t^2\ge\eta t/2$. Thus we may take
	$c=\min\{2\eta^2/3,\eta/(2\delta)\}$.
	
	For $M\ge m_{\mathrm{ker}}$, choose a minimizer $Z$ for $m_{\mathrm{ker}}$ with $\|Z\|_X=1$
	as in Proposition~\ref{fw:geometry}. Then $D_{g_0}[tZ]=0$ and
	\[
	\|\Lambda_{C_0+tZ}-\Lambda_{C_0}\|_{\mathrm{op}}\le A_0t^2
	\qquad (|t|\le c_0/2)
	\]
	by~\eqref{tn:remainder}. Thus the exponent two in~\eqref{ex:one-sided}
	is optimal also for the full boundary map.
	
	\section[Admissible directions and stability thresholds]{Admissible directions and stability thresholds}\label{sec:threshold}
	
	We return to compact sets $K\Subset\Omega$ containing a ball.
	The classification~\eqref{main:exceptional} determines when
	$m_{\mathrm{ker}}$ is finite. We estimate this threshold in terms
	of $K$ and $\alpha$, then compare it with the thresholds of
	individual families of boundary displacements. For a ball and $\alpha=1$,
	we exhibit a family of affine displacements that attains the minimum
	number of measurements on an interval of $M$.
	
	\subsection{The geometry of admissible differences}\label{fw:geometry-sec}
	
	To separate the size of a nonzero admissible difference from its
	direction, define for finite $M$
	\begin{equation}\label{fw:directions}
		\mathcal Z_M=\{Z\in X_K\cap C^{0,\alpha}(\Omega;\mathcal E):
		\|Z\|_X=1,\ [Z]_\alpha\le M-1\}.
	\end{equation}
	For every nonzero admissible difference $S$, we have
	$S/\|S\|_X\in\mathcal Z_M$. Conversely, if $Z\in\mathcal Z_M$,
	then $(C_0+tZ,C_0)$ is admissible for every $0<t<c_0/2$ and
	has normalized difference $Z$.
	
	For $Z\in X_K\cap C^{0,\alpha}(\Omega;\mathcal E)$ the zero
	extension preserves the H\"older seminorm,
	\begin{equation}\label{tn:zero-extension}
		[Z]_{\alpha,\R^3}=[Z]_{\alpha,\Omega}=[Z]_\alpha .
	\end{equation}
	Indeed, if $x\in K$ and $y\notin\Omega$, the segment from $x$ to
	$y$ contains a point $z\in\Omega\setminus K$ since $K\Subset\Omega$.
	The continuous representative vanishes at $z$, so
	\[
	\|Z(x)-Z(y)\|_{\mathcal L(V)}
	\le [Z]_\alpha |x-z|^\alpha\le [Z]_\alpha |x-y|^\alpha .
	\]
	
	The set $\mathcal Z_M$ is compact in $X$. By~\eqref{tn:zero-extension}
	the zero extensions are uniformly bounded and equicontinuous
	on $\overline\Omega$. Arzel\`a--Ascoli gives a uniformly convergent
	subsequence of any sequence in $\mathcal Z_M$. Its limit has norm
	one, vanishes off $K$ and satisfies the seminorm bound, since each
	H\"older quotient passes to the limit.
	
	Consequently, if $Y$ is a closed linear subspace of $X_K$ and
	\[
	b=\inf\{\mathcal R_\alpha(Z):0\ne Z\in Y\cap
	C^{0,\alpha}(\Omega;\mathcal E)\}<\infty,
	\]
	then a unit field in $Y$ attains $b$. Indeed, a normalized
	minimizing sequence eventually lies in the compact set
	$Y\cap\mathcal Z_{b+1}$. At a subsequential limit the seminorm
	is at most $b-1$ by lower semicontinuity. Taking $Y=X_K$ or
	the kernel in $X_K$ of either $D$ or $D\mathscr M_{\mathcal H}(C_0)$
	covers the three thresholds. Both derivatives are bounded by
	Lemma~\ref{tn:two-point}.
	
	For $M>m_{\mathrm{all}}$, the sum of two admissible differences
	can fall outside the admissible class. To see this, choose $Z_0$
	with $\mathcal R_\alpha(Z_0)<M$. For each
	$W\in C_c^\infty(\operatorname{int}K;\mathcal E)$, both $Z_0$ and
	$Z_0+\epsilon W$ are admissible differences for sufficiently small
	$\epsilon\ne0$. Homogeneity and closure under addition would then
	give a linear space containing every such $W$. Its compact unit sphere
	$\mathcal Z_M$ would force this space to be finite dimensional,
	a contradiction.
	
	For $C_0=C_A\in\Psi$, Corollary~\ref{ex:kernel} gives the equivalent
	variational formula
	\[
	m_{\mathrm{ker}}=\inf_\beta
	\frac{\|B_A(\partial)\beta\|_{C^{0,\alpha}}}{\|B_A(\partial)\beta\|_X}.
	\]
	The infimum runs over $\beta\in W_c^{4,\infty}(\R^3;\R)$ with
	$\operatorname{supp}\nabla\beta\Subset\Omega$ and
	$0\ne B_A(\partial)\beta\in X_K\cap C^{0,\alpha}(\Omega;\mathcal E)$.
	The support constraint in $K$ applies to $B_A(\partial)\beta$.
	The example in Section~\ref{tk:representation} exhibits a kernel
	field whose potential extends into a cavity outside $K$.
	
	To estimate both thresholds, define the distance to the complement
	of $K$ and the inradius of $K$ by
	\begin{equation}\label{fw:inradius}
		d_K(x)=\operatorname{dist}(x,\R^3\setminus K),\qquad
		r_K=\max_{x\in K}d_K(x)>0 .
	\end{equation}
	Choose $x_K$ with $d_K(x_K)=r_K$. Then
	\[
	\overline{B_{r_K}(x_K)}\subset K,\qquad
	B_{\rm in}:=B_{r_K/2}(x_K)\Subset\operatorname{int}K.
	\]
	The inscribed ball of radius $r_K$ fixes the scale in the estimates below.
	We use the smaller ball for the construction in Section~\ref{cl:invisible}
	and the translates in Section~\ref{qt:instability}. In
	Theorem~\ref{thm:threshold} we choose $U$ to meet the set where
	the prescribed direction is nonzero.
	
	We use the same potential here and in Section~\ref{qt:instability}.
	Fix a nonzero real $\varphi\in C_c^\infty(B_1)$, where $B_1=B_1(0)$.
	The fourth derivatives of $\varphi$ span a space of dimension at most
	$\binom{6}{4}=15$. The Lipschitz seminorm is a norm on this space
	because its elements have compact support. Equivalence of norms
	therefore gives a constant $C_\varphi>0$, depending only on $\varphi$,
	such that
	\[
	[f]_{1,\R^3}\le C_\varphi\|f\|_\infty
	\qquad\bigl(f\in\operatorname{span}_{\R}
	\{\partial^\nu\varphi:|\nu|=4\}\bigr).
	\]
	
	\begin{proposition}\label{fw:geometry}
		\leavevmode
		\begin{enumerate}
			\item
			For any compact $K\Subset\Omega$ containing a ball,
			$m_{\mathrm{all}}=1+r_K^{-\alpha}$.
			If $C_0\in\Psi$, the infimum defining $m_{\mathrm{ker}}$
			is attained and
			\[
			m_{\mathrm{all}}\le m_{\mathrm{ker}}
			\le 1+2^{1-\alpha}C_\varphi^\alpha r_K^{-\alpha}.
			\]
			The same bound holds for all $C_A\in\Psi$, regardless of the
			condition number of $A$.
			
			\item
			Let $K=\overline{B_R(x_c)}$ and $C_0=C_A\in\Psi$.
			Define
			\[
			\kappa_\alpha(A)=\min_\beta
			\frac{[B_A(\partial)\beta]_{\alpha,\R^3}}
			{\|B_A(\partial)\beta\|_\infty},
			\]
			where the minimum is over real potentials
			$\beta\in W_c^{4,\infty}(\R^3)$ supported in $\overline{B_1(0)}$
			with $0\ne B_A(\partial)\beta\in C^{0,\alpha}(\R^3;\mathcal E)$.
			Then
			\[
			m_{\mathrm{ker}}=1+\kappa_\alpha(A)R^{-\alpha},
			\qquad \kappa_\alpha(A)>\left(\frac32\right)^\alpha .
			\]
			For isotropic backgrounds, $\kappa_\alpha(I_3)$ is independent
			of the Lam\'e parameters.
		\end{enumerate}
	\end{proposition}
	
	\begin{proof}
		By homogeneity, normalize $\|Z\|_X=1$ in~\eqref{fw:thresholds},
		so that $\mathcal R_\alpha(Z)=1+[Z]_\alpha$. For $x\in\R^3$ and
		$y\notin K$, \eqref{tn:zero-extension} gives
		$\|Z(x)\|_{\mathcal L(V)}\le[Z]_\alpha|x-y|^\alpha$.
		Taking the infimum over $y$ yields
		\begin{equation}\label{fw:decay}
			\|Z(x)\|_{\mathcal L(V)}\le [Z]_\alpha d_K(x)^\alpha
			\qquad(x\in\R^3).
		\end{equation}
		In particular $[Z]_\alpha\ge r_K^{-\alpha}$. To attain this
		lower bound, take
		\[
		Z(x)=\left(\frac{d_K(x)}{r_K}\right)^\alpha T,\qquad
		T\in\mathcal E,\quad\|T\|_{\mathcal L(V)}=1 .
		\]
		Its norm is one at $x_K$, and $[Z]_\alpha\le r_K^{-\alpha}$
		since $d_K$ is $1$-Lipschitz and
		$|u^\alpha-v^\alpha|\le |u-v|^\alpha$ for $u,v\ge0$.
		This proves the formula for $m_{\mathrm{all}}$. Restricting
		the infimum to $\ker D$ gives $m_{\mathrm{ker}}\ge m_{\mathrm{all}}$.
		
		For $C_0=C_A\in\Psi$ set $Z_A=B_A(\partial)\varphi$.
		By~\eqref{ex:symbol} and homogeneity of degree four,
		\[
		q_A(\widehat Z_A(\xi))=(\xi\cdot P\xi)^2\widehat\varphi(\xi)
		\qquad(\xi\in\R^3).
		\]
		Since $P>0$, the identity $Z_A=0$ would force $\widehat\varphi$
		to vanish off the origin and hence everywhere by continuity.
		Thus $Z_A\ne0$, and we may normalize it by setting
		\[
		G_A=\frac{Z_A}{\|Z_A\|_\infty}\in C_c^\infty(B_1;\mathcal E).
		\]
		For each unit strain $E\in V$, the function $p_E=(G_A E):E$ is a
		linear combination of the fourth derivatives of $\varphi$.
		Hence $[p_E]_{1,\R^3}\le C_\varphi\|p_E\|_\infty\le C_\varphi$.
		Self-adjointness gives, for $x,y\in\R^3$,
		\[
		\|G_A(x)-G_A(y)\|_{\mathcal L(V)}
		=\sup_{|E|=1}|p_E(x)-p_E(y)|
		\le\min\{2,C_\varphi|x-y|\}.
		\]
		Since $\min\{2,t\}\le 2^{1-\alpha}t^\alpha$ for $t\ge0$, it follows that
		\[
		[G_A]_{1,\R^3}\le C_\varphi,\qquad
		[G_A]_{\alpha,\R^3}\le 2^{1-\alpha}C_\varphi^\alpha .
		\]
		
		For any ball $B_r(z)\subset K$, homogeneity gives
		\[
		\beta(x)=\frac{r^4}{\|Z_A\|_\infty}
		\varphi\left(\frac{x-z}{r}\right),\qquad
		B_A(\partial)\beta(x)=G_A\left(\frac{x-z}{r}\right).
		\]
		Since $\beta$ is compactly supported in $B_r(z)$, Corollary~\ref{ex:kernel}
		places this unit field in $X_K\cap\ker D$. Taking $z=x_K$ and
		$r=r_K$ gives, by~\eqref{tn:zero-extension},
		\[
		m_{\mathrm{ker}}\le\mathcal R_\alpha(B_A(\partial)\beta)
		=1+r_K^{-\alpha}[G_A]_{\alpha,\R^3}
		\le 1+2^{1-\alpha}C_\varphi^\alpha r_K^{-\alpha}.
		\]
		
		The preceding compactness argument with $Y=X_K\cap\ker D$
		now gives a unit minimizer for $m_{\mathrm{ker}}$.
		
		Suppose $K=\overline{B_R(x_c)}$ and $m_{\mathrm{ker}}<\infty$.
		Take $Z_0\in X_K\cap C^{0,\alpha}(\Omega;\mathcal E)$ with
		$D[Z_0]=0$ and $\|Z_0\|_X=1$. Extend $Z_0$ by zero and set
		$Z(y)=Z_0(x_c+Ry)$. By~\eqref{tn:zero-extension},
		\[
		\|Z\|_{L^\infty(\R^3)}=\|Z_0\|_X=1,\qquad
		[Z]_{\alpha,\R^3}=R^\alpha[Z_0]_\alpha .
		\]
		For every polynomial $p$ of degree at most three,
		\eqref{ex:moments} gives
		\[
		\int_{B_1}p(y)Z(y)\,\mathrm dy
		=R^{-3}\int_K p\big((x-x_c)/R\big)Z_0(x)\,\mathrm dx=0 .
		\]
		In the rescaled coordinates we take norms and seminorms on
		$\R^3$. Write a maximum point of $\|Z(\cdot)\|_{\mathcal L(V)}$
		as $x_0=ae$ with $a\ge0$, $|e|=1$, and put
		$s=[Z]_\alpha^{-1/\alpha}$. Since $Z$ vanishes on $\partial B_1$,
		$1\le[Z]_\alpha(1-a)^\alpha$, so $a+s\le1$.
		Take the weight $w(y)=(1-|y|^2)(1+e\cdot y)$ and write
		$\mathbb E_w f=\int_{B_1}wf\,\mathrm dy/\int_{B_1}w\,\mathrm dy$
		for the weighted average of $f$. Since $w$ has degree three,
		$\mathbb E_w Z=0$ by~\eqref{ex:moments}. Radial integration gives
		\[
		\int_{B_1}w\,\mathrm dy=4\pi\int_0^1(r^2-r^4)\,\mathrm dr=\frac{8\pi}{15},
		\qquad
		\mathbb E_w|y|^2=\frac{\int_0^1(r^4-r^6)\,\mathrm dr}
		{\int_0^1(r^2-r^4)\,\mathrm dr}=\frac37 .
		\]
		Only the radial part $1-|y|^2$ of $w$ contributes to the second
		moment, since the remaining term is odd. By rotational invariance,
		\[
		\mathbb E_w(y\otimes y)
		=\frac{\mathbb E_w|y|^2}{3}I_3=\frac17 I_3.
		\]
		In the first moment only the term $(1-|y|^2)(e\cdot y)$ contributes.
		Thus $\mathbb E_w y=\mathbb E_w(y\otimes y)e=e/7$.
		The squared distance to $x_0$ is nonconstant on the support of $w$.
		Strict concavity of $t^{\alpha/2}$ gives
		\[
		\begin{aligned}
			1&=\|Z(x_0)-\mathbb E_w Z\|_{\mathcal L(V)}
			\le [Z]_\alpha\mathbb E_w |x_0-y|^\alpha\\
			&<[Z]_\alpha\big(\mathbb E_w |x_0-y|^2\big)^{\alpha/2}
			=[Z]_\alpha(a^2-2a/7+3/7)^{\alpha/2}.
		\end{aligned}
		\]
		Maximizing the quadratic over $0\le a\le1-s$ gives
		\[
		s^2<a^2-\frac{2a}{7}+\frac37
		\le\max\left\{\frac37,\ s^2+\frac{8-12s}{7}\right\}.
		\]
		Thus either $s^2<3/7<4/9$ or $12s<8$. In both cases $s<2/3$.
		Applying this strict bound to a minimizer and undoing the scaling
		proves the claim.
		
		Let $C_0=C_A\in\Psi$ and $K=\overline{B_R(x_c)}\Subset\Omega$.
		For $Z\in X_K\cap\ker D$, Corollary~\ref{ex:kernel} places its
		potential in $K$, since $\operatorname{hull}(\operatorname{supp}Z)
		\subset K$. Conversely, every potential supported in $K$ satisfies
		the gradient support condition.
		Under the substitution $\beta(x)=R^4\psi((x-x_c)/R)$ the
		quotient on $B_R(x_c)$ becomes
		$1+R^{-\alpha}[Z]_{\alpha,\R^3}/\|Z\|_\infty$ with
		$Z=B_A(\partial)\psi$ on the unit ball. A minimizer for
		$m_{\mathrm{ker}}$ therefore gives a minimizer for
		$\kappa_\alpha(A)$. For $A=I_3$, the symbol~\eqref{tk:symbol}
		is independent of the Lam\'e parameters.
	\end{proof}
	\subsection{Stability from finitely many boundary energy measurements}\label{fw:below}
	
	Fix $M\ge m_{\mathrm{all}}$ and a finite family $\mathcal H$ as in Section~\ref{intro:local}.
	The compact set $\mathcal Z_M$ in~\eqref{fw:directions} is nonempty.
	We compare the optimal lower bounds for the linearized measurement
	map and the full linearized boundary map on this set,
	\begin{equation}\label{fw:gamma}
		\begin{aligned}
			\gamma_{\mathcal H}(M)&=\min_{Z\in\mathcal Z_M}\max_{h\in\mathcal H}|D_h[Z]|,\\
			\gamma_{\mathrm{full}}(C_0,M)&=\min_{Z\in\mathcal Z_M}\|D[Z]\|_{\mathrm{op}}.
		\end{aligned}
	\end{equation}
	Both minima are attained by continuity. For $0<\delta\le c_0/2$
	define the optimal lower bound for the nonlinear measurements by
	\[
	\gamma_{\mathcal H}^{\mathrm{nl}}(M,\delta)
	=\inf_{\substack{(C_1,C_2)\ \mathrm{admissible}\\
			C_1\ne C_2,\ d<\delta}}
	\frac{\max_{h\in\mathcal H}|W_{C_1}(h)-W_{C_2}(h)|}{\|C_1-C_2\|_X} .
	\]
	For a fixed difference $S$, the data may vary with the midpoint
	$(C_1+C_2)/2$. The infimum therefore ranges over pairs.
	
	\begin{proof}[Proof of Theorem~\ref{thm:list}\textup{(i)}]
		Since $C_c^\infty(\operatorname{int}K;\mathcal E)$ is infinite
		dimensional and $D\mathscr M_{\mathcal H}(C_0)$ has finite rank,
		the derivative annihilates a nonzero field in this space.
		Thus $m_{\mathcal H}<\infty$, and Section~\ref{fw:geometry-sec}
		gives a unit minimizer in the kernel. By~\eqref{fw:gamma},
		$\gamma_{\mathcal H}(M)>0$ exactly when $M<m_{\mathcal H}$.
		For any nonzero admissible difference, use $S/\|S\|_X\in\mathcal Z_M$
		and \eqref{fw:energy-remainder} to obtain
		\[
		\max_{h\in\mathcal H}|W_{C_1}(h)-W_{C_2}(h)|
		\ge (\gamma_{\mathcal H}(M)-A_0d)\|S\|_X .
		\]
		Taking the infimum over pairs with $d<\delta$ and $S\ne0$ gives
		the lower bound in
		\begin{equation}\label{fw:limit-constant}
			\gamma_{\mathcal H}(M)-A_0\delta
			\le\gamma_{\mathcal H}^{\mathrm{nl}}(M,\delta)
			\le\gamma_{\mathcal H}(M).
		\end{equation}
		The upper estimate follows by taking $(C_0+tZ,C_0)$ for a minimizing
		direction in \eqref{fw:gamma} and letting $t\downarrow0$.
		Thus $\gamma_{\mathcal H}^{\mathrm{nl}}(M,\delta)\to\gamma_{\mathcal H}(M)$
		as $\delta\downarrow0$. If $\gamma_{\mathcal H}(M)>0$, choosing
		$\delta$ sufficiently small gives \eqref{fw:dichotomy} for $\mathcal H$.
		If $\gamma_{\mathcal H}(M)=0$, the upper bound gives
		$\gamma_{\mathcal H}^{\mathrm{nl}}(M,\delta)=0$ for every
		$0<\delta\le c_0/2$. By monotonicity of the infimum, the
		ratio in its definition takes arbitrarily small values in every
		neighborhood of $C_0$. This applies in particular at $M=m_{\mathcal H}$.
	\end{proof}
	
	\begin{proof}[Proof of $\mathrm{(i)}\Rightarrow\mathrm{(ii)}\Rightarrow\mathrm{(iii)}$ in Theorem~\ref{thm:dichotomy} and of~\eqref{fw:sup-threshold}]
		For $Z\in\mathcal Z_M$, let $J:\mathcal F\to\mathcal F^*$ be the
		Riesz isometry for the chosen real Hilbert norm. The operator
		$J^{-1}D[Z]$ is self-adjoint by~\eqref{tn:derivative}. Hence
		\[
		\|D[Z]\|_{\mathrm{op}}=\|J^{-1}D[Z]\|
		=\sup_{\|h\|_{\mathcal F}=1}|\langle D[Z]h,h\rangle|
		=\sup_{\|h\|_{\mathcal F}=1}|D_h[Z]|.
		\]
		Fix $\epsilon>0$. For each unit $h$ set
		\[
		U_h=\{Z\in\mathcal Z_M:|D_h[Z]|>
		\gamma_{\mathrm{full}}(C_0,M)-\epsilon\}.
		\]
		The sets $U_h$ are relatively open by continuity and cover
		$\mathcal Z_M$ by the preceding supremum formula. Choose a finite
		subcover indexed by $\mathcal H$. Then
		\[
		\gamma_{\mathrm{full}}(C_0,M)-\epsilon
		\le\min_{Z\in\mathcal Z_M}\max_{h\in\mathcal H}|D_h[Z]|
		\le\gamma_{\mathrm{full}}(C_0,M).
		\]
		The upper bound holds for every finite family $\mathcal H$. Letting $\epsilon\downarrow0$ gives
		\begin{equation}\label{fw:sup-gamma}
			\sup_{\mathcal H\text{ finite}}\gamma_{\mathcal H}(M)
			=\gamma_{\mathrm{full}}(C_0,M).
		\end{equation}
		Compactness and attainment of every finite threshold give
		$\gamma_{\mathrm{full}}(C_0,M)>0$ exactly when $M<m_{\mathrm{ker}}$.
		For each such $M$, choose $\epsilon<\gamma_{\mathrm{full}}(C_0,M)$.
		The resulting family $\mathcal H$ gives Lipschitz stability and hence uniqueness.
		It satisfies $M<m_{\mathcal H}\le m_{\mathrm{ker}}$, where the
		second inequality follows from inclusion of the kernels.
		Letting $M$ increase to $m_{\mathrm{ker}}$ (possibly infinite)
		proves \eqref{fw:sup-threshold}. If $m_{\mathrm{ker}}=m_{\mathrm{all}}$,
		the formula follows directly from
		$m_{\mathrm{all}}\le m_{\mathcal H}\le m_{\mathrm{ker}}$.
	\end{proof}
	
	In Section~\ref{qt:section} we combine \eqref{fw:limit-constant}
	and~\eqref{fw:sup-gamma} to express the optimal local Lipschitz
	constant in terms of the full derivative.
	
	\subsection{A universal lower bound and the affine threshold on a ball}\label{fw:affine-sec}
	
	We first prove a lower bound of 21 scalar measurements for every
	$K$ under consideration. For a ball and Lipschitz differences, we
	construct 21 affine displacements that attain this bound on an
	interval of values of $M$.
	
	For $F\in V$ let $\widetilde h_F$ be the trace of $x\mapsto Fx$.
	For $F\ne0$ set $h_F=\widetilde h_F/\|\widetilde h_F\|_{\mathcal F}$.
	Fix a Frobenius-orthonormal basis $E_1,\ldots,E_6$
	of $V$ and set
	\[
	\mathcal H_{\mathrm{aff}}
	=\{h_{E_i}:1\le i\le6\}\ \cup\
	\{h_{E_i+E_j}:1\le i<j\le6\}.
	\]
	The six measurements for $h_{E_i}$ and the 15 for $h_{E_i+E_j}$
	determine all mixed pairings by polarization. For $1\le i<j\le6$,
	\[
	2\langle\Lambda_C\widetilde h_{E_i},\widetilde h_{E_j}\rangle
	= W_C(\widetilde h_{E_i+E_j})-W_C(\widetilde h_{E_i})-W_C(\widetilde h_{E_j}),
	\]
	where $W_C(\widetilde h_F)=\|\widetilde h_F\|_{\mathcal F}^2 W_C(h_F)$
	for $F\ne0$. These 21 scalar measurements determine the entire boundary
	form on affine displacements, since translations and infinitesimal
	rotations have zero strain.
	
	\begin{proposition}\label{fw:affine}
		For any $K$ as in Section~\ref{sec:intro} and $M\ge m_{\mathrm{all}}$,
		local uniqueness requires at least 21 scalar energy measurements.
		Every nonempty family $\mathcal H$ of fewer than 21 boundary displacements satisfies
		$m_{\mathcal H}=m_{\mathrm{all}}$.
		If $K=\overline{B_R(x_c)}$ and $\alpha=1$, then for every constant
		positive definite background
		\[
		m_{\mathcal H_{\mathrm{aff}}}=1+\frac{\sqrt2}{R}.
		\]
		For $M<m_{\mathcal H_{\mathrm{aff}}}$, the family
		$\mathcal H_{\mathrm{aff}}$ gives local Lipschitz stability.
		For $M\ge m_{\mathcal H_{\mathrm{aff}}}$, every neighborhood
		of $C_0$ contains distinct admissible media with identical
		measurements for $\mathcal H_{\mathrm{aff}}$.
		In particular $m_{\mathrm u}(M)=m_{\mathrm{Lip}}(M)=21$ for
		$1+1/R\le M<1+\sqrt2/R$.
	\end{proposition}
	
	\begin{proof}
		\proofheading{Step 1.}
		Let $d_0\ge1$ and suppose a real $d_0$-dimensional subspace of
		$X_K$ satisfies \eqref{tn:relative} for every element. Radial
		projection gives an odd homeomorphism between its $X$-unit sphere
		and the Euclidean unit sphere $S^{d_0-1}\subset\R^{d_0}$. Fix a
		family $\mathcal H$ of $m$ boundary displacements. For all sufficiently
		small $\rho>0$, the map $Z\mapsto\mathscr M_{\mathcal H}(C_0+\rho Z)$
		from the $X$-unit sphere to $\R^m$ is continuous.
		If $m<d_0$, the Borsuk--Ulam theorem~\cite[Theorem~2.1.1]{Matousek}
		gives equal values at some $Z$ and $-Z$. The positive definite
		media $C_0\pm\rho Z$ have admissible difference $2\rho Z$ and
		can be taken in any prescribed neighborhood. Thus
		\begin{equation}\label{fw:dimension}
			m_{\mathrm u}(M)\ge d_0 .
		\end{equation}
		Take the space of all $(d_K/r_K)^\alpha T$ with $T\in\mathcal E$,
		using the distance and inradius in \eqref{fw:inradius}.
		It has dimension 21 and every nonzero member has quotient
		$m_{\mathrm{all}}$ by Proposition~\ref{fw:geometry}.
		Thus~\eqref{fw:dimension} gives the lower bound of 21. If $m<21$,
		the restriction of $D\mathscr M_{\mathcal H}(C_0)$ to this space
		has a nonzero kernel, so $m_{\mathcal H}=m_{\mathrm{all}}$.
		
		\medskip
		\noindent\proofheading{Step 2.}
		For the remainder of the proof, suppose that
		$K=\overline{B_R(x_c)}$ and $\alpha=1$.
		For $Z\in X_K$ and $F\in V\setminus\{0\}$, the affine equilibrium
		at $C_0$ and \eqref{tn:derivative} give
		\[
		\|\widetilde h_F\|_{\mathcal F}^2 D_{h_F}[Z]
		=\int_K (Z(x)F):F\,\mathrm dx .
		\]
		Polarization on the chosen basis therefore gives
		\[
		D\mathscr M_{\mathcal H_{\mathrm{aff}}}(C_0)[Z]=0
		\quad\Longleftrightarrow\quad \int_K Z(x)\,\mathrm dx=0 .
		\]
		Take a nonzero field $Z_0\in X_K\cap C^{0,1}(\Omega;\mathcal E)$
		of mean zero. As in Proposition~\ref{fw:geometry}, normalize it
		in $X$ and rescale it to $B_1$ by setting
		$Z(y)=Z_0(x_c+Ry)/\|Z_0\|_X$. Then
		\[
		\|Z\|_{L^\infty(\R^3)}=1,\qquad \int_{B_1} Z(y)\,\mathrm dy=0 .
		\]
		Write a maximizer of $\|Z(\cdot)\|_{\mathcal L(V)}$ as $x_0=ae$,
		where $a\ge0$ and $|e|=1$. Set $s=1/[Z]_1$ and $b=1+s$.
		Since $Z$ vanishes on the sphere, $a+s\le1$. By self-adjointness
		there are a unit strain $E$ and a sign such that
		$z(y)=\pm(Z(y)E):E$ satisfies $z(x_0)=1$. Write $t_+=\max\{t,0\}$
		for $t\in\R$. The Lipschitz bounds from $x_0$ and from the unit
		sphere give, for $y\in\overline{B_1}$,
		\begin{equation}\label{fw:envelope}
			\begin{aligned}
				s z(y)&\ge \max\{s-|y-x_0|,\,|y|-1\}\\
				&=|y|-1+(b-|y|-|y-x_0|)_+ .
			\end{aligned}
		\end{equation}
		For $a<u\le b$ set $D_u=\{y:|y|+|y-x_0|<u\}$.
		The triangle inequality gives $2|y|<u+a\le2$ on $D_u$.
		To find its semiaxes, write $y=x_0/2+\tau e+v$ with $v\perp e$.
		On $\partial D_u$,
		\[
		|y|+|y-x_0|=u,\qquad
		|y|-|y-x_0|=\frac{|y|^2-|y-x_0|^2}{u}
		=\frac{2a\tau}{u}.
		\]
		Substituting $|y|=u/2+a\tau/u$ into
		$|y|^2=(\tau+a/2)^2+|v|^2$ yields
		\[
		D_u=\left\{x_0/2+\tau e+v:v\perp e,\quad
		\frac{4\tau^2}{u^2}+\frac{4|v|^2}{u^2-a^2}<1\right\}.
		\]
		Since $u/2\pm a\tau/u>0$ on this ellipsoid, the boundary
		calculation is reversible, and $x_0/2\in D_u$. The semiaxes have
		lengths $u/2$ and $\sqrt{u^2-a^2}/2$ (twice), as in
		Figure~\ref{fig:affine-profile}\textup{(a)}. Write $\mathbf 1_{D_u}$
		for the indicator of $D_u$. Since $|y|+|y-x_0|\ge a$, we have
		\[
		|D_u|=\frac{4\pi}{3}\frac u2\frac{u^2-a^2}{4}
		=\frac{\pi}{6}u(u^2-a^2),\qquad
		(b-|y|-|y-x_0|)_+=\int_a^b\mathbf 1_{D_u}(y)\,\mathrm du .
		\]
		Integrating in $y$ and using $D_u\subset B_1$ gives
		\begin{equation}\label{fw:volume}
			\int_{B_1}(b-|y|-|y-x_0|)_+\,\mathrm dy
			=\int_a^b |D_u|\,\mathrm du
			=\frac{\pi}{24}(b^2-a^2)^2 .
		\end{equation}
		Integrating~\eqref{fw:envelope} and using~\eqref{fw:volume},
		$\int_{B_1}z=0$ and $a\le1-s$, we obtain
		\[
		0\ge-\frac{\pi}{3}+\frac{\pi}{24}\big((1+s)^2-a^2\big)^2
		\ge\frac{\pi}{3}(2s^2-1).
		\]
		Thus $[Z]_1\ge\sqrt2$ on the unit ball. Since
		$[Z]_1=R[Z_0]_1/\|Z_0\|_X$, this gives
		$\mathcal R_1(Z_0)\ge1+\sqrt2/R$.
		
		For equality take $s=1/\sqrt2$, $a=1-s$, $x_0=ae$ and set
		\[
		z_*(y)=s^{-1}\max\{s-|y-x_0|,\,|y|-1\}
		\quad (|y|\le1),\qquad z_*(y)=0\quad (|y|>1).
		\]

		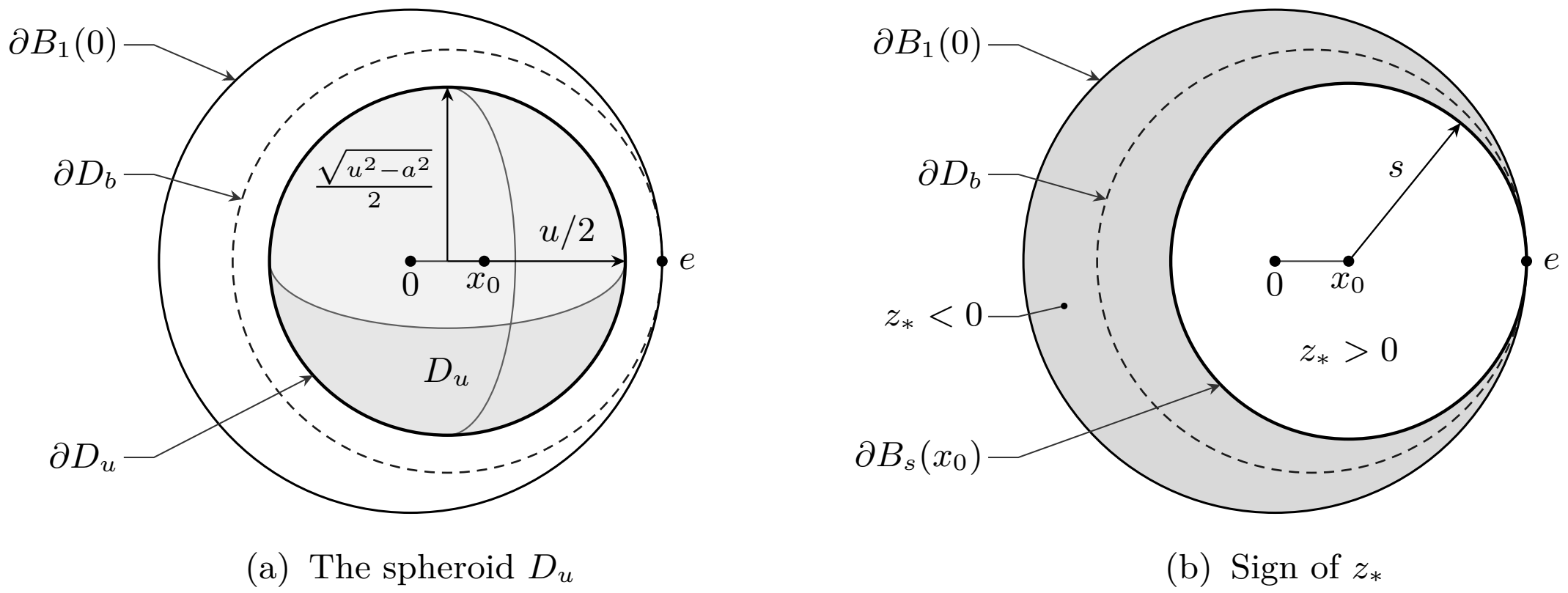
\begin{figure}[!htb]
			\centering
			\colorlet{affink}{.}
			\begin{tikzpicture}[
				x=2.27cm,y=2.27cm,
				every node/.style={font=\footnotesize,inner sep=1.1pt,text=affink},
				rim/.style={draw=affink,line width=.57pt},
				level/.style={draw=affink!90,line width=.50pt,
					dash pattern=on 2.65pt off 1.85pt},
				edge/.style={draw=affink,line width=.82pt},
				guide/.style={draw=affink!80,line width=.38pt,line join=round},
				callout/.style={guide,{Stealth[length=3.35pt,width=3pt]}-},
				measure/.style={draw=affink,line width=.44pt,
					-{Stealth[length=3.6pt,width=3.1pt]}},
				front/.style={draw=affink!63,line width=.41pt},
				point/.style={circle,fill=affink,inner sep=0pt,minimum size=2.85pt}
				]
				\pgfmathsetmacro{\affS}{1/sqrt(2)}
				\pgfmathsetmacro{\affA}{1-\affS}
				\pgfmathsetmacro{\affB}{1+\affS}
				\pgfmathsetmacro{\affC}{\affA/2}
				\pgfmathsetmacro{\affU}{2*\affS}
				\pgfmathsetmacro{\affL}{\affU/2}
				\pgfmathsetmacro{\affT}{sqrt(\affU^2-\affA^2)/2}
				\pgfmathsetmacro{\affP}{\affB/2}
				\pgfmathsetmacro{\affQ}{sqrt(\affB^2-\affA^2)/2}
				\foreach \side in {0,1}{
					\begin{scope}[xshift=\side*7.80cm]
						\path[use as bounding box] (-1.79,-1.36) rectangle (1.18,1.045);
						\coordinate (O) at (0,0);
						\coordinate (F) at (\affA,0);
						\coordinate (M) at (\affC,0);
						\coordinate (E) at (1,0);
						\ifnum\side=0
						\fill[affink!5] (M) ellipse[x radius=\affL,y radius=\affT];
						\fill[affink!10] ({\affC-\affL},0)
						arc[start angle=180,end angle=360,x radius=\affL,y radius=\affT]
						arc[start angle=360,end angle=180,x radius=\affL,y radius={.385*\affT}];
						\draw[front] ({\affC-\affL},0) arc[start angle=180,end angle=360,
						x radius=\affL,y radius={.385*\affT}];
						\draw[front] (\affC,\affT) arc[start angle=90,end angle=-90,
						x radius={.382*\affL},y radius=\affT];
						\draw[edge] (M) ellipse[x radius=\affL,y radius=\affT];
						\else
						\fill[affink!15,even odd rule]
						(O) circle[radius=1] (F) circle[radius=\affS];
						\draw[edge] (F) circle[radius=\affS];
						\fi
						\draw[level] (M) ellipse[x radius=\affP,y radius=\affQ];
						\draw[rim] (O) circle[radius=1];
						\draw[callout] (134:1) -- (-1.02,.86) -- (-1.14,.86)
						node[left] {$\partial B_1(0)$};
						\draw[callout] ({\affC+\affP*cos(163)},{\affQ*sin(163)})
						-- (-1.02,.345) -- (-1.14,.345) node[left] {$\partial D_b$};
						\ifnum\side=0
						\draw[guide] (O) -- (M);
						\draw[measure] (M) -- ++(\affL,0)
						node[pos=.674,above=1.5pt] {$u/2$};
						\draw[measure] (M) -- ++(0,\affT)
						node[pos=.48,left=1.4pt] {$\frac{\sqrt{u^2-a^2}}{2}$};
						\draw[callout] ({\affC+\affL*cos(221)},{\affT*sin(221)})
						-- (-1.02,-.78) -- (-1.14,-.78) node[left] {$\partial D_u$};
						\node at (\affC,-.44) {$D_u$};
						\node at (0,-1.225) {\textup{(a)}\enspace The spheroid $D_u$};
						\else
						\draw[guide] (O) -- (F);
						\draw[measure] (F) -- ++(51:\affS)
						node[pos=.56,above left=.45pt] {$s$};
						\node at (\affA,-.36) {$z_*>0$};
						\draw[guide] (-.838,-.178) -- (-1.02,-.22) -- (-1.14,-.22)
						node[left] {$z_*<0$};
						\fill[affink] (-.838,-.178) circle[radius=.85pt];
						\draw[callout] ({\affA+\affS*cos(224)},{\affS*sin(224)})
						-- (-1.02,-.78) -- (-1.14,-.78) node[left] {$\partial B_s(x_0)$};
						\node at (0,-1.225) {\textup{(b)}\enspace Sign of $z_*$};
						\fi
						\node[point] at (O) {};
						\node[point] at (F) {};
						\node[point] at (E) {};
						\node[below=1.8pt] at (O) {$0$};
						\node[below=1.8pt] at (F) {$x_0$};
						\node[right=3pt] at (E) {$e$};
					\end{scope}
				}
			\end{tikzpicture}
			\caption{Geometry for $s=1/\sqrt2$, $x_0=(1-s)e$ and $b=1+s$.
				The dashed curve $\partial D_b$ is where $s-|y-x_0|=|y|-1$ in~\eqref{fw:envelope}.
				(a) For $u=2s$, the spheroid $D_u$ has foci $0$ and $x_0$.
				Thin arcs show projected central sections.
				(b) The region $z_*<0$ is shaded. The solid circles are
				tangent at $e$.}
			\label{fig:affine-profile}
		\end{figure}
		
		This function is zero on the sphere and has Lipschitz constant
		at most $1/s$ after zero extension. It equals one at $x_0$ and
		is bounded above by one.
		In $B_1(0)$ the term $|y|-1$ is negative, so $z_*(y)$ has the
		sign of $s-|y-x_0|$. Thus the zero set in $\overline{B_1(0)}$ is
		$\partial B_s(x_0)\cup\partial B_1(0)$. On $\partial D_b$ both terms
		equal $|y|-1$. If also $|y|=1$, then $|y-x_0|=s$ and
		$|y|=|x_0|+|y-x_0|$. Thus $y=e$, the point of tangency in
		Figure~\ref{fig:affine-profile}\textup{(b)}.
		For $|y|\le1$, bounding the maximum below by the arithmetic mean gives
		\[
		z_*(y)\ge\frac{s-1+|y|-|y-x_0|}{2s}
		\ge\frac{s-1-a}{2s}=1-\frac1s>-1 .
		\]
		Consequently $\|z_*\|_\infty=1$.
		For $z_*$ the bound in \eqref{fw:envelope} is an equality.
		Using \eqref{fw:volume} with $a=1-s$ and $b=1+s$ gives
		\[
		\begin{aligned}
			s\int_{B_1}z_*(y)\,\mathrm dy
			&=-\frac{\pi}{3}
			+\frac{\pi}{24}\big((1+s)^2-(1-s)^2\big)^2\\
			&=\frac{\pi}{3}(2s^2-1)=0 .
		\end{aligned}
		\]
		\par\medskip
		\noindent\proofheading{Step 3.}
		For $F_i=e_i\otimes e_i$ ($i=1,2$), put
		\[
		T=F_1\otimes F_1-F_2\otimes F_2,\qquad
		Z_*(x)=z_*\bigl((x-x_c)/R\bigr)\,T .
		\]
		Since $\|T\|_{\mathcal L(V)}=1$, this field has unit norm and
		mean zero. It attains the lower bound from Step~2, proving the
		formula for $m_{\mathcal H_{\mathrm{aff}}}$. Stability below
		the threshold follows from~\eqref{fw:limit-constant}.
		
		At $x=x_c+Rx_0\in\operatorname{int}K$, the form
		$(Z_*(x)(a\odot\xi)):(a\odot\xi)$ takes the values $1$ and $-1$
		for $a=\xi=e_1$ and $a=\xi=e_2$, respectively.
		Thus $Z_*$ satisfies both hypotheses of Theorem~\ref{thm:list}\textup{(ii)}.
		The proof in Section~\ref{fw:converse} uses the minimizer from
		Section~\ref{fw:below} and Proposition~\ref{ep:local}. Applied to
		$Z_*$, it gives distinct admissible media arbitrarily close to $C_0$
		with identical measured energies at the threshold. The same pairs
		remain admissible for every larger $M$.
	\end{proof}
	
	For $\alpha=1$ on a ball, the six displacements $h_{E_i}$ alone have
	threshold $1+1/R$. Adding the 15 displacements $h_{E_i+E_j}$, $i<j$,
	raises the threshold to $1+\sqrt2/R$. Throughout the interval
	\[
	1+\frac{\sqrt2}{R}\le M\le 1+\frac{3}{2R},
	\]
	distinct admissible media arbitrarily close to $C_0$ can agree on
	the entire affine boundary form. By Proposition~\ref{fw:geometry}
	and Theorem~\ref{thm:dichotomy}, some finite family gives local
	Lipschitz stability. Every such family contains a nonaffine
	boundary displacement.
	
	\section{Exact nonlinear nonuniqueness}\label{sec:exact}
	
	Fix the difference direction $Z$. Dividing the difference of the
	data at $C\pm tZ$ by $2t$ gives an equation for the midpoint $C$.
	In Section~\ref{ep:reduction}, a linear right inverse treats the
	range of the derivative. A regular zero of a quadratic map allows
	us to solve the complementary equations. The angular averages in
	Section~\ref{ep:acoustic} yield the sign test in Section~\ref{ep:sign}.
	Applied to localized oscillations, this test gives a fixed finite
	family of smooth fields for all sufficiently small radii.
	Section~\ref{ep:smooth} treats smooth differences above the threshold.
	
	\subsection{Reduction to a local sign condition}\label{ep:data}
	
	For a finite-dimensional $\mathcal G\subset\mathcal F$, let
	$\mathcal R_{\mathrm{rig}}$ be the trace space of the rigid
	displacements in Theorem~\ref{thm:threshold}. Set
	\[
	p=\dim\big(\mathcal G/(\mathcal G\cap\mathcal R_{\mathrm{rig}})\big)
	\]
	and choose $g_1,\ldots,g_p\in\mathcal G$ whose classes form a
	basis of this quotient. Equip the space $\Sym(p)$ of real
	symmetric $p\times p$ matrices with the Frobenius inner product
	and set $\Sym(0)=\{0\}$.
	For a uniformly positive definite stiffness field $C$, define
	$\mathscr F_{\mathcal G}(C)\in\Sym(p)$ by
	\begin{equation}\label{ep:target}
		\mathscr F_{\mathcal G}(C)_{ij}=\langle\Lambda_Cg_i,g_j\rangle.
	\end{equation}
	Rigid displacements have zero strain, so $\mathscr F_{\mathcal G}(C)$
	determines the boundary form on $\mathcal G\times\mathcal G$.
	
	To treat both types of data, let $\Pi:\Sym(p)\to\mathcal Y$ be
	a surjective linear map onto a finite-dimensional real Hilbert
	space and set $\mathscr F=\Pi\circ\mathscr F_{\mathcal G}$.
	For the full form on $\mathcal G$, take $\Pi=I$.
	For a family $\mathcal H=(h_1,\ldots,h_m)$, put
	$\mathcal G=\operatorname{span}\mathcal H$ and write
	\[
	h_j=\sum_{i=1}^p c_{ji}g_i+h_j^{\mathrm{rig}},
	\qquad h_j^{\mathrm{rig}}\in\mathcal G\cap\mathcal R_{\mathrm{rig}} .
	\]
	With $\mathbf c_j=(c_{ji})_{i=1}^p$, define
	$\Pi(Y)=(\mathbf c_j^{\mathsf T}Y\mathbf c_j)_{j=1}^m$ and equip
	$\mathcal Y=\operatorname{ran}\Pi\subset\R^m$ with the Euclidean
	inner product. Viewing the data in $\R^m$, we have
	\[
	\mathscr M_{\mathcal H}(C)=\Pi\mathscr F_{\mathcal G}(C),\qquad
	D\mathscr M_{\mathcal H}(C_0)[Z]=\Pi D\mathscr F_{\mathcal G}(C_0)[Z].
	\]
	Taking $\mathcal Y=\operatorname{ran}\Pi$ incorporates the linear
	dependencies among the prescribed scalar energies. The argument
	uses precisely these measurements and applies for every rank
	of $D\mathscr F(C_0)$.
	
	By Lemma~\ref{tn:two-point}, $\mathscr F$ is real analytic in
	the $X$ norm. To pass from $D\mathscr F(C_0)[Z]=0$ to equality
	of the nonlinear data, we use a sign condition at one point.
	For $G\in\mathcal E$ define
	\[
	\mathfrak q_G(a,\xi)=(G(a\odot\xi)):(a\odot\xi)
	=a^{\mathsf T}\Gamma_G(\xi)a .
	\]
	We say that $\mathfrak q_G$ takes both signs if it attains a
	positive and a negative value as $a,\xi\in\R^3$ vary. The two
	directions $\xi$ may differ.
	
	\begin{proposition}\label{ep:local}
		Let $r=\dim\mathcal Y$. Suppose $Z\in X$ satisfies
		$D\mathscr F(C_0)[Z]=0$ and has a continuous representative in
		a neighborhood of $x_0\in U$, where $U\Subset\Omega$ is a ball.
		If $\mathfrak q_{Z(x_0)}$ takes both signs, there are a fixed
		subspace $\mathcal W\subset C_c^\infty(U;\mathcal E)$ of dimension
		at most $r+1$ and constants $c,\delta_0>0$ with the following
		properties.
		
		For each $0<\delta\le\delta_0$ there is an even real analytic map
		$t\mapsto H_\delta(t)\in\mathcal W$ on a neighborhood of
		$[-c\delta,c\delta]$. For all $|t|\le c\delta$ the stiffness fields
		$C_\pm=C_0+H_\delta(t)\pm tZ$ are uniformly positive definite and
		\begin{equation}\label{ep:goal}
			\begin{gathered}
				\mathscr F(C_+)=\mathscr F(C_-),\qquad
				\max_\pm\|C_\pm-C_0\|_X<\delta,\\
				\|H_\delta(t)\|_{C^k(\overline\Omega)}\le L_k\delta
				\qquad(k=0,1,\ldots).
			\end{gathered}
		\end{equation}
		The space $\mathcal W$ and constants $c,\delta_0,L_k$ can be
		chosen uniformly in $t$ and $\delta$. They may depend on
		$\mathscr F,Z,U$ and the fixed setting, and $L_k$ may also
		depend on $k$.
		
		The same space contains a real analytic curve $H(t)$ with
		$H(0)=0$ and $\|H(t)\|_{C^k(\overline\Omega)}=O_k(|t|)$ for
		every $k\ge0$, such that
		\[
		\mathscr F(C_0+H(t)+tZ)=\mathscr F(C_0+H(t)-tZ)
		\]
		for all sufficiently small real $t$.
	\end{proposition}
	
	For the applications to admissible pairs we take $Z\in X_K\cap
	C^{0,\alpha}(\Omega;\mathcal E)$ and $U\Subset\operatorname{int}K$.
	The single curve satisfies $H(0)=0$. Each curve $H_\delta$ is even
	in $t$ and may have $H_\delta(0)\ne0$.
	
	For a normalized direction in the full kernel, the sign condition
	in Proposition~\ref{ep:local} follows by comparing two spherical
	averages of the same quadratic form.
	
	\begin{proof}[Proof of Theorem~\ref{thm:threshold}]
		Since $Z\ne0$, Theorem~\ref{thm:generic} gives $C_0=C_A\in\Psi$.
		Choose $x_0\in U$ with $Z(x_0)\ne0$ and put
		$Z_*=\mathcal T_A^{-1}Z(x_0)$.
		By continuity, \eqref{ex:pointwise} holds at $x_0$ and gives
		$A(Z_*I_3)A^{\mathsf T}=-q(Z_*)P$. Since $P=AA^{\mathsf T}$,
		we obtain $Z_*I_3=-q(Z_*)I_3$.
		Let $S^2$ be the unit sphere in $\R^3$, let $a,\xi$ be independent
		uniform vectors on $S^2$, and let $\mathbb E$ denote expectation. The two averages are
		\[
		\begin{aligned}
			\mathbb E_{a,\xi}\mathfrak q_{Z_*}(a,\xi)&=\frac19 q(Z_*),\\
			\mathbb E_\xi \mathfrak q_{Z_*}(\xi,\xi)
			&=\frac1{15}\big((Z_* I_3):I_3+2q(Z_*)\big)
			=-\frac1{15}q(Z_*).
		\end{aligned}
		\]
		For the first identity, use independence, rotational symmetry
		and the operator trace formula
		\[
		\mathbb E(a_i a_k\xi_j\xi_\ell)=\frac19\delta_{ik}\delta_{j\ell},
		\qquad \sum_{i,j}(Z_*)_{ijij}=q(Z_*).
		\]
		The second uses the fourth-moment identity
		\[
		\mathbb E\,\xi_i\xi_j\xi_k\xi_\ell
		=\frac{\delta_{ij}\delta_{k\ell}+\delta_{ik}\delta_{j\ell}
			+\delta_{i\ell}\delta_{jk}}{15}.
		\]
		For $q(Z_*)\ne0$ the averages have opposite signs. For $q(Z_*)=0$
		the continuous function $\mathfrak q_{Z_*}$ has mean zero on
		$S^2\times S^2$. If it vanished identically, homogeneity and
		polarization in $a$ would give $\Gamma_{Z_*}(\xi)=0$ for every $\xi$.
		Then \eqref{cl:acoustic-uniqueness} would force $Z_*=0$.
		Thus both signs occur also when $q(Z_*)=0$.
		Since $A$ is invertible, the identity
		\[
		\mathfrak q_{Z(x_0)}(a,\xi)
		=\mathfrak q_{Z_*}(A^{\mathsf T}a,A^{\mathsf T}\xi)
		\]
		transfers both signs to $Z(x_0)$. Now take $\Pi=I$, so
		$r=p(p+1)/2$ and $D\mathscr F(C_0)[Z]=0$ by~\eqref{ep:target}.
		Proposition~\ref{ep:local} gives~\eqref{ep:pair} in the fixed
		space $\mathcal W$. The difference has norm $2|t|$. Since
		the zero extension of $H_\delta$ has $C^1$ norm $O(\delta)$,
		its $C^{0,\alpha}$ norm is $O(\delta)$ as well. Adding
		$\pm tZ$ preserves this bound for $|t|\le c\delta$.
	\end{proof}
	
	\subsection{The midpoint equation and the third variation}\label{ep:reduction}
	
	We now prove Proposition~\ref{ep:local}. Fix $Z,U,x_0$ as in that proposition
	and put $\mathcal D=C_c^\infty(U;\mathcal E)$, $r=\dim\mathcal Y$.
	
	For $r=0$ take $H_\delta=H=0$ and choose $c$ and $\delta_0$ sufficiently
	small. Suppose henceforth that $r>0$.
	
	Put $E_i(C)=\varepsilon(u_{C,g_i})$, $E_i=E_i(C_0)$, and evaluate derivatives
	of $\mathscr F$ at $C_0$ unless otherwise indicated.
	Write $\mathcal P=\mathcal P_{C_0}$. By~\eqref{tn:strain-series},
	$D E_i(C)[W]=-\mathcal P_C(W E_i(C))$. In particular
	$\dot E_i:=D E_i(C_0)[Z]=-\mathcal P(Z E_i)$.
	Here and below $\langle F,G\rangle=\int_\Omega F:G\,\mathrm dx$
	for real $L^2$ fields. Differentiating~\eqref{tn:derivative} in
	direction $W$ gives two equal terms because $\mathcal P_C$ is
	self-adjoint. Hence
	\begin{equation}\label{ep:strain}
		\frac12 D^2\mathscr F(C)[W,W]
		=-\Pi\big[\langle W E_i(C),\mathcal P_C(W E_j(C))\rangle\big]_{ij}.
	\end{equation}
	For a midpoint $C$ and a half-difference $tZ$, define
	\[
	\Phi_t(C)=\frac12\int_{-1}^1 D\mathscr F(C+utZ)[Z]\,\mathrm du
	=\begin{cases}
		\displaystyle\frac{\mathscr F(C+tZ)-\mathscr F(C-tZ)}{2t},&t\ne0,\\[5pt]
		D\mathscr F(C)[Z],&t=0 .
	\end{cases}
	\]
	Thus $\Phi_t$ is analytic and even in $t$, and for $t\ne0$ equality
	of the two data sets is equivalent to $\Phi_t(C)=0$. Since
	$\Phi_0(C_0)=0$, the expansion in the midpoint increment $W$ is
	\[
	\begin{aligned}
		\Phi_0(C_0+W)&=AW+Q(W)+O(\|W\|_X^3),\\
		AW&=D^2\mathscr F[W,Z],\qquad
		Q(W)=\frac12 D^3\mathscr F[W,W,Z].
	\end{aligned}
	\]
	We may vary the midpoint in $\mathcal D$. Decompose the data space as
	\[
	\mathcal Y=A(\mathcal D)\oplus\mathcal N,\qquad
	\mathcal N=A(\mathcal D)^\perp .
	\]
	Let $P_\perp$ be the orthogonal projection onto $\mathcal N$.
	On $\mathcal D\cap\ker A$ the first term that can contribute
	to the projected equation is $P_\perp Q(W)$.
	
	For $\ell\in\mathcal Y$ let $\lambda=(\lambda_{ij})=\Pi^*\ell$ in the
	Frobenius inner product. Surjectivity onto the data space chosen
	in Section~\ref{ep:data} gives
	\[
	\ker\Pi^*=(\operatorname{ran}\Pi)^\perp=\{0\}
	\quad\text{in }\mathcal Y.
	\]
	Thus $\lambda\ne0$ for every nonzero $\ell\in\mathcal Y$.
	Differentiate~\eqref{ep:strain} in the direction $Z$.
	The derivative $D\mathcal P_{C_0}[Z]=-\mathcal P Z\mathcal P$
	in~\eqref{tn:stress-variation} gives the first term in~\eqref{ep:q}.
	For the two strain derivatives, self-adjointness of $\mathcal P$
	and $\lambda_{ij}=\lambda_{ji}$ give
	\[
	\sum_{i,j}\lambda_{ij}\langle W E_i,\mathcal P(W\dot E_j)\rangle
	=\sum_{i,j}\lambda_{ij}\langle W\dot E_i,\mathcal P(W E_j)\rangle.
	\]
	Thus $q_\ell=\ell\cdot Q$ satisfies
	\begin{equation}\label{ep:q}
		q_\ell(W)=\sum_{i,j}\lambda_{ij}
		\left\{\langle \mathcal P(W E_i),Z\mathcal P(W E_j)\rangle
		-2\langle W \dot E_i,\mathcal P(W E_j)\rangle\right\},
	\end{equation}
	where the pairings are real $L^2$ products. For a real quadratic
	form $q$ on a vector space $\mathscr U$, define its negative
	and positive indices by
	\[
	i_-(q)=\sup\{\dim E:E\subset\mathscr U\text{ a subspace},\
	q(v)<0\text{ for all }0\ne v\in E\},\qquad i_+(q)=i_-(-q).
	\]
	\begin{lemma}\label{ep:index}
		For every $0\ne\ell\in\mathcal N$, the real quadratic form $q_\ell$ on
		$\mathcal D$ has infinite negative and positive indices.
	\end{lemma}
	
	If a subspace $\mathscr U'\subset\mathscr U$ has codimension $d$
	and $E$ is finite dimensional, then
	\[
	\dim(E\cap\mathscr U')=\dim E-\dim\big((E+\mathscr U')/\mathscr U'\big)
	\ge\dim E-d .
	\]
	Hence an infinite index persists under finitely many linear
	constraints. We prove Lemma~\ref{ep:index} in Section~\ref{ep:diagonal}.
	First we show how to obtain a \emph{regular zero} of a quadratic
	map, that is, a zero at which its derivative is onto.
	Under the infinite-index hypothesis below, the finite-dimensional
	reduction and index criterion of Agrachev and Sarychev~\cite[Lemma~9.2 and Proposition~9.4]{AgrachevSarychev}
	imply the existence of a regular zero. We give a direct proof.
	
	\begin{lemma}\label{ep:regular}
		Let $q:\mathscr U\to\R^s$ be a homogeneous quadratic map on a real vector
		space, $s>0$, with derivatives understood algebraically.
		Suppose that $i_-(\ell\circ q)=\infty$ for every nonzero linear
		functional $\ell$ on $\R^s$. Then there exists $x_0\in\mathscr U$
		such that $q(x_0)=0$ and $Dq(x_0)$ is surjective.
	\end{lemma}
	\begin{proof}
		Write $q(x)=B(x,x)$ for a symmetric bilinear map.
		First $q$ maps every subspace $\mathscr U'$ of finite codimension onto $\R^s$.
		For each linear functional $\ell$ of Euclidean norm one, choose an
		$(s+2)$-dimensional subspace of $\mathscr U'$ on which $\ell\circ q$
		is negative definite. This strict inequality persists on
		the same subspace for nearby functionals. A finite subcover of the unit sphere
		gives a finite-dimensional sum $E$ of such subspaces. Equip $E$ with a Euclidean
		norm. Let $\lambda_1(\ell)\le\cdots\le\lambda_{\dim E}(\ell)$ be the eigenvalues,
		counted with multiplicity, of the symmetric matrix representing
		$\ell\circ q$ in an orthonormal basis of $E$. By the min--max principle,
		$\lambda_{s+2}(\ell)<0$ for each unit $\ell$. Continuity and compactness
		give $\lambda_{s+2}(\ell)\le-\eta$ for some $\eta>0$ independent of $\ell$. On the span of the first
		$s+2$ orthonormal eigenvectors we therefore have
		$\ell(q(x))\le-\eta|x|^2$.
		
		Fix $y\in\R^s$ and $R>\sqrt{|y|/\eta}$. Let $x$ minimize
		$\frac12|q(x)-y|^2$ over the closed ball of radius $R$ in $E$.
		If $u=q(x)-y\ne0$, the subspace just constructed for $\ell(v)=u\cdot v/|u|$ contains
		a unit vector $h$ satisfying
		\[
		Dq(x)h=0,\qquad h\cdot x=0,\qquad u\cdot q(h)\le-\eta|u|.
		\]
		Indeed, the two linear conditions impose at most $s+1$ constraints
		on a space of dimension $s+2$.
		In the interior the second derivative along $h$ is $2u\cdot q(h)<0$.
		On the boundary the curve $x(t)=x\cos(t/R)+Rh\sin(t/R)$ stays on
		the sphere. We have $x'(0)=h$, $x''(0)=-x/R^2$ and
		$Dq(x)x=2q(x)$. Thus the second derivative of the objective is
		\[
		2u\cdot q(h)-2u\cdot q(x)/R^2
		\le -2\eta|u|+2|u|\,|y|/R^2<0 .
		\]
		This contradiction proves surjectivity.
		
		Let $e_1,\ldots,e_s$ be the coordinate vectors of $\R^s$ and set
		$e_{s+1}=-\sum_{j=1}^s e_j$. Choose $v_1,\ldots,v_{s+1}$ successively with
		\[
		q(v_j)=e_j,\qquad v_j\in\bigcap_{i<j}\ker B(v_i,\cdot).
		\]
		At each step the intersection has finite codimension, so the
		surjectivity just proved applies. For $x_0=\sum_{j=1}^{s+1}v_j$ the
		mixed terms vanish. Thus $q(x_0)=0$ and $Dq(x_0)v_j=2e_j$ for
		$1\le j\le s$.
	\end{proof}
	
	\begin{proof}[Proof of Proposition~\ref{ep:local}]
		Write $s=\dim\mathcal N$. If $s>0$, identify $\mathcal N$ with
		$\R^s$ by an orthonormal basis and set
		\[
		q=(P_\perp Q)|_{\mathcal D\cap\ker A}.
		\]
		For $0\ne\ell\in\mathcal N$ and $W\in\mathcal D\cap\ker A$,
		\[
		\ell\cdot q(W)=q_\ell(W),\qquad
		\operatorname{codim}_{\mathcal D}(\mathcal D\cap\ker A)
		=\dim A(\mathcal D)=r-s .
		\]
		By Lemma~\ref{ep:index} and the dimension estimate following it,
		the restriction of $q_\ell$ to $\mathcal D\cap\ker A$ has infinite negative index.
		Lemma~\ref{ep:regular} therefore gives $W_0\in\mathcal D\cap\ker A$
		with $q(W_0)=0$ and $Dq(W_0)$ onto. Lifting the basis vectors of
		$\mathcal N$ gives a linear right inverse
		$R_{\mathcal N}:\mathcal N\to\mathcal D\cap\ker A$ of $Dq(W_0)$.
		For $a\in\mathcal N$ we have
		\[
		W(a)=W_0+R_{\mathcal N}a,\qquad
		\left.D_a[P_\perp Q(W(a))]\right|_{a=0}
		=Dq(W_0)R_{\mathcal N}=I_s .
		\]
		If $s=0$, put $R_{\mathcal N}=0$ and $W(a)=W_0=0$, omitting $a$.
		In both cases $AW(a)=0$ and $P_\perp Q(W_0)=0$.
		Choose a linear right inverse $R_A:A(\mathcal D)\to\mathcal D$
		of $A|_{\mathcal D}$ by lifting a basis of $A(\mathcal D)$. Then
		\[
		\mathcal W=\operatorname{span}\{W_0\}+\operatorname{ran}R_{\mathcal N}
		+\operatorname{ran}R_A,\qquad
		\dim\mathcal W\le 1+s+(r-s)=r+1.
		\]
		
		Set $t=\rho\tau$ and $C=C_0+\rho W(a)+\rho^2 R_Az$ with
		$z\in A(\mathcal D)$. The terms of orders zero and one in $\rho$
		vanish for every $(\tau,z,a)$, since
		$D\mathscr F[Z]=0$, $AW(a)=0$ and $\Phi_t$ is even in $t$.
		Dividing the convergent series by $\rho^2$ thus gives an analytic
		map $\mathcal J$. Using $AR_Az=z$ and
		$\frac12\int_{-1}^1 u^2\,\mathrm du=1/3$, we obtain
		\[
		\begin{aligned}
			\rho^2\mathcal J(\rho,\tau,z,a)&=\Phi_{\rho\tau}(C_0+\rho W(a)+\rho^2 R_Az),\\
			\mathcal J(0,\tau,z,a)&=z+Q(W(a))+\frac{\tau^2}{6}D^3\mathscr F[Z,Z,Z].
		\end{aligned}
		\]
		Since $P_\perp Q(W_0)=0$, the point
		$z_0=-Q(W_0)$ belongs to $A(\mathcal D)$. In the decomposition
		$A(\mathcal D)\oplus\mathcal N$ we have
		\[
		\mathcal J(0,0,z_0,0)=0,\qquad
		D_{(z,a)}\mathcal J(0,0,z_0,0)
		=\begin{pmatrix}
			I & (I-P_\perp)D_a[Q(W(a))]|_{a=0}\\
			0 & I_s
		\end{pmatrix}.
		\]
		The derivative is invertible, with the last row and column of
		blocks omitted when $s=0$.
		The analytic implicit function theorem gives bounded analytic solutions
		$a(\rho,\tau),z(\rho,\tau)$ on a smaller rectangle $|\rho|<\rho_0$,
		$|\tau|<\tau_0$. Uniqueness makes both even in $\tau$. Write
		\[
		Y(\rho,\tau)=\rho W(a(\rho,\tau))+\rho^2R_Az(\rho,\tau).
		\]
		Since $\mathcal W$ is spanned by fixed smooth fields, we have $\|Y(\rho,\tau)\|_{C^k}\le B_k|\rho|$ for every
		$k\ge0$. Choose $0<\tau_1<\tau_0$ and $\kappa>0$ with
		$\kappa(B_0+\tau_1\|Z\|_X)<1$. Take $\delta_0<\min(\rho_0/\kappa,c_0)$ and put
		\[
		c=\kappa\tau_1,\qquad H_\delta(t)=Y(\kappa\delta,t/(\kappa\delta)).
		\]
		This map is even and analytic on a neighborhood of $[-c\delta,c\delta]$.
		For $|t|\le c\delta$, the midpoint equation holds and
		\[
		\max_\pm\|H_\delta(t)\pm tZ\|_X
		\le\kappa\delta(B_0+\tau_1\|Z\|_X)<\delta<c_0 .
		\]
		This gives positive definiteness and~\eqref{ep:goal}.
		Finally, fix $0<\tau_*<\tau_1$ and use $H(t)=Y(t/\tau_*,\tau_*)$. The equation
		for $\Phi_t$ holds for either sign of $t$, and $H(0)=0$.
	\end{proof}
	
	\subsection{Angular averages of derivatives of the strain response symbol}\label{ep:acoustic}
	
	Write $\Gamma=\Gamma_{C_0}$ and $R=R_{C_0}$ as in~\eqref{cl:response}.
	For real $\xi\ne0$, the even degree-zero symbol $R(\xi)$ is real
	analytic and gives the leading term of $\mathcal P$ applied to
	localized oscillatory stresses, as proved in~\eqref{ep:osc}. Here we
	average second directional derivatives over great circles. Work in orthonormal coordinates on $V$. For a smooth
	degree-zero symbol $S$ define
	\[
	\mathcal K_S(n)=\frac{1}{4\pi}
	\int_{\omega\perp n,\ |\omega|=1}
	\left.\frac{\mathrm d^2}{\mathrm dt^2}S(\omega+tn)\right|_{t=0}\,\mathrm d\omega,\qquad |n|=1,
	\]
	with arclength measure, and extend by homogeneity of degree $-3$.
	For $G\in\mathcal E$ and $h\ne0$ put
	\begin{equation}\label{ep:symbol}
		\mathsf K(h)=\mathcal K_R(h),\qquad
		\mathsf K_G(h)=\mathcal K_{RGR}(h)
		=-\left.\frac{\mathrm d}{\mathrm dt}\mathcal K_{R_{C_0+tG}}(h)\right|_{t=0}.
	\end{equation}
	The last equality follows from~\eqref{cl:response} by uniform
	positivity of the acoustic matrix on the real unit sphere.
	The compatibility and equilibrium identities below hold for every
	$h\ne0$, including directions for which $\mathsf K(h)$ is singular.
	
	\begin{lemma}\label{ep:matrices}
		The matrices $\mathsf K,\mathsf K_G$ are real analytic for $h\ne0$. For every
		$F\in V$ the fields $h\mapsto\mathsf K(h)F$ and $h\mapsto\mathsf K_G(h)F$ are symmetric gradients of
		smooth displacements homogeneous of degree $-2$, and
		\begin{equation}\label{ep:equil}
			\Div_h(C_0\mathsf K(h)F)=0 .
		\end{equation}
		For $|n|=1$ and $n^2=n\otimes n$ one has
		\[
		\begin{gathered}
			n^2:\mathsf K(n)n^2>0,\qquad \tr_V(C_0\mathsf K(n))=0,\\
			\tr_V(C_0\mathsf K_G(n))=\tr_V(G\mathsf K(n)),\qquad
			\int_{S^2}\mathsf K(n)\,\mathrm dn=0 .
		\end{gathered}
		\]
		On every nonempty open patch of directions the ranges of $\mathsf K(n)$
		together span $V$. If $G\notin\R C_0$, the two matrices are independent on a
		dense open set of directions.
	\end{lemma}
	
	\begin{proof}
		In this proof $\delta$ denotes the one-dimensional Dirac mass
		at zero and primes denote distributional derivatives. We claim that
		\begin{equation}\label{ep:circle}
			4\pi\mathcal K_S(h)=\int_{S^2}\delta''(\omega\cdot h)S(\omega)\,\mathrm d\omega .
		\end{equation}
		For $|h|=1$ write $\omega=\sqrt{1-t^2}\,\theta+th$ with
		$\theta\perp h$, $|\theta|=1$. Since $\mathrm d\omega=\mathrm dt\,\mathrm d\theta$,
		homogeneity of degree zero gives
		\[
		\begin{aligned}
			\int_{S^2}\delta''(\omega\cdot h)S(\omega)\,\mathrm d\omega
			&=\int_{\theta\perp h,\ |\theta|=1}
			\left.\frac{\mathrm d^2}{\mathrm dt^2}
			S\left(\theta+\frac{t}{\sqrt{1-t^2}}h\right)\right|_{t=0}\,\mathrm d\theta\\
			&=4\pi\mathcal K_S(h),
		\end{aligned}
		\]
		because $t/\sqrt{1-t^2}=t+O(t^3)$. Both sides of~\eqref{ep:circle}
		have degree $-3$ in $h$. For the rational symbols above, a local
		analytic rotation takes a fixed equator to the moving one.
		The denominators are bounded away from zero on the real unit sphere,
		so the integrands have a common analytic neighborhood locally in $h$.
		
		For $S=R$ or $RGR$, write $S(\omega)F=L_\omega a_F(\omega)$
		using~\eqref{cl:response}. Then
		\[
		u_F(h)=\frac{1}{4\pi}\int_{S^2}\delta'(\omega\cdot h)a_F(\omega)\,\mathrm d\omega,
		\qquad \varepsilon_h(u_F)=\mathcal K_S(h)F .
		\]
		The latitude coordinates above justify differentiation for $h\ne0$.
		The displacement has degree $-2$. Since
		$(C_0R(\omega)F)\omega=F\omega$, for $|h|=1$ we obtain
		\[
		4\pi\Div_h(C_0\mathsf K(h)F)
		=\int_{S^2}\delta'''(\omega\cdot h)F\omega\,\mathrm d\omega
		=2\pi Fh\int_{-1}^1 t\delta'''(t)\,\mathrm dt=0 .
		\]
		Indeed, the transverse part of $\omega$ integrates to zero on each
		latitude, and the third derivative of $t$ is zero. Homogeneity
		extends the identity to every $h\ne0$.
		
		The two traces in the following calculation act on spaces of
		different dimensions. By cyclicity,
		\[
		\tr_V(CR_C(\xi))=\tr_{\R^3}
		\big(\Gamma_C(\xi)^{-1}L_\xi^{\mathsf T}C L_\xi\big)=3.
		\]
		The angular transform annihilates constants, giving $\tr_V(C_0\mathsf K)=0$.
		Differentiate this identity with respect to the background and
		use~\eqref{ep:symbol} to obtain
		\[
		0=\tr_V(G\mathsf K)-\tr_V(C_0\mathsf K_G).
		\]
		For $\omega\perp n$,
		\[
		n^2:R(\omega+tn)n^2=t^2\, n\cdot\Gamma(\omega+tn)^{-1}n .
		\]
		Thus $n^2:\mathsf K(n)n^2$ is the strictly positive circle average of
		$n\cdot\Gamma(\omega)^{-1}n$.
		
		On the sphere~\eqref{ep:circle} gives a symmetric integral transform,
		componentwise, so its image has mean zero since constants belong to its kernel. The
		interchange of variables follows also by regularizing $\delta''$ symmetrically
		in $\omega\cdot n$.
		We claim that on smooth even functions its kernel consists precisely of the constants. Subtract
		the mean of such a function $S$ with $\mathcal K_S=0$. For a unit vector $v$
		use the test $p_j(n)=(n\cdot v)^{2j}$ on the sphere, extended with degree
		zero. For $j\ge1$, $s=\omega\cdot v$, and $c_j$ the circle average of
		$\cos^{2j}\theta$, extraction of the quadratic latitude coefficient gives
		\[
		\mathcal K_{p_j}(\omega)=j c_j(1-s^2)^{j-1}\big((2j+1)s^2-1\big).
		\]
		Indeed the two contributions are $-j c_j(1-s^2)^j$ and
		$\binom{2j}{2}c_{j-1}s^2(1-s^2)^{j-1}$, with $2jc_j=(2j-1)c_{j-1}$.
		The leading coefficient in $s$ is $(-1)^{j-1}j(2j+1)c_j\ne0$.
		By symmetry, $\int_{S^2}S\mathcal K_{p_j}=\int_{S^2}p_j\mathcal K_S=0$.
		Starting with $\int_{S^2}S=0$, induction thus gives
		$\int_{S^2}S(\omega)(\omega\cdot v)^{2j}\,\mathrm d\omega=0$ for all $j$.
		To pass to the limit, note that for $0<\epsilon<1$,
		\[
		\frac{\int_{|\omega\cdot v|\le1-\epsilon}(\omega\cdot v)^{2j}\,\mathrm d\omega}
		{\int_{S^2}(\omega\cdot v)^{2j}\,\mathrm d\omega}
		=(1-\epsilon)^{2j+1}\longrightarrow0 .
		\]
		The normalized averages converge to $S(v)$ by continuity and
		evenness. Thus the mean-zero part of $S$ vanishes.
		
		If a vector $F$ is orthogonal to the ranges of $\mathsf K(n)$ on an open
		patch, $\mathsf K(n)F=0$ on the entire sphere by analyticity. Thus $R(\xi)F$
		is constant by the claim. Its values lie in $\operatorname{ran} L_\xi$ for
		every $\xi$, whose common intersection is zero, as seen from the three
		coordinate directions. Hence $F\xi=0$ for all $\xi$ by~\eqref{cl:response},
		giving $F=0$.
		
		It remains to prove independence when $G\notin\R C_0$. If the two
		matrices are dependent in every direction, $\mathsf K_G=b\mathsf K$
		with the real analytic, degree-zero function
		\[
		b(h)=\frac{\tr_V(\mathsf K_G(h)\mathsf K(h))}
		{\tr_V(\mathsf K(h)^2)} .
		\]
		For $n=h/|h|$, the inequality $n^2:\mathsf K(n)n^2>0$ and homogeneity
		give $\mathsf K(h)\ne0$. Since $\mathsf K(h)$ is real symmetric,
		$\tr_V(\mathsf K(h)^2)=\|\mathsf K(h)\|_{\mathrm{HS}}^2>0$.
		Fix $F\in V$ and take
		homogeneous displacements $u,w$ with $\varepsilon(u)=\mathsf K F$ and
		$\varepsilon(w)=\mathsf K_G F=b\varepsilon(u)$. Euler's identity gives
		\[
		2\varepsilon(u)h=-3u+\nabla(h\cdot u),\qquad h\cdot\varepsilon(u)h=-2h\cdot u ,
		\]
		and likewise for $w$. Thus $h\cdot w=b(h\cdot u)$ and
		\[
		w=bu+\frac13(h\cdot u)\nabla b,\qquad
		(h\cdot u)\nabla^2 b=-\big(3u+\nabla(h\cdot u)\big)\odot\nabla b .
		\]
		At a maximum $n$ of $b$ on $S^2$, $\nabla b(n)=0$ by homogeneity. Choose the
		fixed $F=n^2$. Then $n\cdot u(n)=-n^2:\mathsf K(n)n^2/2\ne0$. Near $n$ the
		last identity gives $|\nabla^2 b|\le L|\nabla b|$.
		For $h$ in a sufficiently small ball about $n$, integration gives
		\[
		|\nabla b(n+t(h-n))|
		\le L|h-n|\int_0^t|\nabla b(n+s(h-n))|\,\mathrm ds
		\quad(0\le t\le1).
		\]
		Gr\"onwall's inequality makes $b$ constant in the ball and real
		analyticity extends the constant to $\R^3\setminus\{0\}$.
		
		Since $RC_0R=R$, the angular transform of $R(G-bC_0)R$ vanishes.
		Its constant value before transformation is zero by the same range
		intersection. The identities $RC_0L_\xi=L_\xi$ and
		$L_\xi^{\mathsf T}C_0R=L_\xi^{\mathsf T}$ now give
		\[
		\Gamma_{G-bC_0}(\xi)
		=L_\xi^{\mathsf T}C_0 R(G-bC_0)R C_0L_\xi=0 .
		\]
		By~\eqref{cl:acoustic-uniqueness} this contradicts $G\notin\R C_0$.
		Some minor of order two of the two vectorized matrices is therefore
		a nonzero analytic function. Its nonvanishing set is open and dense.
	\end{proof}
	
	\begin{example}
		The following positive definite family exhibits a change in the
		inertia of $\mathsf K(e_3)$. In Cartesian coordinates write
		$v=(F_{11},F_{22},F_{33})^{\mathsf T}$ and prescribe
		\[
		F:C_0F=v^{\mathsf T}
		\begin{pmatrix}4&-1&-1\\-1&4&-1\\-1&-1&d\end{pmatrix}v
		+4\sum_{i<j}F_{ij}^2,\qquad d>2/3 .
		\]
		The displayed $3\times3$ matrix is positive definite by the Schur complement. In $\Gamma(\xi)$ all
		mixed terms cancel, giving diagonal entries $|\xi|^2+3\xi_1^2$,
		$|\xi|^2+3\xi_2^2$ and $|\xi|^2+(d-1)\xi_3^2$. Thus at $n=e_3$,
		\[
		F:\mathsf K(e_3)F=
		-\frac{F_{11}^2+F_{22}^2}{16}+F_{33}^2-\frac{F_{12}^2}{2}
		+\frac{1-d}{2}(F_{13}^2+F_{23}^2).
		\]
		Indeed, average the quadratic coefficient of $(F\xi)\cdot\Gamma(\xi)^{-1}F\xi$
		at $\xi=(\cos\theta,\sin\theta,t)$, using the circle average $(ab)^{-1/2}$ of
		$(a\cos^2\theta+b\sin^2\theta)^{-1}$ and its derivatives in $a,b$. Hence
		$\mathsf K(e_3)$ has two zero eigenvalues at $d=1$ and respectively three and
		one positive eigenvalues for $2/3<d<1$ and $d>1$.
	\end{example}
	
	\subsection{Semidefinite forms and a sign test}\label{ep:sign}
	
	We first classify the semidefinite forms arising from a single
	angular average. In Sections~\ref{ep:sign} and~\ref{ep:diagonal},
	$M,N$ denote matrices or matrix-valued functions.
	We write $x\odot y=(xy^{\mathsf T}+yx^{\mathsf T})/2$ in the
	Euclidean space under consideration and $A:B=\tr(A^{\mathsf T}B)$
	for matrices of the same size.
	\begin{lemma}\label{ep:pencil}
		Let $B,P,M,N$ be real symmetric matrices on a finite-dimensional Euclidean
		space, $B\ne0$. Suppose $\tr(JB)=\tr(JP)=0$ for some $J>0$, and
		\begin{equation}\label{ep:algebra}
			q(T)=M:(TPT)-N:(TBT),\qquad T=T^{\mathsf T},
		\end{equation}
		is semidefinite. Either $q=0$, or $B,P$ are independent of rank two with the
		same range $E$ and
		\[
		q(T)=c(G:T)^2,\qquad c\ne0,\quad G\ge0,\quad \operatorname{ran} G=E.
		\]
	\end{lemma}
	
	\begin{proof}
		Apply the congruence $B\mapsto S^{\mathsf T}BS$ and likewise to $P,M,N$, with
		$S=J^{1/2}$ and $T\mapsto S^{-1}TS^{-\mathsf T}$. Thus $B,P$ are traceless. If
		$G'$ represents the linear functional in the new coordinates and
		$B'=S^{\mathsf T}BS$, the inverse change gives $G=S^{-\mathsf T}G'S^{-1}$.
		Thus $\operatorname{ran} G'=\operatorname{ran} B'$ implies $\operatorname{ran}
		G=S^{-\mathsf T}\operatorname{ran} B'=\operatorname{ran} B$.
		
		A common null vector means a vector $x$ satisfying
		$x^{\mathsf T}Bx=x^{\mathsf T}Px=0$. We call it \emph{regular}
		if $Bx,Px$ are linearly independent. At such a vector,
		\[
		q(xx^{\mathsf T})=(x^{\mathsf T}Mx)(x^{\mathsf T}Px)
		-(x^{\mathsf T}Nx)(x^{\mathsf T}Bx)=0 .
		\]
		For a semidefinite quadratic form, any zero $T$ belongs to the
		radical, meaning $Dq(T)[W]=0$ for every symmetric $W$.
		Indeed, $t=0$ is an extremum of $t\mapsto q(T+tW)$.
		Thus
		\[
		0=Dq(T)[W]=(PTM+MTP-BTN-NTB):W .
		\]
		The matrix paired with $W$ is symmetric, so it vanishes. Taking
		$T=xx^{\mathsf T}$ gives
		\[
		(Px)\odot(Mx)=(Bx)\odot(Nx).
		\]
		Testing this identity against $y\otimes y$ for an arbitrary vector $y$ gives
		\[
		(y\cdot Px)(y\cdot Mx)=(y\cdot Bx)(y\cdot Nx).
		\]
		On $(Bx)^\perp$ the first factor on the left is nonzero on a dense
		set, so $Mx=aBx$ for a scalar $a$. Substituting back gives $Nx=aPx$.
		Replacing $(M,N)$ by $(M-aB,N-aP)$ leaves $q$ unchanged because
		$B:(TPT)=P:(TBT)$. Now $Mx=Nx=0$.
		For every $y$, $q(x\odot y)=0$ since, for example,
		$(x\odot y)M(x\odot y)=(y^{\mathsf T}My)xx^{\mathsf T}/4$.
		Polarizing once more gives $(Px)\odot(My)=(Bx)\odot(Ny)$.
		Thus $My=l(y)Bx$, $Ny=l(y)Px$ with the same linear functional $l$.
		Symmetry forces its representing vector to lie in both $\R Bx$ and $\R Px$, so
		$l=0$ and $q=0$.
		
		Every nonzero traceless symmetric $B$ is indefinite. A point $x$ of
		the null cone of $B$ is \emph{regular} if $Bx\ne0$, since the gradient
		of $x\mapsto x^{\mathsf T}Bx$ is $2Bx$. The regular points span the
		whole space. Indeed, for
		unit eigenvectors $u,v$ with eigenvalues $\lambda>0$ and $-\mu<0$,
		both $\sqrt\mu\,u\pm\sqrt\lambda\,v$ are regular points of this cone.
		Their sums and differences recover the two eigendirections.
		Adding a vector in $\ker B$ to a regular point gives another regular
		point. Taking differences therefore yields all of $\ker B$.
		If $P=bB$, the radical identity at $xx^{\mathsf T}$ gives
		\[
		(Bx)\odot((bM-N)x)=0\quad\Longrightarrow\quad (bM-N)x=0
		\]
		for every such $x$. Thus $N=bM$ and $q=0$.
		
		Suppose $B,P$ are independent. We claim that $x^{\mathsf T}Px$ takes
		both signs on the regular part of the null cone of $B$. Fix a regular point $x$ and take
		$\epsilon>0$ small enough that $J_0=I-\epsilon xx^{\mathsf T}>0$.
		We have $\tr(J_0B)=0$. Choose an orthonormal basis $(u_j)$ in which
		$J_0^{1/2}B J_0^{1/2}$ has zero diagonal. At each step, choose a
		unit null vector of the current trace-free matrix. Compression to
		its orthogonal complement preserves the zero trace.
		For $x_j=J_0^{1/2}u_j$ we obtain
		\[
		\begin{aligned}
			I&=\epsilon xx^{\mathsf T}+\sum_j x_jx_j^{\mathsf T},
			&x_j^{\mathsf T}Bx_j&=0,\\
			0&=\tr P=\epsilon x^{\mathsf T}Px+\sum_j x_j^{\mathsf T}P x_j .
		\end{aligned}
		\]
		Suppose instead that $x^{\mathsf T}Px$ is everywhere nonnegative or
		everywhere nonpositive on the regular part of this cone. The same
		inequality holds on $\ker B$ by continuity, since $z+tx$ is regular
		for $z\in\ker B$ and $t\ne0$. Every summand in the trace identity must then vanish,
		including $\epsilon x^{\mathsf T}Px$. Varying $x$ shows that the form
		of $P$ vanishes on the null cone of $B$. To see why this forces
		proportionality, use a congruence to put $B=\operatorname{diag}(I_p,-I_s,0)$
		with $p,s\ge1$, and write $P=(P_{ij})_{1\le i,j\le3}$ in these blocks.
		For all unit $u,v$ and arbitrary $z$,
		\[
		0=u^{\mathsf T}P_{11}u+v^{\mathsf T}P_{22}v
		+2u^{\mathsf T}P_{12}v
		+2z^{\mathsf T}(P_{31}u+P_{32}v)+z^{\mathsf T}P_{33}z .
		\]
		Comparing powers of $z$ and changing the sign of $u$ gives
		$P_{33}=P_{31}=P_{32}=P_{12}=0$. The two remaining quadratic
		forms are constant on their unit spheres with opposite values.
		Thus $P_{11}=cI_p$ and $P_{22}=-cI_s$, contrary to independence.
		
		We now return to the traceless coordinates fixed at the beginning of the
		proof. In particular, every nonzero member of the pencil is indefinite.
		
		Any common null vector $x$ with $Bx\ne0$ yields a regular one. If $Px=tBx$,
		let $A=P-tB$. It is nonzero and traceless, and $Ax=0$. Choose a null vector
		$z$ of $A$ with $Az\ne0$ and $z^{\mathsf T}Bx\ne0$, using the spanning
		property for $A$. Then
		\[
		y=z-\frac{z^{\mathsf T}Bz}{2z^{\mathsf T}Bx}\,x
		\]
		is null for $A,B$. Moreover $x^{\mathsf T}By\ne0$ whereas $x^{\mathsf T}Ay=0$
		and $Ay=Az\ne0$. Thus $By,Py$ are independent.
		
		If $\operatorname{rank}B\ge3$, the regular part of its null cone is
		connected modulo the identification $x\sim -x$. Indeed, up to positive scaling and a linear
		coordinate change it is $S^{p-1}\times S^{s-1}\times\ker B$, and at most one
		sphere is disconnected. The two signs therefore give a common null vector as
		required.
		
		Consider the remaining case in which $\operatorname{rank}B=2$
		and every common null vector of $B$ and $P$ belongs to $\ker B$.
		In orthonormal coordinates $B$ is a multiple of
		$\operatorname{diag}(1,-1,0,\ldots,0)$. The two restrictions of $P$ to
		$(1,\pm1,z)$ have strictly opposite signs for all $z$. Their common quadratic
		part in $z$ must be zero, and both linear parts must vanish. Thus $P$ is
		supported on the first two coordinates. Independence and tracelessness allow
		us to use the following basis of the pencil on that plane, with both matrices
		extended by zero.
		\[
		B=\begin{pmatrix}1&0\\0&-1\end{pmatrix},\qquad
		P=\begin{pmatrix}0&1\\1&0\end{pmatrix}.
		\]
		Indeed, replacing $P$ by $P-tB$ and $N$ by $N-tM$
		preserves~\eqref{ep:algebra}. Rescalings of $P$ and $B$ are absorbed by
		inverse rescalings of $M$ and $N$, respectively.
		
		Write $E$ for the plane. Matrices supported on $E^\perp$ lie in the radical.
		For $z\perp E$ and $y\in E$, the value $4q(z\odot y)$ equals
		\[
		(z^{\mathsf T}Mz)y^{\mathsf T}Py-(z^{\mathsf T}Nz)y^{\mathsf T}By.
		\]
		This semidefinite form in $y$ is traceless, so it vanishes.
		All mixed blocks thus lie in the radical as well. Since
		$BP=-PB$ and $B^2=P^2=\operatorname{proj}_E$, we have
		\[
		q(B)=-M:P-N:B,\qquad q(P)=M:P+N:B .
		\]
		Semidefiniteness forces both values to vanish. The matrices $B,P$
		span the traceless symmetric matrices on $E$. Hence, with
		$G=\operatorname{proj}_E$ in these coordinates,
		\[
		q(T)=q\left(\frac{G:T}{2}G\right)=\frac{q(G)}4(G:T)^2 .
		\]
		Transforming back as above proves the claim.
	\end{proof}
	
	On the displayed plane, $M=P$ and $N=-B$ give the exceptional
	form $q(T)=(\tr T)^2$. In the next lemma we vary the equator to
	show that a positive semidefinite symbol of the stated form
	vanishes identically.
	
	Here and in Section~\ref{ep:diagonal}, $\alpha,\beta$ denote
	multi-indices in derivative formulas, with $\alpha!=\prod_{j=1}^3\alpha_j!$.
	For a homogeneous polynomial $M(h)=\sum_{|\alpha|=k}M_\alpha h^\alpha$
	with real $6\times6$ coefficients and a smooth matrix symbol $S(\xi)$
	on $V$, define for $T,W\in\mathcal E$
	\[
	\mathcal C(M,S;\xi)[T,W]=
	\sum_{|\alpha|=k} M_\alpha:(T\,\partial_\xi^\alpha S(\xi)\,W).
	\]
	The contraction uses the matrix product $A:B$ defined above,
	including for nonsymmetric matrices. We extend forms on real
	tensors sesquilinearly when testing Hermitian positivity, with
	conjugation in the first argument.
	
	\begin{lemma}\label{ep:test}
		Let $k\ge1$, $G\in\mathcal E\setminus\R C_0$, and let $M,N$ be homogeneous
		matrix polynomials of degree $k$ satisfying
		\[
		M^{\mathsf T}=(-1)^k M,\qquad N^{\mathsf T}=(-1)^k N,\qquad
		\Div_h(C_0 M(h)F)=0\quad(F\in V).
		\]
		If for every unit $\xi$ the Hermitian matrix of
		\begin{equation}\label{ep:angular}
			(-\mathrm i)^k\{\mathcal C(M,RGR;\xi)-\mathcal C(N,R;\xi)\}
		\end{equation}
		is positive semidefinite, then $M=N=0$.
	\end{lemma}
	
	\begin{proof}
		Write $H(\xi)$ for~\eqref{ep:angular}. Transposing a product in the trace
		pairing interchanges its real arguments and contributes $(-1)^k$. The factor
		$(-\mathrm i)^k$ therefore makes $H$ Hermitian.
		For even $k\ge2$ and unit $n$, integrate in $\xi\in S^2$ against the
		nonnegative weight
		\[
		w_k(\xi\cdot n),\qquad
		w_2(t)=\delta(t),\qquad w_k(t)=|t|^{k-3}\quad(k\ge4).
		\]
		For every smooth degree-zero $S$ and $|\alpha|=k$,
		\begin{equation}\label{ep:angular-id}
			\int_{S^2}w_k(\xi\cdot n)\,\partial^\alpha S(\xi)\,\mathrm d\xi
			=4\pi b_k n^\alpha\mathcal K_S(n),\qquad
			b_2=1,\quad b_k=2(k-3)!\quad(k\ge4).
		\end{equation}
		For a homogeneous distribution $A$ of degree $-2$ in $\R^3\setminus\{0\}$
		occurring below, the sphere integral of $\partial_j A$ is zero. Indeed, test
		$\partial_j A$ against a nonzero nonnegative radial cutoff $\chi(|\xi|)$
		supported in $1<|\xi|<2$. In polar coordinates the result is the sphere
		integral times $\int\chi(r)\,\mathrm dr/r$. After integration by parts the radial
		factor is $\int\chi'(r)\,\mathrm dr=0$. These polar-coordinate formulas hold also for
		the delta derivatives because $n\cdot\omega$ is a smooth coordinate at the
		equator and $\delta^{(j)}(rt)=r^{-1-j}\delta^{(j)}(t)$ for $r>0$.
		
		Apply this observation to $A=w_k^{(l)}(n\cdot\xi)\partial^\beta S(\xi)$ with
		$|\beta|=k-l-1$, $0\le l<k$. Its degree is $(k-3-l)-(k-l-1)=-2$. Each step
		transfers one derivative to the weight, contributing a factor $-n_j$. Since
		$k$ is even, the total factor is $n^\alpha$. Now $w_k^{(k)}=b_k\delta''$,
		so~\eqref{ep:circle} proves~\eqref{ep:angular-id}.
		
		For odd $k$, $H$ is purely imaginary and skew under transpose. Positivity and
		zero diagonal give $H=0$.
		Let $k$ be even and suppose $H\ne0$. For each $n$ the integral
		\[
		Q_n=\int_{S^2}w_k(\xi\cdot n) H(\xi)\,\mathrm d\xi
		\]
		is positive semidefinite. By~\eqref{ep:angular-id}, its restriction to real
		arguments is $4\pi b_k(-1)^{k/2}$ times~\eqref{ep:algebra} with $B=\mathsf K(n)$, $P=\mathsf K_G(n)$, $M=M(n)$ and $N=N(n)$. For every $\xi\perp n$ on
		the sphere we have
		\[
		\ker Q_n\subset\ker H(\xi).
		\]
		Indeed a zero quadratic value of the integral forces vanishing on the support
		of the nonnegative weight by continuity. For $k=2$ this support is the
		equator, and for $k\ge4$ it is the whole sphere.
		The function $n\mapsto\tr_V(G\mathsf K(n))$ has mean zero by
		Lemma~\ref{ep:matrices}. If it had finitely many zeros, it would have
		a strict constant sign on their connected complement in $S^2$,
		contradicting the zero mean. Thus infinitely many axes give trace
		zero. By~\eqref{cl:response}, a nonzero entry of $H$ is a
		homogeneous rational function whose denominator is nonzero on
		$S^2$. If $H$ vanishes on an equator, homogeneity gives a linear
		factor $n\cdot\xi$ of the numerator. The degree of the numerator
		therefore bounds the number of such equators.
		Choose $n_0$ with $\tr_V(G\mathsf K(n_0))=0$ and $H(\xi_0)\ne0$ for some
		$\xi_0\perp n_0$. Thus $Q_{n_0}\ne0$. Lemma~\ref{ep:matrices} gives
		\[
		\tr_V(C_0\mathsf K(n_0))=0,\qquad
		\tr_V(C_0\mathsf K_G(n_0))=\tr_V(G\mathsf K(n_0))=0 .
		\]
		Since $\mathsf K(n_0)\ne0$ and $Q_{n_0}\ne0$, the second
		alternative of Lemma~\ref{ep:pencil} with $J=C_0$ gives linear
		independence of $\mathsf K(n_0)$ and $\mathsf K_G(n_0)$.
		For $n$ near $n_0$ let $\mathcal U_n$ be their span at $n$, and
		let $J(n)$ be the orthogonal projection of $C_0$ onto
		$\mathcal U_n^\perp$ in the trace pairing. Independence persists
		near $n_0$, so $J(n)$ varies continuously. Since $J(n_0)=C_0>0$,
		we can choose an open patch about $n_0$ on which
		\[
		J(n)>0,\qquad J(n):\mathsf K(n)=J(n):\mathsf K_G(n)=0,\qquad Q_n\ne0 .
		\]
		These are the hypotheses needed to apply Lemma~\ref{ep:pencil}
		throughout the patch.
		
		For even $k$ all the matrices of the forms are real. By Lemma~\ref{ep:pencil},
		each $Q_n$ on this patch has range a line in $\mathcal E$, generated by a
		positive semidefinite $J_n$ with $\operatorname{ran} J_n=\operatorname{ran}\mathsf K(n)$ in $V$. For $n$ linearly
		independent of $n_0$, put
		\[
		\xi(n)=\frac{n_0\times n}{|n_0\times n|}.
		\]
		For $n(s)=n_0\cos s+(\xi_0\times n_0)\sin s$ and small $s>0$, we have
		$\xi(n(s))=\xi_0$. Continuity at any such $n(s)$ gives a nonempty open subset
		on which $H(\xi(n))\ne0$. The kernel inclusion above applied to
		both equators yields
		\[
		\{0\}\ne\operatorname{ran}H(\xi(n))
		\subset\operatorname{ran} Q_n\cap\operatorname{ran} Q_{n_0}
		=\R J_n\cap\R J_{n_0}.
		\]
		Thus $J_n$ is a nonzero multiple of $J_{n_0}$. Passing from the
		lines in $\mathcal E$ to the ranges in $V$ gives
		\[
		\operatorname{ran}\mathsf K(n)=\operatorname{ran}J_n
		=\operatorname{ran}J_{n_0}=\operatorname{ran}\mathsf K(n_0).
		\]
		The ranges on this open patch therefore span a two-dimensional
		subspace. Lemma~\ref{ep:matrices} gives their span as $V$, of
		dimension six. This contradiction proves $H=0$ in both parities.
		
		For even $k$ apply~\eqref{ep:angular-id} to the zero form. For odd $k$, first
		extend the identity by homogeneity to $\xi\ne0$, differentiate in $\xi_j$ and
		apply~\eqref{ep:angular-id} at the even order $k+1$. This inserts a factor
		$n_j$, which we can take nonzero. In either case, suppressing $n$ as above,
		\[
		M:(T P W)=N:(T B W)\qquad (T,W\in\mathcal E).
		\]
		Choosing $T=xx^{\mathsf T}$ and $W=yy^{\mathsf T}$ gives
		\[
		(x^{\mathsf T}M y)(x^{\mathsf T}P y)=(x^{\mathsf T}N y)(x^{\mathsf T}B y).
		\]
		At a direction where $B,P$ are independent we have
		$\operatorname{rank}B\ge2$, since $B\ne0$ and $\tr_V(C_0 B)=0$ with
		$C_0>0$. Thus the bilinear polynomial $x^{\mathsf T}By$ is irreducible.
		Indeed, homogeneity in $x$ and $y$ separately would force any
		nontrivial factorization to be a linear form in $x$ times one in $y$,
		giving rank one. Independence excludes divisibility of $x^{\mathsf T}Py$
		by $x^{\mathsf T}By$. The product identity therefore forces
		$x^{\mathsf T}My=a\,x^{\mathsf T}By$ for a scalar $a$, and cancellation
		gives $N=aP$. These identities extend to every direction by
		Lemma~\ref{ep:matrices} and continuity, with
		$a=(M:\mathsf K)/(\mathsf K:\mathsf K)$. For odd $k$, skew symmetry
		of $M$ and symmetry of $B\ne0$ force $a=0$.
		
		For even $k$, extend the quotient $a$ to $\R^3\setminus\{0\}$ by
		the same formula. It is smooth of degree $k+3$. For fixed
		$F\in V$ put $E_F=\mathsf K F=\varepsilon(u_F)$ and $\sigma_F=C_0 E_F$ as in
		Lemma~\ref{ep:matrices}. By equilibrium of $E_F$ and $M F=a E_F$,
		\[
		\Div \sigma_F=0,\qquad \sigma_F\nabla a=0 .
		\]
		Let $p=3/(k+3)$ and $\psi_\epsilon(s)=(s^2+\epsilon^2)^{p/2}$ for
		$\epsilon>0$. Then
		\[
		\Div\big(\psi_\epsilon(a)\sigma_F u_F\big)
		=\psi_\epsilon(a)\,\sigma_F:E_F .
		\]
		The term involving $\psi_\epsilon'$ vanishes identically by $\sigma_F\nabla
		a=0$. Integrate over $1<|h|<2$ and let $\epsilon\downarrow0$. The estimate
		$0\le\psi_\epsilon(a)-|a|^p\le\epsilon^p$ gives uniform convergence in the
		volume and boundary integrals. The limiting flux $|a|^p\sigma_F u_F$ has
		degree $3-3-2=-2$. The two boundary integrals therefore cancel, giving
		\[
		\int_{1<|h|<2}|a(h)|^p\, (C_0 E_F):E_F\,\mathrm dh=0 .
		\]
		Sum over a basis of $V$. Since $C_0>0$ and $\mathsf K$ is nowhere zero, $a=0$
		throughout the annulus. Homogeneity gives $M=N=0$ everywhere.
	\end{proof}
	
	Fix $k,G$ as in Lemma~\ref{ep:test} and write $H_{k,G}(M,N;\xi)$
	for the form in~\eqref{ep:angular}. Use the Euclidean norms of the
	coefficient arrays of $M,N$ and the Hilbert--Schmidt norm of
	$T\in\mathcal E_\C$. For some $\eta>0$ and every pair satisfying
	the linear hypotheses of the lemma,
	\[
	\min_{|\xi|=1,\ \|T\|_{\mathrm{HS}}=1}H_{k,G}(M,N;\xi)[T,T]
	\le -\eta(\|M\|+\|N\|).
	\]
	Indeed, the minimum is continuous in $(M,N)$ by compactness of the
	two unit spheres. On $\|M\|+\|N\|=1$ it is strictly negative by
	the lemma. If this set is nonempty, compactness in the coefficient
	space gives a negative maximum $-\eta$. Homogeneity then gives
	the bound for all pairs, including the zero pair. If only the zero
	pair satisfies the hypotheses, any $\eta>0$ works.
	
	\subsection{Diagonal expansions and infinite positive and negative indices}\label{ep:diagonal}
	
	We apply the sign test at the first order at which one of two
	kernels has a nonzero coefficient along the diagonal. We expand
	the analytic kernel in a Taylor series and the kernel containing
	the $L^2$ strain variations in the sense of distributions.
	
	\begin{proof}[Proof of Lemma~\ref{ep:index}]
		Fix $0\ne\ell\in\mathcal N$.
		Use a connected ball $O\Subset U$ about $x_0$ so small that $Z$ is continuous
		there and both signs persist. In particular $Z(x)\notin\R C_0$ throughout $O$.
		Let $\mathsf E(x),\dot{\mathsf E}(x):\R^p\to V$ be the matrices with columns
		$E_i(x),\dot E_i(x)$, respectively.
		By~\eqref{tn:factorial}, the columns of $\mathsf E$ are real analytic
		in the interior. The columns of $\dot{\mathsf E}$ belong to $L^2$.
		The following kernels are the product of the two strain matrices,
		contracted with $\lambda=\Pi^*\ell$, and its variation along $Z$.
		The derivative exists in $L^2(\Omega\times\Omega)$ by the product
		rule, since
		$\|f(x)g(y)\|_{L^2(\Omega\times\Omega)}=\|f\|_2\|g\|_2$
		for scalar factors. Explicitly,
		\begin{equation}\label{ep:kernels}
			\begin{aligned}
				M(x,y)&=\mathsf E(x)\lambda \mathsf E(y)^{\mathsf T},\\
				N(x,y)&=\dot{\mathsf E}(x)\lambda \mathsf E(y)^{\mathsf T}
				+\mathsf E(x)\lambda \dot{\mathsf E}(y)^{\mathsf T}.
			\end{aligned}
		\end{equation}
		For $\mathsf U=M,N$, let $\mathsf U_j(x,h)$ denote the homogeneous
		term of degree $j$ in the expansion of $\mathsf U(x,x+h)$ in $h$.
		For $N$ we define the coefficients distributionally in $x$.
		The two products in~\eqref{ep:kernels} give
		\[
		\int \zeta(x)N(x,x+h)\,\mathrm dx
		=\int\zeta(x)\dot{\mathsf E}(x)\lambda \mathsf E(x+h)^{\mathsf T}\,\mathrm dx
		+\int\zeta(y-h)\mathsf E(y-h)\lambda \dot{\mathsf E}(y)^{\mathsf T}\,\mathrm dy
		\]
		for $\zeta\in C_c^\infty(O)$ and small $h$. All $h$-derivatives
		act on smooth factors, so the integral is smooth in $h$.
		For $\mathsf U=M,N$ and $\zeta\in C_c^\infty(O)$ we thus define
		\[
		\langle\mathsf U_j(\cdot,h),\zeta\rangle
		=\left.\frac1{j!}\frac{\mathrm d^j}{\mathrm dt^j}
		\int\zeta(x)\mathsf U(x,x+th)\,\mathrm dx\right|_{t=0}.
		\]
		For $|\gamma|=k$, the coefficient $N_{k,\gamma}$ of $h^\gamma$ in $N_k(x,h)$ satisfies
		\[
		\langle N_{k,\gamma},\zeta\rangle
		=\frac{1}{\gamma!}\sum_{i,j=1}^p\lambda_{ij}
		\int_O\!\left(
		\zeta\dot E_i\otimes\partial^\gamma E_j
		+(-1)^k\partial^\gamma(\zeta E_i)\otimes\dot E_j
		\right)\,\mathrm dx .
		\]
		In the second integral the shift $y-h$ gives the factor $(-1)^k$.
		The derivatives act on $E_j$ in the first term and on $\zeta E_i$
		in the second.
		Since $\mathsf E$ is bounded on $\overline O$ and $\lambda$ is
		symmetric, the constant term satisfies
		\[
		N_0=\dot{\mathsf E}\lambda\mathsf E^{\mathsf T}
		+\mathsf E\lambda\dot{\mathsf E}^{\mathsf T}
		\in L^2(O;\mathcal E).
		\]
		Differentiating~\eqref{tn:derivative} along $Z$ and
		using $\lambda=\Pi^*\ell$ and $\ell\perp A(\mathcal D)$ gives
		\[
		\int_O N_0:W\,\mathrm dx=\ell\cdot AW=0
		\qquad(W\in C_c^\infty(O;\mathcal E)),
		\]
		so $N_0=0$ on $O$.
		
		The transpose identity $\mathsf U(x,y)^{\mathsf T}=\mathsf U(y,x)$ gives
		\[
		\int\zeta(x)\mathsf U(x,x+th)^{\mathsf T}\,\mathrm dx
		=\int\zeta(y-th)\mathsf U(y,y-th)\,\mathrm dy .
		\]
		Taking the coefficient of $t^j$ yields
		\[
		\langle\mathsf U_j(\cdot,h)^{\mathsf T},\zeta\rangle
		=(-1)^j\sum_{i=0}^j
		\frac{\langle\mathsf U_i(\cdot,h),(h\cdot\nabla)^{j-i}\zeta\rangle}{(j-i)!}.
		\]
		The common sign comes from the two shifts by $-th$. If all lower
		coefficients vanish on a ball containing $\operatorname{supp}\zeta$,
		only $i=j$ survives. Thus $\mathsf U_j^{\mathsf T}=(-1)^j\mathsf U_j$
		there in distributions.
		For $M$ the first nonzero term satisfies
		$\Div_h(C_0 M_j(x,h)F)=0$ for every $F$.
		Indeed $M(x,y)^{\mathsf T}F$ is a combination of the strains $E_i(y)$ with
		coefficients constant in $y$. Take the term of degree $j-1$ in its equilibrium
		equation for $j\ge1$ and use the transpose identity. The case $j=0$ is
		automatic.
		We next show that $M$ has a nonzero coefficient of finite order.
		The vectors $\mathsf E(x)^{\mathsf T}F$ for $x\in O$, $F\in V$ span
		$\R^p$. Indeed, a vector $c$ orthogonal to all of them satisfies
		\[
		\sum_{i=1}^p c_i E_i(x)=0\quad(x\in O)
		\ \Longrightarrow\
		\varepsilon\left(\sum_{i=1}^p c_i u_{C_0,g_i}\right)=0
		\quad\text{in }\Omega
		\]
		by analyticity and connectedness. For $u=\sum_i c_i u_{C_0,g_i}$
		the identity
		\[
		\partial_j\partial_k u_l
		=\partial_j\varepsilon(u)_{kl}
		+\partial_k\varepsilon(u)_{jl}
		-\partial_l\varepsilon(u)_{jk}=0
		\]
		shows that $u$ is affine with skew-symmetric gradient.
		Its trace is rigid, so $c=0$ by the quotient basis in
		Section~\ref{ep:data}. If $M$ vanished on
		$O\times O$, then
		\[
		0=F:M(x,y)G=(\mathsf E(x)^{\mathsf T}F)^{\mathsf T}
		\lambda(\mathsf E(y)^{\mathsf T}G)
		\qquad(x,y\in O,\ F,G\in V)
		\]
		would give $\lambda=0$, contradicting the choice of $\lambda$.
		Analyticity in $y$ therefore gives a least $\nu\ge0$ for which
		$M_\nu(x,\cdot)\ne0$ at some $x\in O$.
		Shrink to a ball $O'\Subset O$ on which $M_\nu(x,\cdot)$ is nonzero
		at each point.
		
		To read off the first surviving coefficient, extend the real
		polarization of $q_\ell$ to a Hermitian form $q_\ell^{\C}$.
		We conjugate the first argument in Hermitian forms and complex
		$L^2$ products. Distributional pairings remain bilinear.
		For real $T,W\in\mathcal E$, complex-valued test functions
		$\phi,\psi\in C_c^\infty(O'';\C)$ on a subball $O''\subset O'$, and a unit vector $\xi$, put
		\[
		T_n=e^{\mathrm i n\xi\cdot x}\phi T,\qquad W_n=e^{\mathrm i n\xi\cdot x}\psi W.
		\]
		For $0\le k\le\nu$, assume $M_j=N_j=0$ on $O''$ for all $j<k$.
		Define the distribution-valued form $\mathsf H_k$ and the limit
		it represents by the following identities.
		\begin{equation}\label{ep:limit}
			\begin{aligned}
				\mathsf H_k(x,\xi)
				&=(-\mathrm i)^k\{\mathcal C(M_k(x,\cdot),R Z(x) R;\xi)
				-\mathcal C(N_k(x,\cdot),R;\xi)\},\\
				\lim_{n\to\infty} n^kq_\ell^{\C}(T_n,W_n)
				&=\langle \mathsf H_k(\cdot,\xi)[T,W],\overline\phi\psi\rangle .
			\end{aligned}
		\end{equation}
		These are the same two contributions as in~\eqref{ep:q}.
		For the first term, \eqref{cl:response} gives
		\[
		R(\xi)Z(x)R(\xi)=-\left.\frac{\mathrm d}{\mathrm dt}
		R_{C_0+tZ(x)}(\xi)\right|_{t=0}.
		\]
		In $\mathcal C$ we differentiate this expression only with respect
		to $\xi$, keeping $Z(x)$ fixed.
		The second term involves the variation $N$ of the strain product.
		The distributional pairing in~\eqref{ep:limit} is bilinear, with
		test function $\overline\phi\psi$. At order zero,
		$\mathcal C(M,S;\xi)[T,W]=M:(T S(\xi)W)$. We keep the amplitudes
		and frequencies fixed in the estimates.
		
		We first expand $\mathcal P(e^{\mathrm i n\xi\cdot x}f)$ for smooth $f$. For every
		$f\in C_c^\infty(\Omega;V_\C)$ and integer $l\ge0$ we claim
		\begin{equation}\label{ep:osc}
			\mathcal P(e^{\mathrm i n\xi\cdot x}f)
			= e^{\mathrm i n\xi\cdot x}
			\sum_{|\alpha|\le l}\frac{(-\mathrm i)^{|\alpha|}}{n^{|\alpha|}\alpha!}
			(\partial^\alpha R)(\xi)\,\partial_x^\alpha f+O_{L^2}(n^{-l-1}).
		\end{equation}
		To see this put $D_x=-\mathrm i\nabla$ and $a(\eta)F=\Gamma(\eta)^{-1}F\eta$.
		The displacement equation is $\Gamma(D_x)u=-\mathrm i L_{D_x}^{\mathsf T} (e^{\mathrm i
			n\xi\cdot x}f)$.
		Use the compactly supported trial displacement
		\[
		-\mathrm i n^{-1} e^{\mathrm i n\xi\cdot x}
		\sum_{|\alpha|\le l} n^{-|\alpha|}\frac{\partial^\alpha a(\xi)}{\alpha!}D_x^\alpha f .
		\]
		Conjugating $D_x$ by the exponential replaces it by $n\xi+D_x$.
		For $a_l(\eta)=\sum_{|\alpha|\le l}(\partial^\alpha a)(\xi)
		\eta^\alpha/\alpha!$, the identities $L_\eta a(\eta)=R(\eta)$
		and $\Gamma(\eta)a(\eta)=L_\eta^{\mathsf T}$ imply
		\[
		\begin{aligned}
			L_{\xi+\eta}a_l(\eta)
			&=\sum_{|\alpha|\le l}\frac{\partial^\alpha R(\xi)}{\alpha!}\eta^\alpha
			+O(|\eta|^{l+1}),\\
			\Gamma(\xi+\eta)a_l(\eta)-L_{\xi+\eta}^{\mathsf T}
			&=O(|\eta|^{l+1}).
		\end{aligned}
		\]
		Both polynomial remainders vanish to order at least $l+1$ at $\eta=0$.
		Substitute $D_x/n$ for $\eta$ and apply to $f$. The first remainder
		is $O_{L^2}(n^{-l-1})$. In the displacement equation the second
		carries an extra factor $n$, so the residual is the exponential
		times a finite sum of fixed smooth amplitudes with coefficients
		$O(n^{-l})$.
		For each such amplitude $b$ the identity
		\[
		e^{\mathrm i n\xi\cdot x} b=\frac{1}{\mathrm i n}
		\left(\xi\cdot\nabla(e^{\mathrm i n\xi\cdot x}b)-e^{\mathrm i n\xi\cdot x}\xi\cdot\nabla b\right)
		\]
		gives an $H^{-1}$ bound of order $n^{-1}$. If $v_n$ is the
		difference between the exact and trial displacements, both have
		zero trace. By~\eqref{tn:korn} and coercivity,
		\[
		\|\varepsilon(v_n)\|_2
		\le L\|\mathscr L_{C_0}v_n\|_{H^{-1}}
		\le L n^{-l-1}.
		\]
		This proves~\eqref{ep:osc}.
		In particular the $L^2$ norm of the left side of~\eqref{ep:osc} off
		$\operatorname{supp} f$ is $O(n^{-l-1})$ for every fixed $l$.
		
		For the polarized first term of~\eqref{ep:q} insert~\eqref{ep:osc} in both
		factors.
		We expand the smooth compactly supported stresses. Since $Z\in L^\infty$,
		the $L^2$ errors pair with uniformly bounded $L^2$ functions.
		In the coordinates $(x,h=y-x)$, differentiation in the first argument at fixed $y$
		is $\partial_x-\partial_h$, and in the second it is $\partial_h$.
		Consequently every mixed derivative of $M$ of total order below $k$ vanishes
		on the diagonal, and at $|\alpha|+|\beta|=k$,
		\[
		(\partial_1^\alpha\partial_2^\beta M)(x,x)
		=(-1)^{|\alpha|}(\partial_h^{\alpha+\beta} M)(x,x+h)|_{h=0}.
		\]
		Thus all terms of order $k$ containing a derivative of $\phi$ or $\psi$ vanish.
		The signs $\mathrm i^{|\alpha|}(-\mathrm i)^{|\beta|}(-1)^{|\alpha|}$ give
		$(-\mathrm i)^k$.
		For each $|\gamma|=k$ the factorials combine as
		\[
		\sum_{\alpha+\beta=\gamma}
		\frac{\partial^\alpha R(\xi)\,Z(x)\,\partial^\beta R(\xi)}
		{\alpha!\,\beta!}
		=\frac{\partial_\xi^\gamma(R Z(x) R)(\xi)}{\gamma!}.
		\]
		This gives the first term of~\eqref{ep:limit}, with $Z(x)$ acting
		as a bounded multiplier.
		
		The remaining two polarized terms, with the minus sign suppressed, are
		\[
		\sum_{ij}\lambda_{ij}\left\{
		\langle T_n \dot E_i,\mathcal P(W_n E_j)\rangle
		+\langle \mathcal P(T_n E_i),W_n \dot E_j\rangle\right\}.
		\]
		Here the $L^2$ pairing is Hermitian. In each term expand only the factor with
		$E_i$ or $E_j$.
		In the second term the exponentials cancel before integration by
		parts. For $|\alpha|=l$ the transferred derivative is defined by
		\[
		\int_{O''}\partial^\alpha(\overline\phi\,T E_i):
		\big((\partial^\alpha R)(\xi)\,\psi W\dot E_j\big)\,\mathrm dx
		=(-1)^l\left\langle
		\partial^\alpha(\psi W\dot E_j),
		(\partial^\alpha R)(\xi)\,\overline\phi\,T E_i\right\rangle .
		\]
		Here $(\partial^\alpha R)(\xi)$ is symmetric and constant in space.
		The right side pairs a distribution with a smooth test function. The factor
		$(-1)^l$ changes $\mathrm i^l$ to $(-\mathrm i)^l$.
		Thus the order $l$ terms before the overall minus sign are obtained by pairing
		$\overline\phi$ with
		\[
		(-\mathrm i)^l\sum_{|\alpha|=l}
		\frac{1}{\alpha!}
		\left.\partial_h^\alpha
		\big(N(x,x+h)\psi(x+h)\big)\right|_{h=0}
		:\big(T\,\partial^\alpha R(\xi)\,W\big).
		\]
		To identify the surviving term, apply the product rule in
		the sense of distributions in $x$ on $O''$. For $0\le l\le k$,
		\[
		\left.\frac{1}{l!}\frac{\mathrm d^l}{\mathrm dt^l}
		\big(N(x,x+th)\psi(x+th)\big)\right|_{t=0}
		=\sum_{j=0}^l N_j(x,h)
		\frac{(h\cdot\nabla)^{l-j}\psi(x)}{(l-j)!}.
		\]
		Since $N_j=0$ for $j<k$, this expression vanishes for $l<k$
		and equals $N_k(x,h)\psi(x)$ for $l=k$.
		This proves~\eqref{ep:limit}. The terms involving $Z$ and the
		distributional coefficients of $N$ enter the formula additively.
		
		On each nonempty ball $B_0\Subset O'$ we construct a fixed real
		$\phi\in C_c^\infty(B_0)$, $T\in\mathcal E_\C$, a unit $\xi$
		and an order $k\le\nu$ such that
		\[
		W_n^\circ=e^{\mathrm i n\xi\cdot x}\phi T,\qquad
		q_\ell^\C(W_n^\circ,W_n^\circ)=-d\,n^{-k}+o(n^{-k}),\qquad d>0 .
		\]
		Formula~\eqref{ep:limit} applies to complex $T$ by sesquilinearity.
		
		If $\nu=0$, choose a point in $B_0$. For $E\in V$ set $T=E\otimes E$.
		The leading value is
		\[
		\mathsf H_0(x,\xi)[T,T]=(E:M_0(x)E)\,(Z(x)R(\xi)E):R(\xi)E .
		\]
		At the chosen point there is an open set of $E$ for which the last factor
		takes opposite signs at two fixed frequencies.
		Choose unit $\xi_\pm$ and amplitudes $a_\pm$ giving strict
		opposite signs. By openness we may take $\xi_+,\xi_-$ independent.
		Because $\Gamma(\xi_\pm)$ are invertible, we may perturb the
		amplitudes while preserving the two strict inequalities and then
		rescale one amplitude to obtain
		\[
		\xi_-\cdot\Gamma(\xi_+)a_+=\xi_+\cdot\Gamma(\xi_-)a_-\ne0 .
		\]
		Indeed each side is a nonzero linear functional of its amplitude,
		and a nonzero real rescaling preserves the sign of a quadratic form.
		We now seek a single symmetric matrix $E\in V$ satisfying
		$E\xi_\pm=\Gamma(\xi_\pm)a_\pm$ for both signs.
		The map $E\mapsto(E\xi_+,E\xi_-)$ on $V$ has kernel
		$\R(\xi_+\times\xi_-)^2$, since a symmetric matrix annihilating
		both directions has range in their common orthogonal line. Hence
		its image has dimension five. Since
		$\xi_-\cdot E\xi_+=\xi_+\cdot E\xi_-$ for every $E\in V$,
		the image is contained in, and hence equals, the hyperplane
		\[
		\{(u_+,u_-)\in\R^3\times\R^3:\xi_-\cdot u_+=\xi_+\cdot u_-\}.
		\]
		The chosen pair $u_\pm=\Gamma(\xi_\pm)a_\pm$ belongs to this
		hyperplane. Any preimage $E$ satisfies
		$R(\xi_\pm)E=a_\pm\odot\xi_\pm$ by~\eqref{cl:response}.
		Both strict inequalities persist on an open set of matrices $E\in V$.
		Since $E\mapsto E:M_0E$ is a nonzero quadratic form, we can choose
		$E$ in this set with $E:M_0E\ne0$. For one of the two frequencies
		the leading value is then negative on a smaller ball.
		Choose a nonzero real-valued test function $\phi$ supported in that ball.
		
		Suppose $\nu\ge1$. Set
		$k=\min(\{\nu\}\cup\{j:1\le j<\nu,\ N_j|_{B_0}\ne0\})$,
		where $N_j|_{B_0}\ne0$ means that some coefficient is a nonzero
		distribution on $B_0$. All lower terms of both kernels vanish there.
		For $\phi\in C_c^\infty(B_0;\R)$ put
		$N_\phi=\langle N_k(\cdot,h),\phi^2\rangle$, a polynomial with
		the prescribed transpose parity.
		
		If $k<\nu$, select a nonzero scalar distribution $T_0$ among the
		coefficients of the entries of $N_k$. Choose a real
		$\zeta\in C_c^\infty(B_0)$ with $\langle T_0,\zeta\rangle\ne0$
		and a real cutoff $\chi\in C_c^\infty(B_0)$ equal to one on
		$\operatorname{supp}\zeta$. Since
		\[
		4\langle T_0,\zeta\rangle
		=\langle T_0,(\chi+\zeta)^2\rangle-
		\langle T_0,(\chi-\zeta)^2\rangle ,
		\]
		at least one of the choices $\phi=\chi\pm\zeta$ gives $N_\phi\ne0$
		by distributional pairing. Here $M_k=0$, so the divergence constraint of
		Lemma~\ref{ep:test} holds automatically. The transpose parity
		holds because the lower coefficients vanish on $B_0$.
		Applying that lemma to $(0,N_\phi)$ with any $G\notin\R C_0$
		gives a negative leading value in~\eqref{ep:limit} for some
		unit $\xi$ and some $T\in\mathcal E_\C$.
		
		If $k=\nu$, fix $x_*\in B_0$, $G=Z(x_*)$ and $M_*=M_\nu(x_*,\cdot)\ne0$. Let
		$\eta$ be the constant after Lemma~\ref{ep:test}. Choose $\phi$ of unit $L^2$
		norm supported so near $x_*$ that, uniformly for unit $\xi,T$,
		\[
		\left| \langle \mathsf H_\nu(\cdot,\xi)[T,T],\phi^2\rangle
		- H_{\nu,G}(M_*,N_\phi;\xi)[T,T]\right|
		\le \frac{1}{2}\eta\|M_*\|.
		\]
		Indeed, the terms containing $N_\phi$ cancel exactly, and the remaining
		integrand is jointly continuous in $x,\xi,T$. For this fixed $\phi$,
		the quantitative bound gives unit $\xi,T$ for which the second
		expression is at most $-\eta(\|M_*\|+\|N_\phi\|)$. Consequently
		$\langle\mathsf H_\nu(\cdot,\xi)[T,T],\phi^2\rangle
		\le -\eta\|M_*\|/2-\eta\|N_\phi\|<0$.
		With $\phi,\xi,T$ fixed, we let $n\to\infty$ in~\eqref{ep:limit}.
		
		Finally take any number $b\ge1$ of balls with disjoint closures in $O'$.
		Write $W_{j,n}^\circ,d_j,k_j$ for the choices on the $j$th ball.
		Let $W_{j,n}$ be the real or imaginary part of $W_{j,n}^\circ$
		with the smaller value of $q_\ell$. Since
		\[
		q_\ell(\operatorname{Re}W_{j,n}^\circ)
		+q_\ell(\operatorname{Im}W_{j,n}^\circ)
		=q_\ell^\C(W_{j,n}^\circ,W_{j,n}^\circ),
		\]
		the selected value is at most $-d_j n^{-k_j}/4$ for large $n$.
		Denote the real polarization of $q_\ell$ by $B_\ell$ and set
		$G^{(n)}_{ij}=B_\ell(W_{i,n},W_{j,n})$.
		By~\eqref{ep:osc} with $l=\nu$, each $\mathcal P(W_{j,n}E_i)$ is
		a term supported in the corresponding ball plus an $L^2$ remainder
		of order $n^{-\nu-1}$. This holds for either part because
		$\mathcal P$ is real. The supported terms and $W_{j,n}\dot E_i$
		are bounded in $L^2$. Disjointness therefore gives, by~\eqref{ep:q},
		\[
		\sum_{i\ne j}|G^{(n)}_{ji}|=O(n^{-\nu-1})
		<\frac{d_j}4 n^{-k_j}\le -G^{(n)}_{jj}
		\qquad(1\le j\le b)
		\]
		for large $n$, since $k_j\le\nu$ and $b$ is fixed.
		For $c\in\R^b\setminus\{0\}$, symmetry and
		$2|c_ic_j|\le c_i^2+c_j^2$ give
		\[
		q_\ell\Big(\sum_j c_j W_{j,n}\Big)
		\le\sum_j\left(G^{(n)}_{jj}+\sum_{i\ne j}|G^{(n)}_{ji}|\right)c_j^2<0 .
		\]
		Thus the fields are independent and span a negative subspace of
		dimension $b$. Applying the argument
		to $-\ell$ proves $i_+(q_\ell)=\infty$.
	\end{proof}
	
	\subsection{Smooth pairs above the threshold}\label{ep:smooth}
	
	When $\mathcal R_\alpha(Z)<M$, we can smooth the difference direction
	and impose the sign condition in a ball disjoint from the support of
	the smoothed field. This argument also works at $\alpha=1$.
	
	\begin{proposition}\label{ep:strict}
		For the data map in Section~\ref{ep:data}, let $r=\dim\mathcal Y$.
		Suppose that a nonzero $Z\in X_K\cap C^{0,\alpha}(\Omega;\mathcal E)$
		satisfies $D\mathscr F(C_0)[Z]=0$ and $\mathcal R_\alpha(Z)<M$.
		There is a fixed $W\in C_c^\infty(\operatorname{int}K;\mathcal E)$
		with $\|W\|_X=1$, $D\mathscr F(C_0)[W]=0$ and
		$\mathcal R_\alpha(W)<M$. There is also a real analytic curve
		$H(t)$ through zero in a fixed subspace of
		$C_c^\infty(\operatorname{int}K;\mathcal E)$ of dimension at most
		$r+1$ such that,
		for every sufficiently small $t\ne0$, the media
		$C_\pm(t)=C_0+H(t)\pm tW$ are distinct, admissible and satisfy
		\[
		\mathscr F(C_+(t))=\mathscr F(C_-(t)),\qquad
		\max_\pm\|C_\pm(t)-C_0\|_{C^k(\overline\Omega)}
		=O_k(|t|)\quad(k\ge0).
		\]
	\end{proposition}
	
	\begin{proof}
		Normalize $Z$ in $X$ and extend by zero using~\eqref{tn:zero-extension}.
		We first approximate $Z$ uniformly by fields with H\"older seminorm
		at most $[Z]_\alpha$. Write $\|\cdot\|$ for the operator norm on $V$.
		For $s>0$ and $A\in\mathcal E$ define
		\[
		P_s(A)=(1-s/\|A\|)_+A\quad(A\ne0),\qquad P_s(0)=0.
		\]
		If $A,B\in\mathcal E$ satisfy $a=\|A\|\ge b=\|B\|>s$, then
		\[
		\|P_s(A)-P_s(B)\|
		\le (1-s/a)\|A-B\|+s(a-b)/a\le\|A-B\|.
		\]
		For $a\ge b$ and $b\le s$ use $(a-s)_+\le a-b$.
		Thus $[P_s(Z)]_\alpha\le[Z]_\alpha$ and
		$\|P_s(Z)-Z\|_X\le s$. Since $Z=0$ on $\partial K$, the set
		$\{\|Z\|\ge s\}$ is compactly contained in $\operatorname{int}K$.
		Mollifying with a nonnegative kernel of mass one and a radius
		tending to zero small enough to keep the support in
		$\operatorname{int}K$ gives smooth fields $Z_s$ with
		$Z_s\to Z$ uniformly and $[Z_s]_\alpha\le[Z]_\alpha$.
		
		Let $L=D\mathscr F(C_0)$. Lift a basis of the image of
		$C_c^\infty(\operatorname{int}K;\mathcal E)$ under $L$ to obtain
		a linear right inverse $R_L$ on this image with values in that
		test space. Put $Z'_s=Z_s-R_LLZ_s$. Since the range of $R_L$ is
		a fixed finite-dimensional space of smooth fields, we have
		\[
		LZ'_s=0,\qquad
		\|Z'_s-Z_s\|_{C^{0,\alpha}}\le c\|LZ_s\|_{\mathcal Y}\longrightarrow0 .
		\]
		Consequently $\|Z'_s\|_X\to1$ and
		$\limsup_{s\downarrow0}[Z'_s]_\alpha\le[Z]_\alpha$. The strict bound
		on $\mathcal R_\alpha(Z)$ lets us fix $Z'=Z'_s\ne0$ with
		$\mathcal R_\alpha(Z')<M$.
		
		The support of $Z'$ is compactly contained in the nonempty
		bounded open set $\operatorname{int}K$. Choose a ball
		$U\Subset\operatorname{int}K\setminus\operatorname{supp}Z'$.
		Put $F_i=e_i\otimes e_i$ for the first two coordinate vectors
		and $G=F_1\otimes F_1-F_2\otimes F_2$.
		Choose $r+1$ linearly independent real-valued test functions in
		$C_c^\infty(U;\R)$. Since $\dim\mathcal Y=r$, their span contains
		a nonzero $\psi$ with $L(\psi G)=0$.
		For sufficiently small $\eta\ne0$, the field
		\[
		W=\frac{Z'+\eta\psi G}{\|Z'+\eta\psi G\|_X}
		\]
		belongs to $\ker L$, retains the strict bound and satisfies
		the sign condition at any point in $U$ where $\psi\ne0$.
		Use the single curve in Proposition~\ref{ep:local} for $W$.
		The difference $2tW$ has quotient $\mathcal R_\alpha(W)<M$,
		and the bounds in every $C^k$ norm follow from those for $H(t)$.
	\end{proof}
	
	\subsection{Completion of the proofs of Theorems~\ref{thm:dichotomy} and~\ref{thm:list}}\label{fw:converse}
	
	\begin{proof}[Proof of $\mathrm{(iii)}\Rightarrow\mathrm{(i)}$ in Theorem~\ref{thm:dichotomy}]
		Suppose $m_{\mathrm{ker}}\le M<\infty$. Fix any finite-dimensional
		$\mathcal G\subset\mathcal F$ and $\delta>0$. Take a unit minimizer
		$Z$ from Proposition~\ref{fw:geometry}. If $M=m_{\mathrm{ker}}$,
		choose a ball $U\Subset\operatorname{int}K$ about a maximizer
		of $\|Z(\cdot)\|_{\mathcal L(V)}$, possible by~\eqref{fw:decay}.
		Apply Theorem~\ref{thm:threshold} with
		$\delta'=\min\{\delta,\delta_0\}$ and $t=c\delta'$.
		The resulting $C^{0,\alpha}$ media have $d<\delta$, equal
		boundary forms on $\mathcal G$ and difference $2tZ$ of quotient
		$m_{\mathrm{ker}}=M$.
		
		If $M>m_{\mathrm{ker}}$, apply Proposition~\ref{ep:strict} with
		$\Pi=I$ to $Z$. For each prescribed $k$ take $t\ne0$ small
		enough that both $C^k$ norms of the perturbations are below
		$\delta$. In either case, taking $\mathcal G$ to be the span of
		any proposed finite family of boundary displacements contradicts~\textup{(iii)}.
	\end{proof}
	
	\begin{proof}[Completion of the proof of Theorem~\ref{thm:list}]
		Take $\mathscr F=\mathscr M_{\mathcal H}$ as in
		Section~\ref{ep:data}. Its target has dimension $r\le m$.
		At $M=m_{\mathcal H}$ take a unit minimizer $Z$ with the
		stated signs and a ball $U\Subset\operatorname{int}K$ about
		$x_0$. Proposition~\ref{ep:local} at $t=c\delta$ gives
		difference $2c\delta Z$ of quotient $M$. The $C^1$ bound for
		the zero extension of the midpoint perturbation and
		$Z\in C^{0,\alpha}$ give the asserted $C^{0,\alpha}$ bounds.
		If $M>m_{\mathcal H}$ any minimizer satisfies the strict bound
		in Proposition~\ref{ep:strict}, which gives \textup{(iii)}.
	\end{proof}
	
	\section{Sharp estimates for finite boundary energy measurements}\label{qt:section}
	
	\subsection{Counting real scalar measurements}
	
	We use the quadratic form order on $\mathcal E$, so that
	$G\preceq H$ means $((H-G)E):E\ge0$ for all $E\in V$.
	Fix $0<c_-<c_+$ and consider the class of backgrounds
	\[
	\mathcal C=\{C\in\mathcal E:c_-I_V\preceq C\preceq c_+I_V\}.
	\]
	For $C\in\mathcal C$, let $\Delta(C)$ denote the truncated
	distance to $\Psi$ defined in Section~\ref{intro:count}. Write
	$D=D\Lambda_C$ and $D_h[S]=\langle D[S]h,h\rangle$.
	Admissibility and $d$ refer to
	this background. The quantities $m_{\mathcal H}$,
	$\gamma_{\mathcal H}(M)$ and $\gamma_{\mathcal H}^{\mathrm{nl}}(M,\delta)$
	are also evaluated at $C$. We display the dependence on $C$ in
	$m_{\mathrm{ker}}(C)$, $m_{\mathrm u}(C,M)$ and
	$m_{\mathrm{Lip}}(C,M)$ when needed. All other parameters remain
	fixed. The positive constant $L$ may increase from line to line.
	
	Fix $C$ and $M\ge m_{\mathrm{all}}$. Repeating a boundary displacement leaves
	the maximum in~\eqref{fw:dichotomy} unchanged. Writing
	$\operatorname{card}\mathcal H$ for the number of distinct boundary displacements,
	we obtain from Theorem~\ref{thm:list}\textup{(i)}
	\[
	m_{\mathrm{Lip}}(M)
	=\min\{\operatorname{card}\mathcal H:m_{\mathcal H}>M\},
	\]
	with $\min\varnothing=+\infty$.
	
	The minimum number of measurements for Lipschitz stability equals the
	right limit of the minimum number for uniqueness. More precisely,
	\[
	m_{\mathrm u}(M)\le m_{\mathrm{Lip}}(M)
	=\lim_{\eta\downarrow0}m_{\mathrm u}(M+\eta).
	\]
	Indeed, a family $\mathcal H$ giving uniqueness at $M+\eta$ must satisfy
	$m_{\mathcal H}\ge M+\eta$ by Theorem~\ref{thm:list}(iii).
	It therefore gives Lipschitz stability at $M$. Conversely, if
	$m_{\mathrm{Lip}}(M)$ is finite, choose a family $\mathcal H$ of
	minimum cardinality giving stability at $M$. By Theorem~\ref{thm:list}(i) we have $m_{\mathcal H}>M$.
	The same family gives stability and hence uniqueness at $M+\eta$
	for $0<\eta<m_{\mathcal H}-M$.
	Thus $m_{\mathrm u}(M+\eta)=m_{\mathrm{Lip}}(M)$ for all sufficiently
	small $\eta>0$. If $m_{\mathrm{Lip}}(M)=+\infty$, the first
	implication gives $m_{\mathrm u}(M+\eta)=+\infty$ for every $\eta>0$.
	
	By Theorem~\ref{thm:dichotomy}, $m_{\mathrm u}$ is finite on
	$[m_{\mathrm{all}},m_{\mathrm{ker}})$. It is nondecreasing there
	because the admissible sets grow with $M$. Being integer valued,
	it has only finitely many jumps on each compact subinterval.
	Thus the two minima differ precisely when
	$\lim_{\eta\downarrow0}m_{\mathrm u}(M+\eta)>m_{\mathrm u}(M)$. At and above
	a finite $m_{\mathrm{ker}}$ both are infinite.
	
	The scale $\ell_M$ from Section~\ref{intro:local} gives a geometric
	comparison with cell averages of the stiffness field. For large $M$, at most
	$LM^{3/\alpha}$ grid cubes $Q$ of diameter $2^{-1/\alpha}\ell_M$
	meet $K$, and each lies in $\Omega$. For a nonzero admissible
	difference $S$, take $x_*$ with $\|S(x_*)\|_{\mathcal L(V)}=\|S\|_X$
	and a cube $Q_*$ containing $x_*$. Writing $S_Q$ for the average
	of $S$ on $Q$, we have
	\[
	\|S_{Q_*}-S(x_*)\|_{\mathcal L(V)}
	\le [S]_\alpha(\operatorname{diam}Q_*)^\alpha
	\le \frac12\|S\|_X,\] \[
	\max_Q\|S_Q\|_{\mathcal L(V)}\le\|S\|_X
	\le 2\max_Q\|S_Q\|_{\mathcal L(V)} .
	\]
	Thus the cell averages give a bi-Lipschitz embedding of any
	collection of pairwise admissible media into a space of dimension
	at most $21LM^{3/\alpha}$ with the maximum norm on the averages.
	This comparison holds for every background. Outside $\Psi$, boundary
	energy measurements attain the same order. For $C\in\Psi$ and
	$M\ge m_{\mathrm{ker}}$, every finite family admits distinct
	admissible media arbitrarily close to $C$ with identical measured
	energies.
	
	For each family $\mathcal H$, $\gamma_{\mathcal H}^{\mathrm{nl}}(M,\delta)$
	is nonincreasing in $\delta$ since the set of pairs grows with
	the radius. By~\eqref{fw:limit-constant} and~\eqref{fw:sup-gamma},
	\[
	\sup_{\mathcal H}\sup_{0<\delta\le c_-/2}
	\gamma_{\mathcal H}^{\mathrm{nl}}(M,\delta)
	=\sup_{\mathcal H}\gamma_{\mathcal H}(M)
	=\gamma_{\mathrm{full}}(C,M).
	\]
	Taking reciprocals gives
	\begin{equation}\label{qt:optconstant}
		\mathcal L_{\mathrm{opt}}(C,M)
		=\frac{1}{\gamma_{\mathrm{full}}(C,M)}
		\qquad(C\in\mathcal C),
	\end{equation}
	with $1/0=+\infty$. The formula covers both attained and unattained
	infima over families $\mathcal H$ and radii $\delta>0$.
	
	\begin{theorem}\label{qt:count}
		\leavevmode
		\begin{enumerate}
			\item
			For each finite $M\ge m_{\mathrm{all}}$, the function
			$C\mapsto\gamma_{\mathrm{full}}(C,M)$ is Lipschitz on $\mathcal C$
			with a constant independent of $M$. Its zero set is
			$\{C\in\mathcal C\cap\Psi:m_{\mathrm{ker}}(C)\le M\}$.
			On each compact subset of its positivity set, a single finite family
			of normalized real boundary displacements gives~\eqref{fw:dichotomy} with the same
			$\delta>0$ and $\gamma_M>0$ for all backgrounds in that subset.
			
			\item
			There are constants $c,L,M_0>0$, depending only on
			$c_-,c_+,\Omega,K,\alpha$ and the boundary norm, such that for all
			$C\in\mathcal C\setminus\Psi$ and $M\ge M_0$,
			\begin{align}
				cM^{3/\alpha}&\le m_{\mathrm u}(C,M)\le m_{\mathrm{Lip}}(C,M)
				\le LM^{3/\alpha},\label{qt:distance-count}\\
				\frac{c}{\Delta(C)}e^{cM^{1/\alpha}}&\le\mathcal L_{\mathrm{opt}}(C,M)
				\le\frac{L}{\Delta(C)}e^{LM^{1/\alpha}}.\label{qt:distance-constant}
			\end{align}
			For each such $C$ and $M$, set
			$b(C,M)=c\Delta(C)e^{-LM^{1/\alpha}}$.
			There is a family $\mathcal H_{C,M}$ of at most $LM^{3/\alpha}$
			normalized real boundary displacements such that
			\begin{equation}\label{qt:works}
				\max_{h\in\mathcal H_{C,M}}|W_{C_1}(h)-W_{C_2}(h)|
				\ge b(C,M)\|S\|_X
			\end{equation}
			for every admissible pair with $d<b(C,M)$.
			For any $\delta>0$, the lower bound in~\eqref{qt:distance-constant}
			also holds for every $L_0>0$ such that
			\[
			\|S\|_X\le L_0\|\Lambda_{C_1}-\Lambda_{C_2}\|_{\mathrm{op}}
			\]
			for all admissible pairs with $d<\delta$.
		\end{enumerate}
	\end{theorem}
	
	The same construction gives both lower bounds. We impose vanishing
	moment conditions on perturbations supported in disjoint balls of
	radius comparable to $M^{-1/\alpha}$. The resulting subspace has
	dimension comparable to $M^{3/\alpha}$, which gives a lower bound
	on the number of scalar boundary measurements. The exponentially
	small norm of
	the linearized boundary map restricted to this subspace yields
	an exponential lower bound for the optimal Lipschitz constant.
	Near $\Psi$, we refine this estimate to obtain the factor
	$\Delta(C)^{-1}$. For the upper bounds, we recover Fourier values
	on a grid and estimate the error in passing to nonlinear data.
	For fixed $C\notin\Psi$, the lower bound in~\eqref{qt:distance-constant}
	applies to every measurement family and grows exponentially in
	$M^{1/\alpha}$.
	
	\begin{proof}[Proof of Theorem~\ref{qt:count}\textup{(i)}]
		The solution estimate and Lemma~\ref{tn:two-point} give
		\[
		\|(D\Lambda_C-D\Lambda_{C'})[Z]\|_{\mathrm{op}}
		\le L\|C-C'\|_{\mathcal L(V)}\|Z\|_X\qquad(C,C'\in\mathcal C).
		\]
		Indeed, subdivide the segment from $C$ to $C'$ in the convex
		class $\mathcal C$ into steps of length at most $c_-/2$.
		Minimizing over the same compact set $\mathcal Z_M$ for each
		background gives the Lipschitz estimate. Attainment and
		\eqref{main:exceptional} identify the zero set.
		
		Let $\mathcal K$ be a nonempty compact subset of the positivity set.
		For each $(C,Z)\in\mathcal K\times\mathcal Z_M$, polarization gives
		a normalized real boundary displacement $h$ with $\langle D\Lambda_C[Z]h,h\rangle\ne0$.
		By continuity, the same $h$ works on an open neighborhood.
		A finite subcover gives a family $\mathcal H$ for which
		\[
		\gamma=\min_{(C,Z)\in\mathcal K\times\mathcal Z_M}
		\max_{h\in\mathcal H}|\langle D\Lambda_C[Z]h,h\rangle|>0 .
		\]
		The solution estimate in Section~\ref{tn:well-posed} gives a
		uniform bound for the constant in~\eqref{fw:energy-remainder},
		\[
		A_0\le A_*:=\frac{6}{c_-}\sup_{C\in\mathcal C}\Theta_C^2<\infty .
		\]
		Since $\gamma_{\mathcal H}(M)\ge\gamma$ at each $C\in\mathcal K$,
		\eqref{fw:limit-constant} gives the assertion with
		$\delta=\min\{c_-/2,\gamma/(2A_*)\}$ and $\gamma_M=\gamma/2$.
	\end{proof}
	
	\subsection{Exponential instability of the full linearized map}\label{qt:instability}
	
	On a compact interior set, products of background strains admit
	exponentially accurate polynomial approximations. We construct
	a space of admissible perturbations that annihilate the polynomial
	part. This yields exponential instability for the full linearized
	boundary map. For general instability estimates based on smoothing,
	see~\cite[Section~1.1]{KRS}.
	
	\begin{proposition}\label{qt:weak}
		For all sufficiently large $M$ there is a linear space
		$\mathcal W_M\subset C_c^\infty(\operatorname{int}K;\mathcal E)$
		of dimension at least $cM^{3/\alpha}$ such that every $Z\in\mathcal W_M$
		satisfies
		\begin{equation}\label{qt:weak-bound}
			\begin{aligned}
				\|Z\|_{C^{0,\alpha}}&\le M\|Z\|_X,\\
				\|D\Lambda_{C}[Z]\|_{\mathrm{op}}&\le Le^{-cM^{1/\alpha}}\|Z\|_X .
			\end{aligned}
		\end{equation}
		The constants and the spaces may be chosen uniformly over any bounded
		class of constant backgrounds with a common coercivity bound
		$C\succeq c_-I_V$ for some $c_->0$.
	\end{proposition}
	
	\begin{proof}
		We impose the moment conditions on the coefficients of translates
		of a common profile. This leaves the profile free to depend on
		a nearby exceptional background. For $C\in\mathcal C$ and
		$f,g\in\mathcal F$ use the strain product $\mathscr E_C(f,g)$
		in~\eqref{tn:derivative} on the closure of the ball
		$B_{\rm in}=B_{r_K/2}(x_K)$ defined just after~\eqref{fw:inradius}
		in Section~\ref{fw:geometry-sec}. By~\eqref{tn:factorial}, its
		derivatives of order $j$ there are bounded by
		$LA^jj!\|f\|_{\mathcal F}\|g\|_{\mathcal F}$. Indeed, the product
		rule contributes the factorial sum $(j+1)j!$, and $j+1$ is absorbed
		by increasing $L,A$. This holds also for complex symmetric constant
		backgrounds in a bounded class with a common coercivity bound on
		the real part.
		
		Fix a nonnegative integer $n$. Choose a closed cube $Q$ of side
		$\ell$ centered at $x_K$ inside $B_{\rm in}$, so small that
		$A\sum_i|x_i-(x_K)_i|\le1/2$ on $Q$. Taylor's formula along the
		segment from $x_K$ to $x$ gives a polynomial $P_n$ of total degree
		at most $n$ with
		\begin{equation}\label{qt:polynomial-error}
			\|\mathscr E_C(f,g)-P_n\|_{L^\infty(Q)}
			\le L2^{-n}\|f\|_{\mathcal F}\|g\|_{\mathcal F}.
		\end{equation}
		Indeed the multinomial formula bounds the directional derivative
		of order $j$ by $Lj!(A\sum_i|x_i-(x_K)_i|)^j$ times $\|f\|_{\mathcal F}\|g\|_{\mathcal F}$.
		
		Fix a real $G\in C_c^\infty(B_1(0);\mathcal E)$ of unit sup norm.
		Divide $Q$ into $(n+2)^3$ congruent cubes with centers $x_j$,
		$1\le j\le(n+2)^3$. Set $r=\ell/(3(n+2))$ and consider the
		space of fields with real coefficients $a_j$ satisfying the
		following moment conditions.
		\begin{equation}\label{qt:profiles}
			Z(x)=\sum_j a_j G((x-x_j)/r),\qquad
			\sum_j a_j x_j^\nu=0\quad (|\nu|\le n).
		\end{equation}
		For multi-indices $\beta,\nu$ the relation $\beta\le\nu$
		is componentwise, and $\binom{\nu}{\beta}=\prod_i\binom{\nu_i}{\beta_i}$.
		Using the same profile and scale at all centers gives, for $|\nu|\le n$,
		\[
		\begin{aligned}
			\int_Q x^\nu Z(x)\,\mathrm dx
			&=r^3\sum_j a_j\int_{B_1}(x_j+ry)^\nu G(y)\,\mathrm dy\\
			&=r^3\sum_{\beta\le\nu}\binom{\nu}{\beta}r^{|\beta|}
			\left(\sum_j a_j x_j^{\nu-\beta}\right)\int_{B_1} y^\beta G(y)\,\mathrm dy=0.
		\end{aligned}
		\]
		Disjoint supports give $\|Z\|_X=\max_j|a_j|$, so the map from the
		coefficient space to the fields is injective. The dimension of the
		space of fields is at least
		\[
		(n+2)^3-\binom{n+3}{3}
		=\frac56(n+2)^3+\frac{n+2}6 .
		\]
		At every point at most one summand contributes to the gradient,
		so the zero extension has Lipschitz seminorm at most
		$r^{-1}[G]_1\|Z\|_X$. Interpolating this estimate with the bound
		$2\|Z\|_X$ for differences gives
		\[
		[Z]_\alpha\le 2^{1-\alpha}(r^{-1}[G]_1)^\alpha\|Z\|_X
		\le L(n+2)^\alpha\|Z\|_X .
		\]
		The constant is uniform for profiles with a common bound on $[G]_1$.
		
		The polynomial $P_n$ pairs to zero with $Z$. Equations
		\eqref{tn:derivative}, \eqref{tn:trace-pairing} and
		\eqref{qt:polynomial-error} therefore give
		\begin{equation}\label{qt:moment-response}
			|\langle D\Lambda_C[Z]f,g\rangle|
			\le L2^{-n}\|Z\|_X\|f\|_{\mathcal F}\|g\|_{\mathcal F}.
		\end{equation}
		Take $n=\lfloor \eta M^{1/\alpha}\rfloor$ with a sufficiently small
		fixed $\eta>0$, then take $M$ large enough that
		$1+L(n+2)^\alpha\le M$ and $n\ge(\eta/2)M^{1/\alpha}$.
		With this choice of $n$, let $\mathcal W_M$ be the space
		defined by~\eqref{qt:profiles}. This gives \eqref{qt:weak-bound}
		with the claimed dimension. Keeping $G$ fixed gives a common
		space for the entire class.
	\end{proof}
	
	\begin{proof}[Proof of the lower bound for $m_{\mathrm u}$ in Theorem~\ref{qt:count}\textup{(ii)}]
		For $M\ge M_0$ sufficiently large, every element of the space
		$\mathcal W_M$ in Proposition~\ref{qt:weak} satisfies~\eqref{tn:relative}.
		Applying~\eqref{fw:dimension} from Step~1 of the proof of
		Proposition~\ref{fw:affine} gives
		\[
		m_{\mathrm{Lip}}(M)\ge m_{\mathrm u}(M)
		\ge\dim\mathcal W_M\ge cM^{3/\alpha}\qquad(M\ge M_0).
		\]
		The dimension and the relative bound involve only the chosen
		cube and profile. The Borsuk--Ulam argument uses only continuity, so this
		lower bound holds for arbitrary continuous scalar observations
		giving local uniqueness, at every positive radius and every
		background, including those in $\Psi$. On the bounded range
		$m_{\mathrm{all}}\le M<M_0$, Proposition~\ref{fw:affine} gives
		$m_{\mathrm u}(M)\ge21$. Decreasing $c$ gives
		$m_{\mathrm u}(M)\ge c(M-1)^{3/\alpha}$ for all $M\ge m_{\mathrm{all}}$.
		
		The same dimension bound controls $m_{\mathcal H}$ for a prescribed
		family $\mathcal H=(h_j)_{j=1}^m$. For $m\ge1$, take
		$M=\max\{M_0,((m+1)/c)^{\alpha/3}\}$.
		Then $\dim\mathcal W_M>m$, so $D\mathscr M_{\mathcal H}(C)$
		has a nonzero kernel on $\mathcal W_M$. Hence
		$m_{\mathcal H}\le M\le 1+L(m+1)^{\alpha/3}$.
	\end{proof}
	
	\begin{proof}[Proof of the lower bound for $\mathcal L_{\mathrm{opt}}$ in Theorem~\ref{qt:count}\textup{(ii)}]
		We refine~\eqref{qt:moment-response} near $\Psi$.
		By Section~\ref{cl:acoustic-def}, $\Psi$ is relatively closed in
		the positive definite cone. If
		$C\in\mathcal C$ and $\Delta(C)<\min\{1,c_-/2\}$, a minimizing
		sequence in the operator norm eventually lies in
		$\{G:(c_-/2)I_V\preceq G\preceq2c_+ I_V\}$. Compactness gives a
		nearest $C_*=C_A\in\Psi$ in this enlarged class.
		
		In~\eqref{qt:profiles} take $G=G_A$ from the proof of
		Proposition~\ref{fw:geometry}. For the same fixed $\varphi$ we have
		\[
		G_A\in C_c^\infty(B_1;\mathcal E),\qquad
		\|G_A\|_\infty=1,\qquad [G_A]_{1,\R^3}\le C_\varphi .
		\]
		Each $B_r(x_j)$ lies in $Q\subset K$, so the scaling formula
		in that proof gives
		\[
		D\Lambda_{C_*}\left[G_A\left(\frac{\cdot-x_j}{r}\right)\right]=0 .
		\]
		Thus $\mathcal W_M\subset\ker D\Lambda_{C_*}$. We choose
		$\mathcal W_M$ for each $C_*$. The dimension bound, the relative
		H\"older bound and~\eqref{qt:moment-response} are uniform in $C_*$.
		
		By Proposition~\ref{fw:geometry}\textup{(i)} we may choose $M_0$
		large enough that
		\[
		\sup_{C_*\in\Psi}m_{\mathrm{ker}}(C_*)
		\le 1+2^{1-\alpha}C_\varphi^\alpha r_K^{-\alpha}\le M_0 .
		\]
		Part~(i) of Theorem~\ref{qt:count} then gives
		$\gamma_{\mathrm{full}}(C,M)=0$ for $C\in\mathcal C\cap\Psi$
		and $M\ge M_0$. For $0<\Delta(C)<\min\{1,c_-/2\}$, put
		$d_*=\|C-C_*\|_{\mathcal L(V)}=\Delta(C)$ and $J=(C-C_*)/d_*$.
		Fix $Z\in\mathcal W_M$ and $f,g\in\mathcal F$. Vary the background
		while keeping the profile $G_A$ fixed, and set
		\[
		F(z)=\langle D\Lambda_{C_*+zJ}[Z]f,g\rangle .
		\]
		By the series in Lemma~\ref{tn:two-point}, $F$ is holomorphic
		on a neighborhood of $|z|\le r_0$ for some $0<r_0<\min\{1,c_-/4\}$
		uniform in the enlarged class. On this disk,
		$\operatorname{Re}(C_*+zJ)\succeq(c_-/4)I_V$ since $\|J\|_{\mathcal L(V)}=1$.
		The derivative formula extends
		complex bilinearly by the same weak identities. Choosing $Q$
		from the outset for these bounds, \eqref{qt:moment-response}
		holds throughout the disk. Since $F(0)=0$, Schwarz's lemma gives
		\[
		|F(d_*)|\le (d_*/r_0)\sup_{|z|\le r_0}|F(z)|
		\le Ld_*2^{-n}\|Z\|_X\|f\|_{\mathcal F}\|g\|_{\mathcal F}
		\qquad(0<d_*\le r_0/2).
		\]
		If $\Delta(C)\ge r_0/2$, Proposition~\ref{qt:weak} gives the
		exponential bound with the factor $\Delta(C)$ after increasing $L$,
		since $1\le 2\Delta(C)/r_0$.
		For a unit field in the corresponding space, take the supremum
		over $\|f\|_{\mathcal F}=\|g\|_{\mathcal F}=1$. Increasing $M_0$ if necessary, we obtain
		the following estimate for all $C\in\mathcal C$ and $M\ge M_0$.
		\begin{equation}\label{qt:joint-small}
			\gamma_{\mathrm{full}}(C,M)\le L\Delta(C)e^{-cM^{1/\alpha}} .
		\end{equation}
		For $C\notin\Psi$, combining \eqref{qt:joint-small} with
		\eqref{qt:optconstant} gives the lower bound in
		\eqref{qt:distance-constant}. The same lower bound applies to any
		local Lipschitz constant $L_0$ for the full nonlinear map. Indeed,
		for $Z\in\mathcal Z_M$ the pair $(C+tZ,C)$ is admissible for all
		sufficiently small $t>0$, so
		\[
		1\le L_0\left\|\frac{\Lambda_{C+tZ}-\Lambda_C}{t}\right\|_{\mathrm{op}}
		\longrightarrow L_0\|D\Lambda_C[Z]\|_{\mathrm{op}}
		\qquad(t\downarrow0).
		\]
		Minimizing over $Z$ gives $1\le L_0\gamma_{\mathrm{full}}(C,M)$.
	\end{proof}
	
	\subsection{Mixed spectral functionals and the tangent space of the exceptional family}\label{qt:tangent-sec}
	
	At an exceptional background the mixed spectral functionals defined
	below span a space of dimension 20 at each nonzero real frequency.
	The factor $\Delta(C)^{-1}$ in the inverse estimate comes from
	a first-order obstruction. For every nonzero normal variation,
	the system~\eqref{qt:compensation} for the correction to the kernel
	generator is inconsistent at some frequency.
	For independent real $k,n$, let $\Pi_\pm=\Pi_\pm(C;k,n)$ denote
	the spectral projectors of the companion matrix~\eqref{cl:companion}
	for the upper and lower half-planes, respectively. Thus
	\[
	\operatorname{ran}\Pi_\pm
	=\bigoplus_{\pm\operatorname{Im}z>0}\mathcal V_z,\qquad
	\dim\operatorname{ran}\Pi_\pm=3,
	\]
	since the roots of the real characteristic polynomial occur in
	nonreal conjugate pairs.
	The projectors depend real analytically on the stiffness and the independent
	pair, by the local resolvent contour formula. On compact sets of these
	parameters the two spectral groups are uniformly separated and the
	projectors and roots are bounded.
	
	For independent $k,n\in\R^3$ and fixed $v,w\in\C^6$, we call
	\[
	\ell_C(G)=Q_G(\Pi_+v,\Pi_-w),\qquad G\in\mathcal E_\C ,
	\]
	a \emph{mixed spectral functional}. Here $Q_G$ and the projectors are evaluated
	at $(k,n)$. For $C_*=C_A\in\Psi$, let $T_{C_*}\Psi$ denote the
	space of velocities of smooth curves in $\Psi$ through $C_*$.
	We seek the variations $H\in\mathcal E_\C$ for which we can continue
	a generator of the common kernel to first order. More precisely, for each real
	$k\ne0$ we require a correction $G_1(k)\in\mathcal E_\C$
	such that
	\begin{equation}\label{qt:compensation}
		\ell_{C_*}(G_1(k))
		+\big(\partial_C\ell_{C_*}[H]\big)(B_A(k))=0
	\end{equation}
	for every real $n$ independent of $k$ and every $v,w\in\C^6$.
	The correction $G_1(k)$ must work for all $n,v,w$ at that
	frequency. When it exists, it is unique modulo the common kernel.
	The derivative is extended complex linearly in $H$.
	
	\begin{lemma}\label{qt:tangent}
		Let $C_*=C_A\in\Psi$. For each real $k\ne0$, the mixed spectral functionals
		at $C_*$, taken over all $n,v,w$ as above, have common kernel
		$\C B_A(k)$. A variation $H\in\mathcal E_\C$ admits a correction
		as in~\eqref{qt:compensation} at every real frequency $k\ne0$
		if and only if $H\in(T_{C_*}\Psi)_\C$.
	\end{lemma}
	
	\begin{proof}
		\proofheading{Step 1.}
		At an isotropic background there is one distinct root in each
		half-plane. The assertion about the kernel follows from
		Lemma~\ref{lem:trace-free} and the observation after it.
		In the notation of Section~\ref{cl:full-rank},
		$\mathsf T'\mathsf U_R=\mathsf U_R\mathsf T$ implies
		$\Pi'_\pm\mathsf U_R=\mathsf U_R\Pi_\pm$ by~\eqref{cl:projector}.
		For a frequency $k$ at $C_A$ the corresponding isotropic
		frequency is $A^{\mathsf T}k$. The invertible map $A^{\mathsf T}$
		carries any three distinct planes through $k$ to three distinct
		planes through $A^{\mathsf T}k$. Since
		$Q'_{\mathcal T_A G}(\mathsf U_A v,\mathsf U_A w)=Q_G(v,w)$,
		the common kernel on these three planes is
		\[
		\mathcal T_A\big(\C B(A^{\mathsf T}k)\big)=\C B_A(k)
		\]
		by~\eqref{ex:symbol}. This line is independent of the triple.
		For a smooth curve $C(t)=C_{A(t)}$ in $\Psi$ with $C(0)=C_*$,
		the normalized parameters are smooth by Section~\ref{cl:invisible}.
		Differentiating $\ell_{C(t)}(B_{A(t)}(k))=0$ gives
		\eqref{qt:compensation} with
		\[
		H=C'(0),\qquad G_1(k)=\left.\frac{\mathrm d}{\mathrm dt}
		B_{A(t)}(k)\right|_{t=0}.
		\]
		This correction is independent of the plane. Complex linearity
		extends the assertion to $(T_{C_*}\Psi)_\C$.
		
		For the converse fix $A$ at $C_*$. Put
		$\widetilde H=\mathcal T_A^{-1}H$ and
		$\widetilde G_1=\mathcal T_A^{-1}G_1(k)$. Then
		\[
		\begin{aligned}
			\mathcal T_A^{-1}(C_*+tH)&=C_{\rm iso}+t\widetilde H,\\
			\mathcal T_A^{-1}(B_A(k)+tG_1(k))
			&=B(A^{\mathsf T}k)+t\widetilde G_1 ,
		\end{aligned}
		\]
		where $C_{\rm iso}$ has moduli $\lambda',\mu'$ from~\eqref{gen:exceptional-family}.
		The same fixed change of variables transports the differentiated
		functionals. As $n$ ranges over all real vectors independent of $k$,
		$A^{\mathsf T}n$ ranges over all real vectors independent of
		$A^{\mathsf T}k$. Thus $\widetilde G_1$ satisfies the transformed
		system for every such direction. The congruence maps $\Psi$ onto
		itself, so it transports tangent spaces as well. A common positive
		rescaling of the elasticity tensor and its variation leaves
		$\mathsf T$ unchanged along the path.
		We work at $\mu=1$, $a=\lambda+2>4/3$. For the converse we use
		the following pairwise hypothesis. For each unit $k$ and each
		pair of distinct planes represented by unit vectors $n\perp k$,
		a common correction satisfies~\eqref{qt:compensation} for every
		mixed spectral functional on either plane. The correction may
		depend on the pair.
		\medskip
		\noindent\proofheading{Step 2.}
		Fix $k,n$ as above. For a candidate correction $G$ set
		$\mathsf T_t=\mathsf T(C_*+tH)$, $\mathsf T=\mathsf T_0$ and
		$Q_t=Q_{B(k)+tG}$. Write $\Pi_\pm(t)$ for the projectors of
		$\mathsf T_t$ defined by continuing the two contours from $t=0$.
		The argument applies to complex $H$ as well, since the contours
		avoid the spectrum for small $t$. On this plane~\eqref{qt:compensation}
		is equivalent to
		\begin{equation}\label{qt:matrix-jet}
			\mathcal A_{\mathsf T_t}^{6}(Q_t)=O(t^2).
		\end{equation}
		Indeed, the mixed block vanishes at $t=0$. Its derivative is the
		left side of~\eqref{qt:compensation}, so the condition is precisely
		\[
		Q_t(\Pi_+(t)v,\Pi_-(t)w)=O(t^2)\qquad(v,w\in\C^6).
		\]
		In bases continued by $\Pi_\pm(t)$, the mixed restrictions of
		$\mathcal A_{\mathsf T_t}$ remain invertible. On a diagonal block
		at $t=0$ write $N_z=(\mathsf T-zI)|_{\mathcal V_z}$, $z=\pm\mathrm i$.
		Here $N_z^2=0$ by~\eqref{tk:strain-image}, so
		\[
		\mathcal A_{\mathsf T}^3(Y)=
		(N_z^{\mathsf T})^3Y-3(N_z^{\mathsf T})^2YN_z
		+3N_z^{\mathsf T}YN_z^2-YN_z^3=0
		\]
		on that block. Analyticity gives $\mathcal A_{\mathsf T_t}^3=O(t)$
		there, and squaring gives $O(t^2)$. This proves the equivalence.
		For an invertible change of basis $\mathsf U$,
		\[
		\mathcal A_{\mathsf U^{-1}\mathsf T_t\mathsf U}
		(\mathsf U^{\mathsf T}Q_t\mathsf U)
		=\mathsf U^{\mathsf T}\mathcal A_{\mathsf T_t}(Q_t)\mathsf U .
		\]
		In a basis making $\mathsf T_t$ block diagonal to first order,
		discarding its off-diagonal blocks changes it by $O(t^2)$.
		The sixth power in~\eqref{qt:matrix-jet} is polynomial in the
		matrix entries, so this changes the tested form by $O(t^2)$ as well.
		On the mixed block the sixth power at $t=0$ is invertible.
		Hence the coefficient of $t$ in that block of the transformed
		form must vanish.
		
		We construct the basis to first order on the two generalized eigenspaces at $t=0$.
		For $z=\pm\mathrm i$ put $p=p_z=n+zk$ and $d_z=2z$.
		A dot denotes differentiation at $t=0$. Define a matrix $\mathsf X$
		on the direct sum $\mathcal V_{\mathrm i}\oplus\mathcal V_{-\mathrm i}$
		by the following formulas on each summand.
		\[
		\mathsf R_z=-\frac{I}{d_z}-\frac{\mathsf T+zI}{d_z^2},\qquad
		\mathsf Xv=-\mathsf R_z\dot{\mathsf T}v
		-\mathsf R_z^2\dot{\mathsf T}N_zv\quad(v\in\mathcal V_z).
		\]
		In the following calculation $\equiv$ denotes equality modulo
		$\mathcal V_z$. Since $(\mathsf T+zI)^2$ vanishes on $\mathcal V_{-z}$,
		\[
		(\mathsf T-zI)\mathsf R_z
		=I-\frac{(\mathsf T+zI)^2}{d_z^2}\equiv I .
		\]
		Using $N_z^2=0$ we obtain, for $v\in\mathcal V_z$,
		\[
		(\mathsf T-zI)\mathsf Xv\equiv
		-\dot{\mathsf T}v-\mathsf R_z\dot{\mathsf T}N_zv
		=-\dot{\mathsf T}v+\mathsf X N_zv .
		\]
		Thus the coefficient of $t$ in
		\[
		(I+t\mathsf X)^{-1}\mathsf T_t(I+t\mathsf X)
		=\mathsf T+t(\dot{\mathsf T}+\mathsf T\mathsf X-\mathsf X\mathsf T)+O(t^2)
		\]
		preserves each summand, as required.
		
		Recall $U_z(b),V_z,\rho_b$ from~\eqref{cl:chain} with $m=1$.
		Put $K_0=\Gamma_{C_*}(k)$, $J_y=(0,K_0^{-1}y)$ and $E_z(b)=p_z\odot b$.
		For fixed $(u,v)$, write $\mathsf T_t(u,v)=(v,w(t))$.
		Differentiating the lower block equation in~\eqref{cl:companion} gives
		\[
		K_0 w'(0)=-\Gamma_H(n)u-\Gamma'_H(n)[k]v-\Gamma_H(k)w(0).
		\]
		For $U_z(b)$ we have $u=b-\rho_b k$, $v=zu+\rho_b p$ and
		$w(0)=zv+\rho_b zp$ by~\eqref{cl:chain-strain}. Substituting these
		values and collecting powers of $z$ gives
		$\dot{\mathsf T}U_z(b)=-J_{h_b}$ with
		\[
		\begin{aligned}
			h_b
			&=\Gamma_H(p)(b-\rho_b k)+\rho_b\Gamma'_H(p)[k]p\\
			&=\Gamma_H(p)b+\rho_b(Hp^2)k .
		\end{aligned}
		\]
		In the second line we used
		$\Gamma'_H(p)[k]p=\Gamma_H(p)k+(Hp^2)k$, obtained by
		differentiating $L_p^{\mathsf T}H L_p$.
		For the contribution from the first argument put
		\[
		D_z(b,c)=(B(k)E_{-z}(c)):\mathcal S\mathsf X U_z(b),\qquad
		v_c=(B(k)E_{-z}(c))k .
		\]
		By~\eqref{tk:strain-image}, $E_{-z}(c)\in\mathcal S(\mathcal V_{-z})$
		and $p\odot b'\in\mathcal S(\mathcal V_z)$ for every $b'\in\C^3$.
		The mixed block of $Q_{B(k)}$ vanishes, so
		\[
		b'\cdot\big((B(k)E_{-z}(c))p\big)
		=(B(k)E_{-z}(c)):(p\odot b')=0 .
		\]
		Thus $(B(k)E_{-z}(c))p=0$. Writing
		$Y=(Y_1,Y_2)=\mathsf X U_z(b)$ and $n=p-zk$, we obtain
		\[
		D_z(b,c)=(B(k)E_{-z}(c)):(n\odot Y_1+k\odot Y_2)
		=v_c\cdot(Y_2-zY_1).
		\]
		Since $N_zU_z(b)=\rho_b V_z$ and $\dot{\mathsf T}V_z=-J_{(Hp^2)p}$,
		\[
		Y=\mathsf R_z J_{h_b}+\rho_b\mathsf R_z^2J_{(Hp^2)p}.
		\]
		Whenever $\rho_b(Hp^2)p=0$ the second term vanishes.
		Under this condition, with $\theta=1-1/a$, we claim that
		\begin{equation}\label{qt:one-slot}
			D_z(b,c)=-\left(\frac{v_c}{d_z}
			-\theta\frac{(k\cdot v_c)p}{d_z^2}\right)\cdot h_b .
		\end{equation}
		Indeed, the two components of $\mathsf R_z J_{h_b}$ give
		\[
		Y_2-zY_1=-\frac{K_0^{-1}h_b}{d_z}
		+\frac{K_0^{-1}D_{nk}K_0^{-1}h_b}{d_z^2}.
		\]
		Use $K_0^{-1}=I_3-\theta k^2$ and
		$K_0^{-1}D_{nk}K_0^{-1}=\theta(nk^{\mathsf T}+kn^{\mathsf T})$.
		After contraction with $v_c$, the terms proportional to $\theta$
		combine as in~\eqref{qt:one-slot} because
		\[
		d_z(k\cdot v_c)k+(n\cdot v_c)k+(k\cdot v_c)n
		=(k\cdot v_c)(n+zk)
		\]
		by $v_c\cdot p=0$ and $d_z=2z$.
		
		\medskip
		\noindent\proofheading{Step 3.}
		In the basis $I+t\mathsf X$, the transformed form is
		\[
		Q_{B(k)}+t\big(Q_G+\mathsf X^{\mathsf T}Q_{B(k)}
		+Q_{B(k)}\mathsf X\big)+O(t^2).
		\]
		By Step~2, evaluating the linear coefficient on
		$U_z(b),U_{-z}(c)$ gives
		\[
		G[p_z,b,p_{-z},c]+D_z(b,c)+D_{-z}(c,b)=0 .
		\]
		For $b\perp k$, subtract the identity evaluated at $(k,b)$ from
		the one evaluated at $(b,k)$. By the major symmetry of $G$ and
		the identity $p_{\pm z}=n\pm zk$,
		\[
		\begin{aligned}
			G[p_z,b,p_{-z},k]-G[p_z,k,p_{-z},b]
			&{}=G[p_z,b,p_{-z},k]-G[p_{-z},b,p_z,k]\\
			&{}=2z\big(G[k,b,n,k]-G[n,b,k,k]\big).
		\end{aligned}
		\]
		Dividing the difference by $2z$ and using $1/z=-z$, we obtain
		\begin{equation}\label{qt:pair}
			A_H(n,b):=\frac12\sum_{z=\pm\mathrm i}z\big(D_z(b,k)-D_z(k,b)\big)
			=G[k,b,n,k]-G[n,b,k,k].
		\end{equation}
		The sum defining $A_H(n,b)$ is linear in $b$ and independent of
		the correction $G$. For nonparallel real unit vectors $n,b\in k^\perp$,
		the hypothesis in Step~1 gives a common correction $G$ for the planes
		$\operatorname{span}\{k,n\}$ and $\operatorname{span}\{k,b\}$.
		The major and minor symmetries of this tensor give
		\[
		G[k,b,n,k]=G[n,k,k,b]=G[k,n,b,k],\qquad
		G[n,b,k,k]=G[b,n,k,k].
		\]
		Applying~\eqref{qt:pair} on both planes therefore gives
		$A_H(n,b)=A_H(b,n)$. Continuity extends this identity to parallel
		unit vectors.
		Let $u_1,u_2$ be an orthonormal basis of $k^\perp$.
		For unit $n\in k^\perp$ and arbitrary $b\in k^\perp$, linearity
		in the second argument and the symmetry just proved yield
		\[
		\begin{aligned}
			A_H(n,b)
			&=\sum_{j=1}^2 (b\cdot u_j)A_H(u_j,n)\\
			&=\sum_{i,j=1}^2(n\cdot u_i)(b\cdot u_j)A_H(u_j,u_i).
		\end{aligned}
		\]
		The last expression defines the unique symmetric bilinear extension
		of $A_H$ to $k^\perp\times k^\perp$.
		
		Put $e=k\times n$. Formula~\eqref{tk:symbol} gives
		$v_k=-p$, $v_n=zp$ and $v_e=ze$. Thus $D_z(k,n)=-zD_z(k,k)$
		for every $H\in\mathcal E_\C$. By linearity in the first argument of $D_z$,
		\[
		D_z(n,k)-D_z(k,n)=D_z(n+zk,k)=D_z(p,k).
		\]
		Since $p\cdot p=0$, \eqref{cl:chain} gives $\rho_p=0$.
		Thus $h_p=\Gamma_H(p)p$ and \eqref{qt:one-slot} applies.
		Using $v_k=-p$, $k\cdot v_k=-z$ and $d_z=2z$, we obtain
		\[
		D_z(p,k)=\left(\frac{1}{2z}-\frac{\theta z}{(2z)^2}\right)
		p\cdot\Gamma_H(p)p
		=\frac{1-\theta/2}{2z}f_H(p).
		\]
		Substituting into~\eqref{qt:pair} with $b=n$ and using
		$(1-\theta/2)/4=(a+1)/(8a)$ gives
		\begin{equation}\label{qt:harmonic}
			A_H(n,n)=\frac{a+1}{8a}\sum_{z=\pm\mathrm i} f_H(n+zk).
		\end{equation}
		For real $0\ne x\perp k$, substitute $n=x/|x|$ and multiply
		by $|x|^4$. The odd powers of $|x|$ cancel in the sum over signs.
		Writing $s(x)=x\cdot x$, we obtain
		\[
		\begin{aligned}
			s(x)A_H(x,x)
			=\frac{a+1}{4a}\Big(&f_H(x)+s(x)^2 f_H(k)\\
			&-s(x)\big(2H[x,x,k,k]+4H[x,k,x,k]\big)\Big).
		\end{aligned}
		\]
		Both sides are polynomials on $k^\perp$, so the identity extends to
		its complexification. For a complex null vector $l$, take a real unit
		$k$ perpendicular to both $\operatorname{Re}l$ and $\operatorname{Im}l$.
		At $x=l$ the identity gives $0=(a+1)f_H(l)/(4a)$.
		Division by $s$ as in Appendix~\ref{app:acoustic} now yields
		$f_H(p)=s(p)p^{\mathsf T}D_2p$ for some symmetric $D_2$.
		
		\medskip
		\noindent\proofheading{Step 4.}
		Put $a'=\lambda'+2\mu'$. Differentiating the quartic
		$a'(p^{\mathsf T}Pp)^2$ of~\eqref{gen:exceptional-family}
		at $P=I_3$, $a'=a$, gives
		\[
		\dot a'\,s(p)^2+2a\,s(p)\,p^{\mathsf T}\dot Pp
		=s(p)\,p^{\mathsf T}\big(\dot a'I_3+2a\dot P\big)p .
		\]
		To realize $f_H$ subject to $\tr\dot P=0$, choose
		\[
		\dot\mu'=0,\qquad \dot\lambda'=\tr D_2/3,\qquad
		\dot P=\frac{D_2-\dot\lambda'I_3}{2a}.
		\]
		For real $\dot P$ the curve $P(t)=\exp(t\dot P)$ has determinant
		one because $\tr\dot P=0$. For complex variations apply this
		argument to the real and imaginary parts and use complex linearity.
		Subtract the tangent variation and the corresponding corrections
		given by Step~1. For the resulting $H$ we have $f_H=0$.
		By~\eqref{qt:harmonic} and homogeneity, $A_H(x,x)=0$ for all
		$x\in k^\perp$. Polarization gives
		\[
		4A_H(n,b)=A_H(n+b,n+b)-A_H(n-b,n-b)=0
		\qquad(n,b\in k^\perp).
		\]
		We also have $4(Hp^2)p=\nabla f_H(p)=0$. Differentiation along $k$
		gives $(Hp^2)k=-2\Gamma_H(p)k$. Hence $h_k=a\Gamma_H(p)k$
		and $h_e=\Gamma_H(p)e$. Formula~\eqref{qt:one-slot} now gives
		\[
		D_z(e,k)=0,\qquad D_z(k,e)=-\frac a2 H[p,k,p,e].
		\]
		Since $f_H=0$, the cofactor representation~\eqref{cl:cofactor-kernel}
		applies to $H$ independently of the factorization of the background
		determinant. Polarizing its second identity in the amplitude gives
		$H[p,k,p,e]=(p\times k)^{\mathsf T}\mathsf D(p\times e)
		=-e^{\mathsf T}\mathsf D(k-zn)$. Hence~\eqref{qt:pair} gives
		\[
		0=A_H(n,e)=\frac a4\sum_{z=\pm\mathrm i}zH[p_z,k,p_z,e]
		=-\frac a2 e^{\mathsf T}\mathsf D n .
		\]
		Every real orthonormal pair $n,e$ occurs by taking $k=n\times e$.
		With $n=e_i$ and $e=e_j$, $i\ne j$, the last equality gives
		$\mathsf D_{ji}=0$. With $n=(e_i+e_j)/\sqrt2$ and $e=(e_i-e_j)/\sqrt2$,
		it gives $\mathsf D_{ii}=\mathsf D_{jj}$. Thus $\mathsf D=cI_3$.
		Using $2\tr(\operatorname{cof}E)=(\tr E)^2-\tr(E^2)$ in
		\eqref{cl:cofactor-kernel} yields
		\[
		(HE):E=2c\,E:E-2c(\tr E)^2 .
		\]
		This is the isotropic variation $\dot\mu=c$, $\dot\lambda=-2c$.
		It proves the converse under the pairwise hypothesis of Step~1.
	\end{proof}
	
	\subsection{Estimating a Fourier value from linearized boundary measurements}
	
	Near $\Psi$ we use Lemma~\ref{qt:tangent} to choose 21 mixed spectral
	functionals so that the determinant of their coordinate matrix
	has a simple zero along a prescribed normal direction. Here and below, $|\cdot|$ denotes the
	Hilbert--Schmidt norm on $\mathcal E_\C$. We use the
	Euclidean norm on coordinate vectors and its induced operator
	norm on matrices. The families of boundary displacements constructed below depend on
	$C$, which we suppress in their notation.
	
	\begin{lemma}\label{qt:cube}
		There exist $b_0,L>0$ depending only on the fixed parameters and
		$c_-,c_+$ such that for each $C\in\mathcal C\setminus\Psi$ there is a
		closed axis-parallel cube $Q_*=Q_*(C)\subset(-1,1)^3\setminus\{0\}$
		of side at least $b_0$. For every $R\ge1$ and $k\in Q_*$
		one can choose a family $\mathcal H(R,k)$ of at most $1512$ normalized real boundary displacements
		such that
		\begin{equation}\label{qt:one}
			|\widehat S(Rk)|\le\frac{L}{\Delta(C)}e^{LR}
			\max_{h\in\mathcal H(R,k)}|D_h[S]|\qquad(S\in X_K).
		\end{equation}
	\end{lemma}
	
	\begin{proof}
		Call $(C_*,H)$ a unit normal pair if $C_*\in\Psi$, $H\in\mathcal E$,
		$|H|=1$ and $H\perp T_{C_*}\Psi$ in the Hilbert--Schmidt inner
		product. For $C\in\mathcal C\setminus\Psi$ near $\Psi$, choose
		a nearest point $C_*\in\Psi$ in this norm. Such a point exists in
		the enlarged class $(c_-/2)I_V\preceq C_*\preceq 2c_+I_V$
		by relative closedness (Section~\ref{cl:acoustic-def}) and
		equivalence of norms. Write
		$C=C_*+\epsilon H$ with $|H|=1$ and $\epsilon>0$. The use of
		the Hilbert--Schmidt norm here ensures $H\perp T_{C_*}\Psi$,
		by differentiation of the squared distance along curves in the
		smooth family of Section~\ref{cl:invisible}.
		For the construction below, fix any unit normal pair $(C_*,H)$
		and let $\epsilon$ vary. Write $C_*=C_A$.
		Since $H\notin(T_{C_*}\Psi)_\C$, Lemma~\ref{qt:tangent}
		gives a real $k\ne0$ for which the full system
		\eqref{qt:compensation} is inconsistent. At this frequency the
		mixed spectral functionals at $C_*$ have common kernel $\C B_A(k)$ and hence
		span a space of dimension 20. Choose 20 linearly independent functionals.
		The corresponding map from $\mathcal E_\C$ to $\C^{20}$ is
		onto, so the 20 equations in~\eqref{qt:compensation} admit a
		solution $G_1$.
		
		Any two such solutions differ by a multiple of $B_A(k)$.
		Every mixed spectral functional annihilates $B_A(k)$ at $C_*$, so its residual
		in~\eqref{qt:compensation} is independent of the solution chosen.
		Since the full system is inconsistent, some functional has nonzero
		residual. Adjoin this functional to the first 20. For each of these 21
		functionals, keep $n,v,w$ fixed and vary the projectors $\Pi_\pm$
		with the background.
		Let $\mathsf A_C(k)$ be the $21\times21$ matrix whose rows represent
		these functionals in a fixed orthonormal basis of $\mathcal E$. Choose a basis
		$G^{(1)},\ldots,G^{(20)}$ of a fixed complement to $\C B_A(k)$
		in $\mathcal E_\C$. In these coordinates, set
		\[
		\mathsf B_\epsilon
		=\big[G^{(1)}\ \cdots\ G^{(20)}\ \ B_A(k)+\epsilon G_1\big].
		\]
		Thus $\det\mathsf B_0\ne0$.
		Let $\mathsf A_{11}$ represent the first 20 rows at $C_*$ on this
		complement. By independence, $\det\mathsf A_{11}\ne0$.
		Let $\eta\ne0$ be the left side of~\eqref{qt:compensation} for
		the last row with the chosen $G_1$. Since the first 20 equations
		hold, Taylor expansion gives
		\[
		\mathsf A_{C_*+\epsilon H}(k)\mathsf B_\epsilon
		=
		\begin{pmatrix}
			\mathsf A_{11}+O(\epsilon) & O(\epsilon^2)\\
			O(1) & \epsilon\eta+O(\epsilon^2)
		\end{pmatrix}.
		\]
		Expanding along the last column and dividing by
		$\det\mathsf B_\epsilon=\det\mathsf B_0+O(\epsilon)$ gives
		\[
		\det\mathsf A_{C_*+\epsilon H}(k)
		=\epsilon\,\frac{\eta\det\mathsf A_{11}}{\det\mathsf B_0}
		+O(\epsilon^2).
		\]
		In particular $\partial_C\det\mathsf A_{C_*}(k)[H]\ne0$.
		
		Rescale $k$ and the finitely many auxiliary directions by a common
		positive factor so that $k\in(-1,1)^3$. As in
		Section~\ref{cl:full-rank}, this preserves the rank and the
		first-order incompatibility. Thus for each unit normal $H$ to
		$\Psi$ at $C_*$ we can choose a frequency $k$ and 21 rows such
		that $\epsilon\mapsto\det\mathsf A_{C_*+\epsilon H}(k)$ has a
		simple zero at $\epsilon=0$.
		
		Center a closed cube $Q_*\subset(-1,1)^3\setminus\{0\}$ of
		positive side length at the rescaled frequency. Keep the auxiliary
		directions $n$ and the vectors $v,w$ fixed and vary the projectors.
		Take a compact neighborhood of $(C_*,H)$ in the space of unit
		normal pairs. By continuity, we can choose both
		small enough that each auxiliary direction remains independent
		of every $k\in Q_*$. For each exceptional background in this
		neighborhood the rows annihilate the one-dimensional kernel at that background
		throughout the cube. Shrinking both sets if necessary, we obtain
		\[
		\begin{aligned}
			\det\mathsf A_{C_*+\epsilon H}(k)
			&=\epsilon\,\partial_C\det\mathsf A_{C_*}(k)[H]+O(\epsilon^2),\\
			\inf_{k\in Q_*}\big|\partial_C\det\mathsf A_{C_*}(k)[H]\big|
			&\ge c_*>0 .
		\end{aligned}
		\]
		The lower bound holds throughout the chosen neighborhood of
		unit normal pairs. Analyticity of the spectral projectors near
		the compact parameter set bounds the remainder by $L_*\epsilon^2$
		uniformly in the pair and $k\in Q_*$, for some $L_*>0$ and all
		sufficiently small $\epsilon>0$. Restricting further to
		$\epsilon\le c_*/(2L_*)$, we obtain
		\[
		\big|\det\mathsf A_{C_*+\epsilon H}(k)\big|
		\ge c_*\epsilon-L_*\epsilon^2\ge\frac12 c_*\epsilon .
		\]
		
		The unit normal pairs over the exceptional backgrounds in the
		enlarged class form a compact set by relative closedness and
		continuity of the tangent spaces. Choose a finite subcover by
		the relative interiors of the neighborhoods above. On its $j$th
		member let $b_j$ be the cube side, $c_j$ the derivative lower
		bound and $L_j>0$ the remainder constant on $[0,\tau_j]$, with
		$\tau_j>0$. Set
		\[
		\epsilon_0=\min_j\{\tau_j,c_j/(2L_j)\},\qquad
		c_{\rm near}=\frac12\min_j c_j .
		\]
		For each such pair and $0<\epsilon\le\epsilon_0$, the cube
		of any member containing that pair satisfies
		$|\det\mathsf A_C(k)|\ge c_{\rm near}\epsilon$ throughout.
		We may decrease $\epsilon_0$ so that the nearest-point argument
		above applies whenever the distance is below $\epsilon_0$.
		Let $\operatorname{dist}_{\mathrm{HS}}$ denote distance in the
		Hilbert--Schmidt norm. Since $\dim V=6$ and the truncation in
		$\Delta(C)$ is inactive near $\Psi$, comparison of norms gives
		\[
		\Delta(C)\le\epsilon
		=\operatorname{dist}_{\mathrm{HS}}(C,\Psi)
		\le\sqrt6\,\Delta(C).
		\]
		
		Away from $\Psi$ we use the functionals from Section~\ref{cl:full-rank}.
		Lemma~\ref{cl:sep} applies to disjoint spectral groups, including
		two groups in the same half-plane. Fix a background and a frequency admitting
		21 independent functionals. Rescale the frequency and auxiliary directions
		by the same positive factor to put $k$ in $(-1,1)^3\setminus\{0\}$.
		This leaves $\mathsf T$ unchanged and multiplies each functional by the
		square of that factor, so independence is preserved.
		For each functional, choose two disjoint disks, each containing
		exactly one of the two distinct roots and isolated from the remaining
		spectrum. Each projector continues the whole spectral group in its
		disk as roots split. The compact set of backgrounds
		in $\mathcal C$ with Hilbert--Schmidt distance at least $\epsilon_0$
		from $\Psi$ has a finite cover by neighborhoods on which the
		corresponding determinant is bounded away from zero throughout
		the selected closed cube. Take the neighborhoods small enough for
		these bounds to hold on their closures. Let $c_{\rm far}>0$ be
		the minimum of the resulting determinant bounds, taking it to be
		one if the set is empty.
		
		Let $b_0$ be the minimum cube side over both finite covers.
		Each functional involves two separated spectral groups of size at most three.
		Their characteristic polynomials $p_1,p_2$ have uniformly bounded
		coefficients. Taking the minimum of the root separations and the
		maximum of the bounds on the projectors, companion matrices,
		auxiliary directions and selected vectors over the finitely many
		compact parameter sets gives uniform bounds. In particular
		$\|\operatorname{adj}\mathsf A_C(k)\|$ is uniformly bounded.
		Since $\Delta(C)\le\min\{1,\operatorname{dist}_{\mathrm{HS}}(C,\Psi)\}$,
		we have $|\det\mathsf A_C(k)|\ge
		\min\{c_{\rm near},c_{\rm far}\}\Delta(C)$ on the selected cube.
		Thus
		\[
		\|\mathsf A_C(k)^{-1}\|
		=\frac{\|\operatorname{adj}\mathsf A_C(k)\|}{|\det\mathsf A_C(k)|}
		\le \frac{L}{\Delta(C)} .
		\]
		Write $Q_G^{k,n_j}$ for the form of Section~\ref{cl:planes}
		with the auxiliary direction $n_j$ of the $j$th functional, and let $v_j,w_j$
		be its projected vectors. In the fixed orthonormal basis we obtain
		\begin{equation}\label{qt:rows}
			|G|\le \frac{L}{\Delta(C)}
			\max_{1\le j\le21}|Q_G^{k,n_j}(v_j,w_j)|.
		\end{equation}
		
		Apply Lemma~\ref{cl:sep} with $\tau=-\mathrm iR$ to each of the
		21 functionals, using the characteristic polynomials of its two spectral
		groups. Their degrees $d_1,d_2$ are at most three. By
		Cayley--Hamilton they annihilate the respective vectors, so
		\eqref{cl:convolution} uses $N\le d_1d_2\le9$ complex pairings per functional. Here $F_S(-\mathrm i Rk)=\widehat S(Rk)$.
		
		In the orthonormal bases of the proof of Lemma~\ref{cl:sep},
		$\|T_j\|\le\|\mathsf T\|$, and $a,b$ are uniformly bounded by
		the bounds on $w,v$. Every eigenvalue of $\mathsf L-\mathsf R$
		has modulus bounded below by the separation of the two groups.
		Since $N\le9$ and the entries are bounded, the determinant and
		adjugate formulas give a uniform bound for the inverse. This bound
		holds for arbitrary choices of orthonormal bases and persists when
		roots within a group merge. Thus
		\[
		\|\rho\|\le LR,\qquad
		\|\rho^{-1}\|\le L/R,\qquad
		\sup_{x\in\Omega}\big(\|J_M(x)\|+\|\nabla J_M(x)\|\big)\le LR
		\quad(M=\mathsf L,\mathsf R).
		\]
		The exponential series and one differentiation of
		\eqref{cl:formal} give $H^1(\Omega)$ bounds of $Le^{LR}$ for
		all displacements. By the trace theorem the real and imaginary
		parts of $h_\ell,g_\ell$ satisfy the same bound in $\mathcal F$.
		
		For real $f_1,f_2,g_1,g_2$, complex bilinearity gives
		\[
		\begin{aligned}
			\langle D[S](f_1+\mathrm i f_2),g_1+\mathrm i g_2\rangle
			&=\langle D[S]f_1,g_1\rangle-\langle D[S]f_2,g_2\rangle\\
			&\quad+\mathrm i\big(\langle D[S]f_1,g_2\rangle
			+\langle D[S]f_2,g_1\rangle\big).
		\end{aligned}
		\]
		For each real pairing use
		$4\langle D[S]f,g\rangle=D_{f+g}[S]-D_{f-g}[S]$.
		Discard any zero trace among $f+g$ and $f-g$. For each remaining trace $h$, write
		$D_h[S]=\|h\|_{\mathcal F}^2D_{h/\|h\|_{\mathcal F}}[S]$ and absorb
		the squared norms into $Le^{LR}$. Equations~\eqref{cl:convolution}
		and~\eqref{qt:rows} now imply~\eqref{qt:one}. The family is independent
		of $S$ and has at most $21\cdot9\cdot4\cdot2=1512$ normalized real boundary displacements.
	\end{proof}
	
	\subsection{Interpolation from a grid of frequencies}
	
	Lemma~\ref{qt:cube} controls Fourier values on the cube $RQ_*$,
	which is separated from the origin. To reach $|\xi|\le R$, we
	interpolate the Fourier kernel at $O(R^3)$ grid points. Estimating
	the interpolation error before applying the boundary tests keeps
	$\Delta(C)^{-1}$ out of the remainder.
	
	\begin{lemma}\label{qt:sampling}
		For each $C\in\mathcal C\setminus\Psi$ and $R\ge1$ one can choose
		a family $\mathcal H(R)$ of at most $LR^3$ normalized real boundary displacements
		such that every $S\in X_K$ satisfies
		\begin{equation}\label{qt:freq}
			\sup_{|\xi|\le R}|\widehat S(\xi)|
			\le\frac{L}{\Delta(C)}e^{LR}\max_{h\in\mathcal H(R)}|D_h[S]|
			+Le^{-cR}\|S\|_{L^1}.
		\end{equation}
		For $S\in X_K\cap C^{0,\alpha}(\Omega;\mathcal E)$ one has
		\begin{equation}\label{qt:master}
			\begin{aligned}
				\|S\|_X\le{}& LR^{-\alpha}\|S\|_{C^{0,\alpha}}
				+Le^{-cR}\|S\|_X\\
				&+\frac{L}{\Delta(C)}e^{LR}
				\max_{h\in\mathcal H(R)}|D_h[S]|.
			\end{aligned}
		\end{equation}
		The constants $L,c>0$ depend only on the fixed parameters and
		$c_-,c_+$.
	\end{lemma}
	
	\begin{proof}
		Let $n\ge1$ be an integer and let $d_Q\ge b_0$ denote the side
		length of the cube $Q_*$ in Lemma~\ref{qt:cube}. In each coordinate interval
		take $n+1$ equispaced nodes, including the endpoints. Denote the
		product grid by $\mathcal Q_n$ and the tensor product interpolation
		operator by $\mathscr I_n$. Write $\mathscr I_{n,j}$ for interpolation in
		coordinate $j$. In one coordinate, write $s_i=s_0+i d_Q/n$
		for the nodes, $0\le i\le n$. The Lagrange basis satisfies
		\[
		\lambda_i^{(n)}(s)=\prod_{\substack{0\le j\le n\\j\ne i}}
		\frac{s-s_j}{s_i-s_j},\qquad
		\prod_{j\ne i}|s_i-s_j|=(d_Q/n)^n i!(n-i)! .
		\]
		Each numerator factor has modulus at most two on $[-1,1]$. Thus
		\[
		\sum_{i=0}^n|\lambda_i^{(n)}(s)|
		\le\left(\frac{2n}{d_Q}\right)^n
		\sum_{i=0}^n\frac{1}{i!(n-i)!}
		=\frac{(4n/d_Q)^n}{n!}\le(4e/d_Q)^n .
		\]
		For an $\mathcal E_\C$-valued function $f$, use the Hilbert--Schmidt
		norm $|\cdot|$ on its values and write
		$\|f\|_{\infty,\mathrm{HS}}=\sup_{k\in[-1,1]^3}|f(k)|$.
		The tensor product formula gives
		\begin{equation}\label{qt:grid-bound}
			\|\mathscr I_n f\|_{\infty,\mathrm{HS}}\le(4e/d_Q)^{3n}
			\max_{k\in\mathcal Q_n}|f(k)|.
		\end{equation}
		For fixed $y\in K$, interpolation of the real and imaginary parts
		of $g_j(s)=e^{-\mathrm i Rsy_j}$ on the coordinate nodes gives
		\[
		|g_j(s)-\mathscr I_{n,j}g_j(s)|
		\le2\frac{(2R|y_j|)^{n+1}}{(n+1)!}\qquad(|s|\le1).
		\]
		Indeed, for each real component the interpolation remainder
		uses the derivative of order $n+1$ at a point in the convex hull
		of $s$ and the nodes. For every $s\in[-1,1]$ this hull is contained in
		$[-1,1]$, since all the nodes lie in that interval. Choose
		$n=\lceil R\max\{1,2e^3\max_{y\in K}|y|\}\rceil$.
		For this choice, $(n+1)!\ge((n+1)/e)^{n+1}$ gives
		\[
		\frac{(2R|y_j|)^{n+1}}{(n+1)!}
		\le\left(\frac{2eR|y_j|}{n+1}\right)^{n+1}
		\le e^{-2(n+1)}\le e^{-2R}.
		\]
		This estimate is independent of the node separation. Each exact factor has
		modulus one, and each interpolated factor has modulus at most
		$1+2e^{-2R}$. Tensor product interpolation of $e^{-\mathrm iRk\cdot y}$
		amounts to multiplying the three interpolated factors. For $f_R(k)=\widehat S(Rk)$, telescoping
		the difference of the products and integrating against $S$ gives
		\[
		\|f_R-\mathscr I_n f_R\|_{\infty,\mathrm{HS}}\le Le^{-2R}\|S\|_{L^1}.
		\]
		Here the fixed factor converting the operator norm of $S$ to
		the Hilbert--Schmidt norm is absorbed into $L$.
		Apply Lemma~\ref{qt:cube} at each grid point and take the union
		$\mathcal H(R)=\bigcup_{k\in\mathcal Q_n}\mathcal H(R,k)$.
		It has at most $1512(n+1)^3\le LR^3$ boundary displacements.
		Since $d_Q\ge b_0$ and $n\le LR$, \eqref{qt:grid-bound} and
		\eqref{qt:one} give
		\[
		\|\mathscr I_n f_R\|_{\infty,\mathrm{HS}}
		\le\frac{L}{\Delta(C)}e^{LR}\max_{h\in\mathcal H(R)}|D_h[S]|.
		\]
		Adding the remainder proves \eqref{qt:freq}.
		
		Choose a real even $\chi\in C_c^\infty(B_1(0))$ equal to one near
		zero. Let $\rho$ be its inverse Fourier transform and set
		$\rho_R(x)=R^3\rho(Rx)$. Then $\rho$ is rapidly decreasing,
		$\int_{\R^3}\rho_R=1$ and $\widehat{\rho_R}(\xi)=\chi(\xi/R)$.
		For $S\in X_K\cap C^{0,\alpha}(\Omega;\mathcal E)$, the zero extension
		preserves the H\"older seminorm by~\eqref{tn:zero-extension}. Hence
		\[
		\|S-\rho_R*S\|_X
		\le [S]_\alpha R^{-\alpha}
		\int_{\R^3}|y|^\alpha|\rho(y)|\,\mathrm dy .
		\]
		By Fourier inversion and the support of $\chi$,
		\[
		\begin{aligned}
			\|\rho_R*S\|_X
			&\le (2\pi)^{-3}\int_{|\xi|\le R}
			\left|\chi\left(\frac{\xi}{R}\right)\right|\,|\widehat S(\xi)|\,\mathrm d\xi\\
			&\le LR^3\sup_{|\xi|\le R}|\widehat S(\xi)|.
		\end{aligned}
		\]
		Substitute \eqref{qt:freq} and use $\|S\|_{L^1}\le |K|\|S\|_X$.
		Absorbing $R^3$ into the exponentials, decreasing $c$ and
		increasing $L$ if necessary, gives \eqref{qt:master} with uniform constants.
	\end{proof}
	
	\subsection{The upper bound for nonlinear measurements}
	
	\begin{proof}[Proof of the upper bounds in Theorem~\ref{qt:count}\textup{(ii)}]
		For $C\in\mathcal C\setminus\Psi$, \eqref{qt:master} and
		admissibility give, with uniform constants,
		\[
		\|S\|_X\le L(MR^{-\alpha}+e^{-cR})\|S\|_X
		+\frac{L}{\Delta(C)}e^{LR}\max_{h\in\mathcal H(R)}|D_h[S]|.
		\]
		Taking $R=(4LM)^{1/\alpha}$ for sufficiently large $M$ makes
		the coefficient of $\|S\|_X$ on the right at most $1/2$.
		After adjusting the constants, Lemma~\ref{qt:sampling} gives a
		family $\mathcal H_{C,M}=\mathcal H(R)$ of at most $LM^{3/\alpha}$
		boundary displacements. With $\gamma_*=c\Delta(C)e^{-LM^{1/\alpha}}$, the
		resulting uniform estimate is
		\[
		\max_{h\in\mathcal H_{C,M}}|D_h[S]|\ge\gamma_*\|S\|_X .
		\]
		In particular $\gamma_{\mathcal H_{C,M}}(M)\ge\gamma_*$.
		With $A_*$ as in the proof of Theorem~\ref{qt:count}\textup{(i)}, set
		\[
		b_*=\frac{\gamma_*}{2\max\{1,A_*\}} .
		\]
		Since $\Delta(C)\le1$, increasing $M_0$ if necessary ensures
		$b_*\le c_-/2$ uniformly in $C$. Applying~\eqref{fw:limit-constant}
		at this radius gives
		\[
		\gamma_{\mathcal H_{C,M}}^{\mathrm{nl}}(M,b_*)
		\ge\gamma_{\mathcal H_{C,M}}(M)-A_*b_*
		\ge\gamma_*/2\ge b_* .
		\]
		Choose $c>0$ small enough for the lower bounds in
		\eqref{qt:distance-count} and~\eqref{qt:distance-constant}.
		Then choose $L\ge1/c$ large enough that the family has at most
		$LM^{3/\alpha}$ boundary displacements and $b(C,M)=c\Delta(C)e^{-LM^{1/\alpha}}\le b_*$.
		Restricting to $d<b(C,M)$ gives~\eqref{qt:works}, and hence
		\[
		\mathcal L_{\mathrm{opt}}(C,M)
		\le\frac{1}{b(C,M)}
		=\frac{e^{LM^{1/\alpha}}}{c\Delta(C)}
		\le\frac{L}{\Delta(C)}e^{LM^{1/\alpha}} .
		\]
		This proves both upper bounds and completes the proof of
		Theorem~\ref{qt:count}.
	\end{proof}
	
	The construction gives the radius $b(C,M)$ in~\eqref{qt:works}.
	The optimal order of the radius for families of at most
	$LM^{3/\alpha}$ measurements remains open.
	
	\appendix
	\section{Repeated factors of the acoustic determinant}\label{app:acoustic}
	
	The proof of Theorem~\ref{thm:generic} uses two consequences of
	a repeated factor of the acoustic determinant. At multiplicity three the stiffness
	is isotropic up to a real linear congruence. At multiplicity two
	the normal forms below determine the root spaces used in
	Section~\ref{cl:two-planes}. For factorizations under orthotropic
	symmetry see~\cite{BonnetGreen}.
	
	Let $C$ be a real constant elasticity tensor with the classical symmetries,
	positive definite on $V$. As in Section~\ref{sec:generic}, write
	$\Gamma=\Gamma_C$, $d_C=\det\Gamma$, $s(p)=p\cdot p$ and
	$p^2=p\otimes p$. The cofactor matrix of $E$ is denoted by
	$\operatorname{cof}E$ and its transpose by $\operatorname{adj}E$.
	For $p\in\C^3$, let $[p]_\times$ be the matrix of the map
	$v\mapsto p\times v$.
	
	\begin{lemma}\label{cl:normal}
		If $d_C$ has a repeated factor over $\C$, a real linear congruence
		puts it in the form $s^2 h$ with $h$ a positive definite quadratic form. In these
		coordinates, after an orthogonal change of basis, one of the following holds.
		\begin{enumerate}
			\item For $a>0$ and ${\mathsf N}=\operatorname{diag}(m_1,m_2,m_3)$, $0<m_i<a$,
			\begin{equation}\label{cl:first}
				\begin{gathered}
					(CE):E=a(\tr E)^2-4{\mathsf N}:\operatorname{cof}E,\\
					\Gamma(p)=a pp^{\mathsf T}+[p]_\times^{\mathsf T}{\mathsf N}[p]_\times,\qquad
					h(p)=a p^{\mathsf T}(\operatorname{adj}{\mathsf N})p .
				\end{gathered}
			\end{equation}
			\item For $\mu>0$ and ${\mathsf M}=\operatorname{diag}(m_1,m_2,m_3)$ with
			$m_i+m_j>0$ for $i\ne j$,
			\begin{equation}\label{cl:second}
				\begin{gathered}
					CE=\mu(2E-(\tr E)I_3)+({\mathsf M}:E){\mathsf M},\\
					\Gamma(p)=\mu s(p)I_3+({\mathsf M}p)({\mathsf M}p)^{\mathsf T},\qquad
					h(p)=\mu^2(\mu s(p)+({\mathsf M}p)\cdot({\mathsf M}p)).
				\end{gathered}
			\end{equation}
		\end{enumerate}
		In either case $h$ is proportional to $s$ exactly when the
		normalized stiffness is isotropic. Positive definiteness on $V$
		implies the stated inequalities on the parameters.
	\end{lemma}
	
	\begin{proof}
		After normalizing the repeated factor, we restrict $\Gamma$ to
		$s(p)=0$. One factorization of symmetric polynomial matrices of
		rank one suffices for both cases. When $\Gamma$ has generic rank two,
		we apply it to a matrix that determines a vector spanning $\ker\Gamma(p)$
		at each rank-two point. When $\Gamma$ has rank one, we apply it to
		$\Gamma$ itself.
		
		For nonzero real $p,b$, the strain $p\odot b$ is nonzero.
		Thus $b^{\mathsf T}\Gamma(p)b>0$ and the real homogeneous
		sextic $d_C$ is positive on $\R^3\setminus\{0\}$.
		
		Let $f$ be an irreducible factor of $d_C$ over $\C$ with
		$f^2\mid d_C$. Then $f$ is homogeneous and $\deg f\le3$.
		A complex linear form on $\R^3$ has a nonzero real zero, so
		$\deg f\ge2$. Let $\bar f$ denote the polynomial with conjugate
		coefficients. Since $d_C$ is real, $\bar f^{\,2}\mid d_C$.
		As $4\deg f\ge8>6=\deg d_C$, the irreducible factors $f,\bar f$
		are proportional. We can thus scale $f$ to have real coefficients.
		Since $f$ divides $d_C$, we have $f(p)\ne0$ for every real $p\ne0$.
		Every real homogeneous polynomial of odd degree vanishes
		somewhere on $S^2$ by antipodal symmetry and continuity.
		Hence $f$ is quadratic, and after a possible change of sign
		we have
		\[
		f(p)=p^{\mathsf T}Q_{\mathrm{ac}}p,\qquad
		Q_{\mathrm{ac}}=Q_{\mathrm{ac}}^{\mathsf T}>0 .
		\]
		
		Write $d_C=f^2g$, where $g$ is a positive definite quadratic form.
		For $R=Q_{\mathrm{ac}}^{-1/2}$ we have $f(R^{\mathsf T}p)=s(p)$.
		The congruence in \eqref{cl:acoustic-change} gives
		\[
		d_{C'}(p)=s(p)^2h(p),\qquad
		h(p)=|\det R|^{-1}g(R^{\mathsf T}p).
		\]
		Since $E\mapsto R^{\mathsf T}ER$ is invertible on $V$, the
		transformed stiffness remains positive definite. We henceforth
		write $C$ for this stiffness and $\Gamma$ for its acoustic matrix.
		
		For $p=x+\mathrm i y\ne0$ with $x,y$ real,
		$p\odot\bar p=x^2+y^2$ is a nonzero real strain. By
		\eqref{cl:exchange} and positive definiteness on $V$,
		\begin{equation}\label{cl:positive}
			\bar p^{\mathsf T}\Gamma(p)\bar p
			=\big(C(x^2+y^2)\big):(x^2+y^2)>0 .
		\end{equation}
		Hence $\operatorname{rank}\Gamma(p)\ge1$. On $s(p)=0$, the relations $|x|=|y|$
		and $x\cdot y=0$ make the strain $x^2+y^2$ of rank two. This
		is where positivity on the full strain space enters.
		
		Write $\mathcal Q=\{p\in\C^3\setminus\{0\}:s(p)=0\}$.
		For $w=(u,v)^{\mathsf T}\in\C^2$ set
		\begin{equation}\label{cl:conic}
			p(w)=
			\begin{pmatrix}u^2-v^2\\ \mathrm i(u^2+v^2)\\ 2uv\end{pmatrix},
			\qquad
			\mathsf W(p)=\frac12
			\begin{pmatrix}p_1-\mathrm i p_2&p_3\\ p_3&-p_1-\mathrm i p_2\end{pmatrix}.
		\end{equation}
		The map $\mathsf W$ is a linear isomorphism onto the space of
		symmetric $2\times2$ matrices, with $\det\mathsf W(p)=-s(p)/4$ and
		$\mathsf W(p(w))=ww^{\mathsf T}$. Every nonzero complex symmetric
		matrix of rank one is a vector times its transpose. Thus $p(w)$
		parametrizes $\mathcal Q$ for $w\ne0$, and proportional images
		come from proportional vectors. In particular $\mathcal Q$ is
		connected. The components of $p(w)$ form a basis of the
		homogeneous quadratics in $u,v$.
		
		Every polynomial vanishing on the cone $s=0$ is divisible by $s$.
		Indeed, division by $s$ in the variable $p_3$ leaves a remainder
		$A(p_1,p_2)p_3+B(p_1,p_2)$. For $p_1^2+p_2^2\ne0$ this
		remainder vanishes at two distinct roots, so $A=B=0$ identically.
		
		Both rank cases below use the following elementary factorization.
		Suppose a symmetric matrix $A(w)$ of homogeneous polynomials of
		the same degree has rank one at every $w\ne0$. Then
		$A=yy^{\mathsf T}$ for a polynomial column $y$ homogeneous of
		half that degree. Indeed, choose $A_{ii}\not\equiv0$. For each linear
		factor of $A_{ii}$ choose a nonzero point on its zero line.
		Some $A_{jj}$ is nonzero there, so $A_{ii}A_{jj}=A_{ij}^2$
		forces this factor to occur in $A_{ii}$ with even multiplicity.
		Homogeneous polynomials in two variables
		split over $\C$ into linear factors, so $A_{ii}=y_i^2$.
		The same identities give $y_i\mid A_{ij}$ for every $j$.
		Taking $y_j=A_{ij}/y_i$ proves the claim by the vanishing of
		the $2\times2$ minors. In particular $y(w)\ne0$ for $w\ne0$.
		
		Put $F(w)=\Gamma(p(w))$. Its rank for $w\ne0$ is one or two by
		\eqref{cl:positive} and $d_C=s^2h$. If a minor of order two is
		nonzero somewhere, it vanishes on only finitely many lines in
		$\C^2$. We first treat this case.
		
		\smallskip
		\noindent\proofheading{Case 1.}
		Choose a nonzero polynomial column of $\operatorname{adj}F$ and
		cancel the common factors of its entries. The resulting homogeneous
		column $b(w)$ satisfies $F(w)b(w)=0$ identically and is nonzero
		for every $w\ne0$. Indeed, a common zero away from the origin
		would give a common linear factor.
		
		At a rank-two point write $p=p(w)$ and $b=b(w)$. Then
		$\operatorname{adj}\Gamma(p)=cbb^{\mathsf T}$ with $c\ne0$.
		The factor $s^2$ and exchange symmetry \eqref{cl:exchange} give,
		with $b$ fixed,
		\begin{equation}\label{cl:reciprocity}
			0=d_C'(p)[y]=c\,b^{\mathsf T}\Gamma'(p)[y]b
			=2c\,y^{\mathsf T}\Gamma(b)p\qquad(y\in\C^3).
		\end{equation}
		Hence $\Gamma(b)p=0$. If $\Gamma(b)$ has rank two, its
		adjugate is $c'pp^{\mathsf T}$ for some $c'\ne0$. As in
		\eqref{cl:reciprocity}, we have
		\[
		d_C'(b)[y]=2c'\,y^{\mathsf T}\Gamma(p)b=0 .
		\]
		If its rank is smaller, the adjugate vanishes and again $d_C'(b)=0$.
		If $s(b)\ne0$, we would have $h(b)=0$ and
		$\nabla d_C(b)=s(b)^2\nabla h(b)\ne0$ by nondegeneracy of $h$.
		Thus $s(b)=0$. Both $\Gamma(b(w))p(w)=0$ and $s(b(w))=0$
		hold on a dense set and hence everywhere by polynomiality, including
		where the rank drops.
		
		Apply the rank-one factorization to $\mathsf W(b(w))$. This gives
		$b(w)=p(g(w))$ for a homogeneous polynomial pair $g$ of degree $d$
		such that $g(w)\ne0$ for $w\ne0$. We have
		\[
		F(w)p(g(w))=0,\qquad F(g(w))p(w)=0 .
		\]
		Use $*$ for conjugate transpose. We claim $w^*g(w)\ne0$ for
		$w\ne0$. Indeed, the Hermitian orthogonal complement of $w$ is
		spanned by $(-\bar v,\bar u)^{\mathsf T}$, whose image under $p$
		is $-\overline{p(w)}$. Orthogonality would therefore contradict
		\eqref{cl:positive} by the first identity.
		
		The values of $g$ span $\C^2$. Indeed, a nonzero vector $w$
		orthogonal to their span would satisfy $w^*g(w)=0$. Thus $d\ge1$.
		A nonzero minor of order two of $F$ factors into linear forms in
		two variables. Each factor composed with $g$ is a nonzero polynomial,
		so $F(g(w))$ has rank two on a dense open set.
		There $p(w)$ and $p(g(g(w)))$ are nonzero vectors in the same
		one-dimensional kernel. By~\eqref{cl:conic}, $g(g(w))$ is proportional
		to $w$. Writing $g(g(w))=(r_1(w),r_2(w))^{\mathsf T}$, we have
		\[
		u r_2(w)-v r_1(w)=0\qquad(w=(u,v)^{\mathsf T})
		\]
		identically by polynomiality. Since $u,v$ are coprime, $u\mid r_1$
		and $v\mid r_2$, and the two quotients agree. Thus
		\[
		g(g(w))=\ell(w)w,\qquad \deg\ell=d^2-1 .
		\]
		Since $g$ maps nonzero vectors to nonzero vectors, $\ell(w)\ne0$
		for $w\ne0$. Every homogeneous polynomial of positive degree in two
		variables over $\C$ has a linear factor. Hence $\ell$ is a nonzero
		constant and $d=1$.
		
		Write $g(w)=Tw$, so $T^2=\ell I_2$. The roots of $t^2-\ell$ are distinct.
		If $T$ is nonscalar, it therefore has eigenvalues $\lambda,-\lambda$ with $\lambda\ne0$.
		Choose unit eigenvectors $x,y$ for these eigenvalues, adjusting
		one phase so that $x^*y$ is real. Then
		\[
		(x+y)^*T(x+y)=\lambda(x+y)^*(x-y)=0,
		\]
		contrary to $w^*g(w)\ne0$. Hence $T$ is scalar, and
		$F(w)p(g(w))=0$ proves
		\begin{equation}\label{cl:null-kernel}
			\Gamma(p)p=0\qquad\text{whenever }s(p)=0 .
		\end{equation}
		
		The elastic symmetries give $\nabla f_C(p)=4\Gamma(p)p$.
		By~\eqref{cl:null-kernel}, both $f_C$ and its gradient vanish
		on $s=0$. Write $f_C=sg_2$ for a quadratic $g_2$. On the
		punctured cone,
		\[
		0=\nabla f_C(p)=g_2(p)\nabla s(p)=2g_2(p)p .
		\]
		Thus $s$ also divides $g_2$, and $f_C=a s^2$ with $a>0$ by
		positive definiteness on tensors $p\otimes p$ with $0\ne p\in\R^3$.
		
		To describe the part of $C$ left undetermined by $f_C=a s^2$,
		we identify the quadratic forms that vanish on all matrices $p^2=p\otimes p$.
		The restriction map $Q\mapsto Q(p^2)$
		gives all homogeneous quartics, since every quartic monomial is
		a product of two entries of $p^2$. The kernel has dimension
		$21-15=6$. It contains the forms $E\mapsto\mathsf D:\operatorname{cof}E$
		for symmetric $\mathsf D$. For a real unit vector $x$,
		$\operatorname{cof}(I_3-xx^{\mathsf T})=xx^{\mathsf T}$, as seen
		in an orthonormal basis ending in $x$. Thus a form vanishing
		identically would give $x^{\mathsf T}\mathsf D x=0$ for all such
		$x$, hence $\mathsf D=0$ by polarization. These forms therefore
		exhaust the kernel.
		
		In particular, for every $H\in\mathcal E_\C$ with $H[p,p,p,p]=0$
		for all $p$ there is a unique $\mathsf D\in V_\C$ such that
		\begin{equation}\label{cl:cofactor-kernel}
			\begin{aligned}
				(HE):E&=-4\mathsf D:\operatorname{cof}E,\\
				H[p,b,p,b]&=(p\times b)^{\mathsf T}\mathsf D(p\times b).
			\end{aligned}
		\end{equation}
		The first identity follows by complexification. For the second,
		use $\operatorname{cof}(p\odot b)=-\frac14(p\times b)^2$.
		Indeed, in an orthonormal frame with real $p,b$ in the first
		coordinate plane, the only possibly nonzero cofactor is the last
		diagonal entry, $-(p_1b_2-p_2b_1)^2/4$. The identity extends to
		complex vectors by polynomiality.
		
		Applying the kernel description to $(CE):E-a(\tr E)^2$ gives
		\[
		(CE):E=a(\tr E)^2-4\mathsf N:\operatorname{cof}E
		\]
		with $\mathsf N$ real symmetric. For the quadratic form and acoustic
		matrix at $a=1$ see also~\cite[(23)--(28)]{PouyaGreen}.
		The identity $\operatorname{cof}E=(\det E)E^{-\mathsf T}$ for
		invertible $E$ and continuity show that the cofactor transforms
		by orthogonal conjugation. We may diagonalize $\mathsf N$ in an
		orthonormal basis. Taking $E=p\odot b$ gives
		\[
		b^{\mathsf T}\Gamma(p)b
		=a(p\cdot b)^2+(p\times b)^{\mathsf T}\mathsf N(p\times b),
		\]
		giving the acoustic matrix in \eqref{cl:first} by polarization.
		Writing $m_1,m_2,m_3$ for the diagonal entries of $\mathsf N$,
		positivity gives, for distinct $i,j,\ell$,
		\[
		\begin{aligned}
			(C(e_i\odot e_j)):(e_i\odot e_j)&=m_\ell>0,\\
			(C(e_i^2+e_j^2)):(e_i^2+e_j^2)&=4(a-m_\ell)>0 .
		\end{aligned}
		\]
		
		For real $p\ne0$ set $\widehat p=p/|p|$. The eigenvalue in the
		direction $p$ is $a s(p)$. On $p^\perp$, $[p]_\times$ acts as
		$|p|$ times an orthogonal map. Thus the determinant of the
		restriction of $\Gamma(p)$ to $p^\perp$ is $s(p)^2$ times the
		determinant of the compression of $\mathsf N$ to that plane.
		In an orthonormal basis ending in $\widehat p$, the latter
		determinant is the last diagonal cofactor of $\mathsf N$.
		Multiplying by the longitudinal eigenvalue gives
		\[
		\begin{aligned}
			d_C(p)&=a s(p)^3\widehat p^{\mathsf T}(\operatorname{adj}\mathsf N)\widehat p\\
			&=a s(p)^2 p^{\mathsf T}(\operatorname{adj}\mathsf N)p .
		\end{aligned}
		\]
		The expression in the last line is polynomial in $p$, so the
		identity extends to $\C^3$. This gives $h$ in~\eqref{cl:first}.
		
		\smallskip
		\noindent\proofheading{Case 2.}
		The entries of $F(w)$ are homogeneous quartics. The same rank-one
		factorization now gives $F(w)=y(w)y(w)^{\mathsf T}$ with $y$
		quadratic. By the basis property in \eqref{cl:conic},
		$y(w)=\mathsf M p(w)$ for a constant complex matrix $\mathsf M$.
		Thus
		\begin{equation}\label{cl:cone-factor}
			\Gamma(p)=(\mathsf M p)(\mathsf M p)^{\mathsf T}
			\qquad\text{whenever }s(p)=0 .
		\end{equation}
		For $p\in\mathcal Q$ put $\theta(p)=\bar p^{\mathsf T}\mathsf M p$.
		By \eqref{cl:positive} and \eqref{cl:exchange},
		\[
		\theta(p)^2=\bar p^{\mathsf T}\Gamma(p)\bar p=\theta(\bar p)^2>0 .
		\]
		The continuous function $\theta$ takes real nonzero values since
		its square is positive real. The cone $\mathcal Q$ is connected,
		so we may change the sign of $\mathsf M$ once to obtain
		$\theta(p)=\theta(\bar p)>0$ everywhere on $\mathcal Q$.
		For real orthonormal $x,y$, set $p=x+\mathrm i y$. Then
		\[
		\theta(p)=x^{\mathsf T}\mathsf M x+y^{\mathsf T}\mathsf M y
		+\mathrm i(x^{\mathsf T}\mathsf M y-y^{\mathsf T}\mathsf M x).
		\]
		Replacing $y$ by $-y$ preserves this value. Hence
		\[
		x^{\mathsf T}\mathsf M y=y^{\mathsf T}\mathsf M x,\qquad
		x^{\mathsf T}\mathsf M x+y^{\mathsf T}\mathsf M y=\theta(p)>0 .
		\]
		The first relation gives symmetry. In any real orthonormal basis
		the three pairwise sums of diagonal entries are real, hence so
		are all three entries. Polarization gives a real matrix $\mathsf M$.
		In its orthonormal eigenbasis the second relation gives
		$m_i+m_j>0$ for $i\ne j$.
		
		To recover $\Gamma$ off the cone, observe that by
		\eqref{cl:cone-factor} every entry of
		$\Gamma(p)-(\mathsf M p)(\mathsf M p)^{\mathsf T}$ is a quadratic
		vanishing on $s=0$. Divisibility by $s$ gives
		\[
		\Gamma(p)=s(p)\mathsf A+(\mathsf M p)(\mathsf M p)^{\mathsf T}
		\]
		for a real symmetric constant matrix $\mathsf A$. Since $\mathsf M$
		is symmetric, the rank-one terms cancel in \eqref{cl:exchange},
		leaving
		\[
		s(p)b^{\mathsf T}\mathsf A b=s(b)p^{\mathsf T}\mathsf A p\qquad(p,b\in\C^3).
		\]
		Fix a real unit $p$ and put $\mu=p^{\mathsf T}\mathsf A p$.
		Polarization in $b$ gives $\mathsf A=\mu I_3$. A nonzero real
		$b\perp\mathsf M p$ then gives
		$\mu|b|^2=b^{\mathsf T}\Gamma(p)b>0$.
		
		For $E=p\odot b$ we have $2E:E=s(p)s(b)+(p\cdot b)^2$ and
		$\tr E=p\cdot b$. Hence
		\[
		\begin{aligned}
			b^{\mathsf T}\Gamma(p)b
			&=\mu s(p)s(b)+(b^{\mathsf T}\mathsf M p)^2\\
			&=\mu\big(2E:E-(\tr E)^2\big)+(\mathsf M:E)^2 .
		\end{aligned}
		\]
		This is precisely $(CE):E$ for the elasticity tensor $C$
		in~\eqref{cl:second}. By polarization in $b$,
		the two acoustic matrices agree, so \eqref{cl:acoustic-uniqueness}
		identifies the stiffness. The identity
		$\det(tI_3+vv^{\mathsf T})=t^2(t+v\cdot v)$ gives
		\[
		d_C(p)=\mu^2 s(p)^2\big(\mu s(p)+(\mathsf M p)\cdot(\mathsf M p)\big).
		\]
		
		We can now decide when the determinant is a cube. The quadratic
		$s$ is irreducible over $\C$ by the invertible substitution taking
		$f$ to $s$. In a cube its
		multiplicity must be divisible by three. Hence $s^2h$ is a
		cube precisely when $s$ divides $h$, or equivalently when $h$
		is a positive multiple of $s$.
		
		Suppose $h$ is proportional to $s$. In \eqref{cl:first},
		$\operatorname{adj}\mathsf N$ must then be scalar. Since
		$\mathsf N$ is positive definite and
		$\operatorname{adj}\mathsf N=(\det\mathsf N)\mathsf N^{-1}$,
		we have $\mathsf N=mI_3$ with $0<m<a$. Hence
		\[
		\Gamma(p)=m s(p)I_3+(a-m)pp^{\mathsf T}.
		\]
		By \eqref{cl:acoustic-uniqueness} this identifies $C$ as the
		isotropic elasticity tensor with Lam\'e parameters $\lambda=a-2m$
		and $\mu=m$. On $\mathcal Q$ the matrix reduces to
		$(a-m)pp^{\mathsf T}$ of rank one. In Case~1 the rank attains
		two on $\mathcal Q$, so $s$ has multiplicity exactly two.
		
		In Case~2, the formula for $h$ in \eqref{cl:second} gives
		$m_1^2=m_2^2=m_3^2$. The strict inequalities $m_i+m_j>0$
		for $i\ne j$ force $m_1=m_2=m_3=m>0$. Consequently
		\[
		CE=2\mu E+(m^2-\mu)(\tr E)I_3,
		\]
		so the normalized stiffness is isotropic.
		
		Conversely, for an isotropic elasticity tensor with Lam\'e parameters
		$\lambda,\mu$ we have $d_C=\mu^2(\lambda+2\mu)s^3$.
		Thus $h$ is proportional to $s$, as claimed.
	\end{proof}
	
	Classifications of ellipsoidal slowness surfaces in elastodynamics
	\cite{ChadwickNorris,BurridgeChadwickNorris,Bakker} concern the
	characteristic polynomial of the acoustic matrix in the squared
	wave speed. Here we factor $\det\Gamma(p)$ as a polynomial in $p$
	over $\C$. A repeated factor of this determinant is compatible
	with three distinct wave speeds in a given direction. For example,
	in~\eqref{cl:first} take $a=3$ and
	$(m_1,m_2,m_3)=(1,1+\epsilon,1+2\epsilon)$ for small $\epsilon>0$.
	The stiffness remains positive definite by continuity from the
	isotropic case $\lambda=\mu=1$. The determinant has the repeated
	factor $s$, whereas $\Gamma(e_3)$ has the three distinct eigenvalues
	$m_2,m_1,a$.
	
	\begingroup
	\setlength{\emergencystretch}{6em}
	\tolerance=2500\relax
	\section*{Funding}
	\noindent
	H.~Diao is supported by the National Natural Science
	Foundation of China (Grant No.~12371422).
	U.~Durdiev is supported by the Ministry of Higher Education,
	Science and Innovation of the Republic of Uzbekistan
	(Grant No.~FL-11525098872).
	
	\endgroup

\end{document}